\documentclass[12pt,reqno]{amsart}
\usepackage{amssymb}
\usepackage{amsmath}
\usepackage{bm}
\usepackage{xcolor,datetime}
\usepackage{times}
\usepackage[
bookmarks=true,unicode,bookmarks=true,colorlinks,
citecolor=blue,linkcolor=blue]{hyperref}
\usepackage{fouriernc}
\usepackage[top=1.4in,bottom=1.4in,left=0.5in,right=0.6in]{geometry}
\usepackage{graphicx}
\usepackage{subfigure}
\usepackage{multirow}
\usepackage{amsthm}
\usepackage{enumitem}
\numberwithin{equation}{section}

\newtheorem{theorem}{Theorem}[section]
\newtheorem{lem}{Lemma}[section]
\newtheorem{pro}{Proposition}[section]

\newtheorem{cor}{Corollary}[section]

\newtheorem{rmk}{Remark}[section]
\theoremstyle{definition}
\newtheorem{example}{Example}[section]
\theoremstyle{plain}
\newtheorem{assumption}{Assumption}
\numberwithin{equation}{section}

\renewcommand{\P}{\mathbb{P}}
\newcommand{\E}{\mathbb{E}}
\newcommand{\R}{\mathbb{R}}

\def\esssup{\mathop{\rm ess\, sup}}

\allowdisplaybreaks

\begin{document}

\title{Cram\'er-type moderate deviations for stochastic gradient descent: Beyond Gaussian noise}

\author[P.~Chen]{Peng Chen}
\address[P.~Chen]{School of Mathematics, Nanjing University of Aeronautics and Astronautics, Nanjing, 211106, China}
\email{chenpengmath@nuaa.edu.cn}

\author[H.~Jiang]{Hui Jiang}
\address[H.~Jiang]{School of Mathematics, Nanjing University of Aeronautics and Astronautics, Nanjing, 211106, China}
\email{huijiang@nuaa.edu.cn}

\author[J.~Lu]{Jianya Lu}
\address[J.~Lu]{Department of Actuarial Mathematics and Statistics, Heriot-Watt University, Edinburgh EH14 4AS, United Kingdom}
\email{Jianya.Lu@hw.ac.uk}

\author[J.~Wang]{Jing Wang}
\address[J.~Wang]{School of Mathematics, Nanjing University of Aeronautics and Astronautics, Nanjing, 211106, China}
\email{wangjingmath@nuaa.edu.cn}

\thanks{Corresponding author: Jing Wang, wangjingmath@nuaa.edu.cn}

\begin{abstract}
  We establish normalized and self-normalized Cram\'er-type moderate deviations for stationary empirical averages generated by stochastic gradient descent with a fixed step size $\eta$. We work in the joint asymptotic regime $\eta\to0$ and $\eta^{-1}\ll m\ll \eta^{-2}$, where $m$ denotes the number of iterations. The gradient noise may be non-Gaussian, and its conditional moments can grow with the norm of the current iterate. We associate the stochastic gradient descent recursion with a small-noise diffusion and use its Stein equation to decompose the centered and scaled empirical average into a leading martingale term and asymptotically negligible remainders. To handle potentially unbounded gradient-noise covariance, we combine a stopping argument with stationary exponential moment estimates and concentration inequalities. This yields uniform bounds on the relative error of the Gaussian tail approximation over a growing range of deviation levels. An additional uniform moment condition on the gradient noise widens this range by removing the extra restriction arising from the martingale approximation. The bounds apply to statistics normalized using either the predictable or the realized quadratic variation of the leading martingale. For any fixed confidence level, these results yield confidence intervals for the stochastic gradient descent invariant mean with non-asymptotic coverage error bounds, provided that the normalizer is almost surely positive and computable.
\end{abstract}

\maketitle



\section{Introduction}

Let $\psi:\R^d\times\R^r\to\R$ be a stochastic loss function that is differentiable with respect to its first argument, and let $\zeta$ be an $\R^r$-valued random vector with probability distribution $\nu$. We consider the following stochastic optimization problem
\begin{align*}
    w^*=\arg\min_{w\in\R^d}P(w),\quad P(w)=\E_{\zeta\sim \nu}\left(\psi(w,\zeta)\right).
\end{align*}
Under the strong convexity assumption imposed below, $P$ admits a unique minimizer, denoted by $w^*$. A standard approach to solving this problem is the stochastic gradient descent (SGD) algorithm, which replaces the population gradient with a stochastic gradient computed from a fresh observation at each iteration. Specifically, we consider the SGD recursion
\begin{align}\label{SGD}
    w_k=w_{k-1}-\eta\nabla\psi(w_{k-1},\zeta_k),\quad k\geq 1,
\end{align}
where $\eta>0$ is a fixed step size and $(\zeta_k)_{k\geq1}$ is a sequence of independent and identically distributed (i.i.d.) random vectors with common distribution $\nu$, independent of the initial state $w_0$. Throughout, $\nabla\psi(w,\zeta)$ denotes the gradient with respect to $w$.

SGD and its variants are widely used in large-scale optimization and statistical learning because of their low computational cost per iteration, modest memory requirements and ability to process observations sequentially, see \cite{BOTTOU2010, BACH, BUBECK, BOTTOU2018, MOULINES, ROBBINS, SHALEV-SHWARTZ, SHAMIR, ZHANG} and the references therein. In deep learning, several empirical studies have reported that SGD may produce solutions with better generalization performance than certain adaptive gradient methods \cite{KESKAR, WU, WILSON}. These theoretical and practical developments have motivated extensive research into both the optimization behavior of SGD and the stochastic fluctuations generated by its iterates. In the stable regime considered here, a fixed step size sustains random fluctuations around the minimizer. This observation motivates the study of invariant distributions and of the tail behavior of empirical averages along SGD trajectories.

A natural approach to studying these stochastic fluctuations is to approximate the discrete-time SGD recursion by a continuous-time diffusion process. On the time scale $t=k\eta$, we associate the iteration (\ref{SGD}) with the stochastic differential equation
\begin{align*}
    \mathrm{d}X_t=-\nabla P(X_t)\mathrm{d}t+Q_{\eta}(X_t)\mathrm{d}B_t,
\end{align*}
where $(B_t)_{t\geq 0}$ is a $d$-dimensional standard Brownian motion, and $Q_{\eta}:\R^d\to\R^{d\times d}$ is the diffusion coefficient, to be specified in Section \ref{Diffusion approximation}. Diffusion approximations for SGD and related stochastic gradient algorithms have been studied extensively, see \cite{AVELIN, BOFFI, CHEN2022, CHEN, FENG, FONTAINE, HU, LI2017, LI2019, TEH}. A typical objective is to obtain weak approximation bounds of the form $\sup_{h\in\mathcal{H}}\left\lvert\E h(w_k)-\E h(X_{k\eta})\right\rvert$, where $\mathcal{H}$ is a suitable class of test functions. In particular, under local strong convexity and suitable regularity assumptions, \cite{FENG} established a uniform-in-time weak approximation of order $O(\eta^2)$ for SGD with a fixed step size, using a truncated expansion associated with a modified diffusion. Moreover, \cite{CHEN} obtained explicit Wasserstein-$1$ approximation bounds between SGD and its associated diffusion, allowing Lipschitz test functions. By connecting discrete recursion with continuous-time stochastic dynamics, diffusion approximation provides a framework for applying tools from stochastic analysis to the study of the long-time behavior and fluctuations of SGD.

Complementing weak approximation results, Cram\'er-type moderate deviations quantify the relative accuracy of Gaussian tail approximations over growing ranges of deviation levels. Foundational results for Student's $t$-statistic and self-normalized sums of independent random variables were established by \cite{JING} and \cite{SHAO}, respectively. For dependent observations, \cite{CHEN2016} obtained self-normalized Cram\'er-type moderate deviations under mixing or functional dependence conditions. \cite{FAN2019} developed corresponding results for martingales, while \cite{FAN2020} treated stationary sequences using self-normalizers based on block sums. These developments have also motivated the study of moderate deviations for empirical averages generated by numerical schemes for stochastic differential equations. In particular, \cite{LU} established a central limit theorem and normalized Cram\'er-type moderate deviations for the Euler-Maruyama (EM) scheme. Using martingale methods, \cite{Fan} subsequently obtained both normalized and self-normalized Cram\'er-type moderate deviations and enlarged the admissible range of the relative Gaussian-tail approximation. Related results for the Milstein scheme were obtained by \cite{Chen2025}, who treated both predictable and realized quadratic-variation normalizations. For stochastic gradient Langevin dynamics (SGLD) with injected Gaussian noise, \cite{DAI} established self-normalized Cram\'er-type moderate deviations for empirical averages. For the unadjusted Langevin algorithm, \cite{SHEN2027} obtained dimension-explicit Wasserstein-$1$ bounds for the multivariate normal approximation of the average iterates. For more results on Cram\'er-type moderate deviations for dependent time series, we refer the reader to \cite{CHEN2016, GRAMA, FENG2021, GAO, JIANG, JIANG2024, SHAO2016, SHAO2021, ZHANG} and the references therein.

In this paper, we establish normalized and self-normalized Cram\'er-type moderate deviations for stationary empirical averages generated by SGD in the joint regime $\eta\to 0$ and $\eta^{-1}\ll m\ll \eta^{-2}$. Under the Assumptions \ref{conditions-1}--\ref{conditions-3} stated below and for sufficiently small $\eta$, the SGD chain and its associated small-noise diffusion admit unique invariant measures, denoted by $\pi_{1,\eta}$ and $\pi_{2,\eta}$, respectively. For stationary initialization $w_0\sim\pi_{1,\eta}$, we study the empirical average $\Pi_{\eta}(h)$ centered at the invariant mean $\pi_{1,\eta}(h)$ for smooth test functions $h$ satisfying the variance nondegeneracy condition (\ref{variance nondegeneracy}). Using the Stein equation associated with the diffusion, we obtain the decomposition $\sqrt{m}\left(\Pi_{\eta}(h)-\pi_{1,\eta}(h)\right)=\mathcal{H}_m+\mathcal{R}_{\eta}$, as shown in (\ref{decomposition}) below, where $\mathcal{H}_m$ is the leading martingale term and $\mathcal{R}_{\eta}$ collects the remainder terms. We apply the normalized Cram\'er-type moderate deviations for martingales of \cite{GRAMA, FAN2023} to the leading term, and use stationary exponential moment estimates and concentration inequalities to control the remainder relative to the Gaussian tail. This yields quantitative relative Gaussian tail bounds for statistics normalized by either the predictable or the realized quadratic variation of the leading martingale. When the corresponding normalization factor is strictly positive almost surely and can be computed from the observations and known quantities, these tail estimates yield confidence intervals for $\pi_{1,\eta}(h)$ with explicit bounds on the coverage error.

The first technical difficulty lies in controlling the conditional moments and quadratic variation of the leading martingale $\mathcal{H}_m=-\frac{1}{\sqrt{m}}\sum_{k=0}^{m-1}\big<\nabla f_h(w_k),\nabla P(w_k)-\nabla\psi(w_k,\zeta_{k+1})\big>$, where $f_h$ solves the Stein equation (\ref{Stein}) for the associated diffusion (\ref{SDE}). In the aforementioned studies of the EM and Milstein schemes (see \cite{Chen2025, Fan, LU}), the leading martingale differences are conditionally Gaussian. More precisely, they can be represented as $\triangle\mathcal{H}_m=-\frac{1}{\sqrt{m}}a_k^{\rm T}\xi_{k+1}$, where $a_k$ is measurable with respect to the past and $\xi_{k+1}$ is a standard Gaussian vector independent of the past. Uniform bounds on the diffusion coefficient and the gradient of the Stein solution therefore make the verification of the required conditions (\ref{A1}) and (\ref{A2}) of the normalized Cram\'er-type moderate deviations for martingales relatively direct. The leading martingale in the SGLD analysis of \cite{DAI} is likewise driven by the injected Gaussian noise. For SGD (\ref{SGD}), however, the stochastic gradient noise need not be Gaussian, and its conditional moments may grow with the current state even when $\nabla f_h$ is uniformly bounded. Consequently, when the gradient-noise covariance $\Sigma(w)$ is allowed to be unbounded, we use a stopping argument together with concentration estimates for the conditional moments and quadratic variation to verify the conditions (\ref{A1}) and (\ref{A2}) required by the normalized Cram\'er-type moderate deviations for martingales. The resulting martingale approximation error contains the term $x^3m^{-1/8}$, which yields the sufficient range $x=o(m^{1/24})$ for the leading martingale alone. Under the additional uniform moment condition on the gradient noise, this term improves to $x^3m^{-1/2}$, allowing the classical range $x=o(m^{1/6})$ at the martingale level. These ranges concern the martingale approximation; transferring the estimates to the original SGD statistics requires further restrictions arising from the remainder terms.

The second difficulty concerns the remainder estimates associated with the scaling structure of SGD, particularly the first remainder term in the decomposition, $\mathcal{R}_{\eta,1}=\frac{f_h(w_m)-f_h(w_0)}{\sqrt{m}\eta}$. A scaled stationary exponential moment estimate, combined with the uniform gradient bound for the Stein solution (\ref{bound}), gives $\P\left(|\mathcal{R}_{\eta,1}|\geq y\right)\leq C\exp\left\{-cm\eta y^2\right\}$, with constants $C$ and $c$ independent of $m$ and $\eta$. Under the variance nondegeneracy condition (\ref{variance nondegeneracy}) and the corresponding concentration estimates for the normalizer, comparison with the Gaussian tail introduces an error term of order $x^2/\sqrt{m\eta}$ in our argument, leading to the additional restriction $x=o\big((m\eta)^{1/4}\big)$. This restriction persists under the stronger noise condition, while the remaining remainder estimates also require $x\sqrt{m}\eta=o(1)$. The final deviation ranges reflect these constraints jointly; their origins are discussed in the Remark \ref{deviation range} following the main results.

The remainder of the paper is organized as follows. Section \ref{Diffusion approximation} introduces the diffusion approximation framework and assumptions. Section \ref{results} contains the main results and Section \ref{examples} presents two illustrative examples. Section \ref{propositions} derives the key decomposition and collects the auxiliary propositions. Sections \ref{Proof1}--\ref{Proof3} contain the proofs of the main theorems. In addition, the regularity bounds of the solution to the Stein equation stated in Section \ref{Diffusion approximation} are proved in Appendix \ref{APA}.
~\\

{\bf Notation}. We conclude this section by collecting the notations used throughout the paper. For $x,y\in\R^d$, let $\langle x,y\rangle=x^{\rm T}y$ and $\Arrowvert x\Arrowvert_2=\big<x,x\big>^{1/2}$ denote the Euclidean inner product and norm, respectively.

For a matrix $A$, $A^{\rm T}$ denotes its transpose and $\|A\|$ its operator norm induced by the Euclidean norm; when $A$ is square, ${\rm tr}(A)$ denotes its trace. For $A,\,B\in\R^{d\times d}$, the Hilbert-Schmidt inner product and norm are denoted by $\langle A,\,B\rangle_{\rm HS}={\rm tr}(A^{\rm T}B)=\sum_{i,j=1}^{d}A_{ij}B_{ij}$ and $\Arrowvert A\Arrowvert_{\rm HS}=\sqrt{\sum_{i,j=1}^{d}A_{ij}^2}=\sqrt{{\rm tr}\left(A^{\rm T}A\right)}$. For symmetric matrices $A$ and $B$, we write $A\preceq B$ if $B-A$ is positive semidefinite, and denote the smallest and largest eigenvalues of $A$ by $\lambda_{\min}(A)$ and $\lambda_{\max}(A)$, respectively. The $d\times d$ identity matrix is denoted by $\mathbb{I}_{d\times d}$.

For an integer $k\geq1$ and finite-dimensional real vector space $\mathcal{S}$, let $\mathcal{C}^k(\R^d,\mathcal{S})$ denote the space of maps from $\R^d$ to $\mathcal{S}$ with continuous derivatives up to order $k$. For a differentiable map $F:\R^d\to\mathcal{S}$ and $v\in\R^d$, we write $\nabla_vF(x)=\left.\frac{{\rm d}}{{\rm d}t}F(x+tv)\right|_{t=0}$ for its directional derivative. For vector-valued or matrix-valued maps, derivatives are taken componentwise. We use the filtration generated by the initial state and the innovations, $\mathcal{F}_0=\sigma(w_0)$ and $\mathcal{F}_k=\sigma(w_0,\zeta_1,\cdots,\zeta_k),\,k\geq 1$, and write $\E_k(\cdot)=\E(\cdot|\mathcal{F}_k)$. For a probability measure $\mu$ and a $\mu$-integrable function $h$, we write $\mu(h)=\int h{\rm d}\mu$, and $\delta_x$ denotes the Dirac measure at $x$. We denote the indicator of an event $A$ by $\mathbb{I}_{A}$, the standard normal distribution function by $\Phi$, and the essential supremum norm of a random variable $Z$ by $\|Z\|_{\infty}=\esssup|Z|$.

We write $a\wedge b=\min{\{a,b\}}$ and $a\ll b$ when $a/b\to 0$. Let $\{a_{n}\}_{n\geq1}$ and $\{b_{n}\}_{n\geq1}$ be two nonnegative real number sequences, if there exists some constant $C>0$ such that $a_{n}\leq Cb_{n}$, we write $a_{n}=O(b_{n})$. If $\lim_{n\rightarrow\infty}\frac{a_{n}}{b_{n}}=0$ (with $b_n\neq 0$ for all sufficiently large $n$), we write $a_{n}=o(b_{n})$. For a family of random vectors $Z_n$ and a sequence of constants $a_n>0$, we write $Z_n=O_{\P}(a_n)$ if $Z_n/a_n$ is bounded in probability as $n\to\infty$. Unless otherwise stated, $C$ and $c_{\cdot}$ denote positive constants that may vary from line to line and depend on fixed model parameters and dimension, but not on $m$ and $\eta$.

\section{Diffusion Approximation and Assumptions}\label{Diffusion approximation}
We begin by associating the SGD recursion with a diffusion through matching the first two conditional moments of a single iteration. Under Assumptions \ref{conditions-1} and \ref{conditions-2} below, differentiation under the expectation is justified, yielding $\nabla P(w)=\E_{\zeta\sim\nu}\left(\nabla\psi(w,\zeta)\right),\,w\in\R^d$. The SGD recursion (\ref{SGD}) can therefore be written as
\begin{align}\label{dif}
    w_k
    =&w_{k-1}-\eta\nabla P(w_{k-1})+\eta\nabla P(w_{k-1})-\eta\nabla\psi(w_{k-1},\zeta_k)\nonumber\\
    =&w_{k-1}-\eta\nabla P(w_{k-1})+\sqrt{\eta}V_{\eta}(w_{k-1},\zeta_k),
\end{align}
where $V_{\eta}(w,\zeta)=\sqrt{\eta}\nabla P(w)-\sqrt{\eta}\nabla\psi(w,\zeta)$. Define the gradient-noise covariance matrix by
\begin{align*}
    \Sigma(w)&=\E_{\zeta\sim\nu}\left(\left(\nabla\psi(w,\zeta)-\nabla P(w)\right)\left(\nabla\psi(w,\zeta)-\nabla P(w)\right)^{\rm T}\right)\\
    &=\E_{\zeta\sim\nu}\left(\nabla\psi(w,\zeta)\nabla\psi(w,\zeta)^{\rm T}\right)-\nabla P(w)\nabla P(w)^{\rm T}.
\end{align*}
Since $\zeta_k$ is independent of $\mathcal{F}_{k-1}$, we have
$$
\E_{k-1}\left(V_{\eta}(w_{k-1},\zeta_k)\right)=\sqrt{\eta}\left(\nabla P(w_{k-1})-\E_{k-1}\left(\nabla\psi(w_{k-1},\zeta_k)\right)\right)=0,
$$
and
\begin{align*}
    \text{Cov}\left(V_{\eta}(w_{k-1},\zeta_k)|\mathcal{F}_{k-1}\right)
    &=\E_{k-1}\left(V_{\eta}(w_{k-1},\zeta_k)V_{\eta}(w_{k-1},\zeta_k)^{\rm T}\right)=\eta\Sigma(w_{k-1})
\end{align*}
with
\begin{align*}
\Sigma(w_{k-1})=\E_{k-1}\left(\nabla\psi(w_{k-1},\zeta_k)\nabla\psi(w_{k-1},\zeta_k)^{\rm T}\right)-\nabla P(w_{k-1})\nabla P(w_{k-1})^{\rm T}.
\end{align*}
Consequently, the conditional mean and covariance of the SGD increment satisfy
\begin{align*}
    \E_{k-1}\left(w_k-w_{k-1}\right)=-\eta\nabla P(w_{k-1}),\quad \text{Cov} \left(w_k-w_{k-1}\mid \mathcal{F}_{k-1}\right)=\eta^2\Sigma(w_{k-1}).
\end{align*}
These identities motivate the associated small-noise diffusion
\begin{align}\label{SDE}
    \mathrm{d}X_t=-\nabla P(X_t)\mathrm{d}t+\sqrt{\eta}\Sigma(X_t)^{1/2}\mathrm{d}B_t,
\end{align}
where $\Sigma(w)^{1/2}$ denotes the symmetric positive semidefinite square root of $\Sigma(w)$.

We now state the assumptions on the stochastic loss $\psi(w,\zeta)$ and the gradient-noise covariance $\Sigma(w)$. All constants appearing in these assumptions are independent of $m$ and $\eta$.

\begin{assumption}\label{conditions-1}
There exist constants $L>0$ and $K_1>0$ such that, for every $x,y\in\R^d$, $\zeta\in\R^r$,
\begin{align}\label{Lip}
    \Arrowvert\nabla\psi(x,\zeta)-\nabla\psi(y,\zeta)\Arrowvert_2\leq L\Arrowvert x-y\Arrowvert_2,\quad\text{almost surely},
\end{align}
\begin{align}\label{Dis}
    \left<x-y,-\nabla\psi(x,\zeta)+\nabla\psi(y,\zeta)\right>\leq -K_1\Arrowvert x-y\Arrowvert_2^2, \quad\text{almost surely}.
\end{align}
\end{assumption}

\begin{assumption}\label{conditions-2}
The random vector $\nabla\psi(\mathrm{0},\zeta)$ is sub-Gaussian: there exist positive constants $K_2$, $C_1$ and $C_2$ such that, for every $p\geq 1$,
$$
\E\exp\left\{K_2\Arrowvert\nabla\psi(0,\zeta)\Arrowvert_2^2\right\}\leq C_1,\quad \E\Arrowvert\nabla\psi(0,\zeta)\Arrowvert_2^p\leq C_2^pp^{p/2}.
$$
\end{assumption}

\begin{assumption}\label{conditions-3}
    The square root $\Sigma^{\frac{1}{2}}$ of the gradient-noise covariance matrix belongs to $\mathcal{C}^2(\R^d,\R^{d\times d})$, and its first-order and second-order derivatives are uniformly bounded. Moreover, there exists a constant $\lambda>0$ such that
    \begin{align*}
        \Sigma(w)\succeq\lambda\mathbb{I}_{d\times d},\quad w\in\R^d.
    \end{align*}
\end{assumption}

\begin{assumption}\label{conditions-buchong}
    The function $P\in \mathcal{C}^3(\R^d,\R)$ is assumed to have bounded third-order derivatives. Moreover, there exist constants $0<\lambda_1\le\lambda_2<\infty$ such that
    \begin{align}
        \lambda_1\mathbb{I}_{d\times d}\preceq\nabla^2P(w)\preceq\lambda_2\mathbb{I}_{d\times d},\quad w\in\R^d,
    \end{align}
    where $\nabla^2P(w)$ is the Hessian matrix of $P(w)$.
\end{assumption}

Under Assumption \ref{conditions-buchong}, it is well known that the objective function $P$ has the unique minimizer, denoted by $w^*$, see \cite{Pol63}.

Assumptions \ref{conditions-1}--\ref{conditions-buchong} do not impose a uniform upper bound on $\Sigma(w)$, and hence allow the gradient-noise covariance to grow with the state variable $w$. For the refined moderate deviation results, we impose the following additional domination condition on the gradient noise. This condition implies the uniform boundedness of $\Sigma(w)$ and provides the conditional moment bounds required in the martingale analysis.

\begin{assumption}\label{conditions-4}
    There exist a constant $C_3>0$ and a sequence $(\xi_k)_{k\geq 1}$ of independent and identically distributed sub-Gaussian random vectors such that $\xi_k$ is independent of $\mathcal{F}_{k-1}$ and for all integers $k,l\geq 1$,
    \begin{align*}
        \left\|\nabla P(w_{k-1})-\nabla\psi(w_{k-1},\zeta_k)\right\|_2^l\leq C_3^l\left(1+\|\xi_k\|_2^l\right),\quad\text{almost surely}.
    \end{align*}
\end{assumption}

\begin{rmk}
It is easy to see that the condition (\ref{Lip}) implies
\begin{align}\label{nabla-psi-2}
\Arrowvert\nabla\psi(x,\zeta)\Arrowvert_2^2\leq 2L^2\Arrowvert x\Arrowvert_2^2+2\Arrowvert\nabla\psi(0,\zeta)\Arrowvert_2^2.
\end{align}
Then the condition (\ref{Dis}) together with Young's inequality implies
\begin{align}\label{x-2}
\left<x,-\nabla\psi(x,\zeta)\right>
&=\left<x-0,-\nabla\psi(x,\zeta)+\nabla\psi(0,\zeta)\right>+\left<x,-\nabla\psi(0,\zeta)\right>\nonumber\\
&\leq-K_1\Arrowvert x\Arrowvert_2^2+\frac{K_1}{2}\Arrowvert x\Arrowvert_2^2+\frac{1}{2K_1}\Arrowvert\nabla\psi(0,\zeta)\Arrowvert_2^2=-\frac{K_1}{2}\Arrowvert x\Arrowvert_2^2+\frac{1}{2K_1}\Arrowvert\nabla\psi(0,\zeta)\Arrowvert_2^2.
\end{align}
\end{rmk}

The corresponding properties of $\nabla P(w)$ are collected in the following lemma.
\begin{lem}
    Suppose that {\bf Assumptions \ref{conditions-1}} and {\bf \ref{conditions-2}} hold. Then $\nabla P$ is globally Lipschitz continuous and strongly monotone. Specifically, for any $x,y\in\R^d$,
    \begin{align}\label{PLip}
        \left\Arrowvert\nabla P(x)-\nabla P(y)\right\Arrowvert_2\leq L\Arrowvert x-y\Arrowvert_2,
    \end{align}
    \begin{align}\label{PDis}
        \left<x-y,-\nabla P(x)+\nabla P(y)\right>\leq -K_1\Arrowvert x-y\Arrowvert_2^2.
    \end{align}
    Similarly, the following upper bounds hold
    \begin{align}\label{P2}
        \left\Arrowvert\nabla P(x)\right\Arrowvert_2^2\leq 2L^2\Arrowvert x\Arrowvert_2^2+2\Arrowvert\nabla P(0)\Arrowvert_2^2,
    \end{align}
    \begin{align}\label{Px2}
        \left<x,-\nabla P(x)\right>\leq -\frac{K_1}{2}\Arrowvert x\Arrowvert_2^2+\frac{1}{2K_1}\Arrowvert\nabla P(0)\Arrowvert_2^2.
    \end{align}
\end{lem}
Under Assumptions \ref{conditions-1}--\ref{conditions-3}, both the SGD recursion (\ref{SGD}) and its associated diffusion (\ref{SDE}) admit unique invariant probability measures, denoted by $\pi_{1,\eta}$ and $\pi_{2,\eta}$, respectively; see Lemma \ref{invariant measures} below. For an SGD trajectory $(w_k)_{k\geq 0}$, define the empirical measure
$$
\Pi_{\eta}(\cdot)=\frac{1}{m}\sum_{k=0}^{m-1}\delta_{w_k}(\cdot).
$$
We consider the normalized and self-normalized statistics
\begin{equation}\label{WS}
W_\eta=\frac{\sqrt{m}\left(\Pi_\eta(h)-\pi_{1,\eta}(h)\right)}{\sqrt{\mathcal{Y}_\eta}} \quad \text{and} \quad S_\eta=\frac{\sqrt{m}\left(\Pi_\eta(h)-\pi_{1,\eta}(h)\right)}{\sqrt{\mathcal{V}_\eta}},
\end{equation}
where the self-normalizers are given by
\begin{gather*}
\mathcal{Y}_\eta=\frac{1}{m}\sum_{k=0}^{m-1}\left(\nabla f_h^{\rm T}(w_k)\Sigma(w_k)\nabla f_h(w_k)\right) \; , \;\nonumber\\
\mathcal{V}_\eta=\frac{1}{m\eta^2}\sum_{k=0}^{m-1}  \left(\nabla f_h^{\rm T}(w_k)\left(w_{k+1}-w_k+\eta\nabla P(w_k)\right)\left(w_{k+1}-w_k+\eta\nabla P(w_k)\right)^{\rm T}\nabla f_h(w_k)\right).
\end{gather*}
Here, $f_h$ is the solution to the following Stein equation
\begin{align}\label{Stein}
h-\pi_{2,\eta}(h)=\mathcal{L}f_h,\quad h\in\mathcal{C}^2(\R^d,\R),
\end{align}
where $\mathcal{L}$ is the infinitesimal generator of SDE (\ref{SDE}), defined as
\begin{align}\label{Lf(x)}
\mathcal{L}f(x)=\big<-\nabla P(x),\nabla f(x)\big>+\frac{1}{2}\eta\big<\Sigma(x),\nabla^2f(x)\big>_{\rm{HS}},\quad f\in\mathcal{C}^2(\R^d,\R).
\end{align}
Then we can obtain the following regularities of the solution $f_{h}$, which will be proved in Appendix \ref{APA}.

\begin{lem}\label{regu}
    Suppose that {\bf Assumptions \ref{conditions-3}} and {\bf \ref{conditions-buchong}} hold. Then, for every $h\in\mathcal{C}^2(\R^d,\R)$ with bounded first-order and second-order derivatives, a solution to Stein equation (\ref{Stein}) is given by
    \begin{align}\label{solu}
    f_{h}(x)=-\int_{0}^{\infty}\mathbb{E}\left(h(X_{t}^{x})-\pi_{2,\eta}(h)\right){\rm d}t, \quad x\in\mathbb{R}^{d},
    \end{align}
    where $X_{t}^{x}$ means that the process $X_{t}$ starts from $x$ and $\pi_{2,\eta}(h)=\int_{\mathbb{R}^{d}}h(y)\pi_{2,\eta}({\rm d}y)$.
    Moreover, there exists a constant $C_4>0$, independent of $m$ and $\eta$, such that
\begin{align}\label{bound}
    \sup_{x\in\R^d}\left(\|\nabla f_h(x)\|_{2}+\|\nabla^{2} f_h(x)\|_{{\rm HS}}\right)\leq C_4.
\end{align}
\end{lem}

\section{Main results}\label{results}
Using the Stein equation associated with the diffusion, we decompose $\sqrt{m}\left(\Pi_{\eta}(h)-\pi_{1,\eta}(h)\right)$ into a leading martingale term and four remainder terms; see (\ref{decomposition}). Assumptions \ref{conditions-1}--\ref{conditions-buchong} do not impose a uniform upper bound on the gradient-noise covariance matrix $\Sigma(w)$, which may therefore grow with the state variable $w$. In this general setting, to handle the leading term, we introduce appropriate stopping times and apply the normalized Cram\'er-type moderate deviations for martingales developed by \cite{GRAMA, FAN2023}. The remainder terms are controlled using stationary exponential-moment estimates, martingale concentration inequalities and related asymptotic analysis techniques to establish their asymptotic negligibility. 

For a fixed test function $h\in \mathcal{C}^2(\R^d,\R)$, define $q_\eta(h):=\int_{\mathbb R^d}\nabla f_h(w)^{\mathsf T}\Sigma(w)\nabla f_h(w)\,\pi_{1,\eta}(\mathrm d w).$ Under $w_0\sim\pi_{1,\eta}$, $q_\eta(h)=\mathbb E \mathcal{Y}_\eta=\E\mathcal{V}_{\eta}$. Throughout Theorems \ref{W}--\ref{S-bound}, we assume that
\begin{align}\label{variance nondegeneracy}
    \liminf_{\eta\downarrow 0}\, q_\eta(h)>0.
\end{align}

\begin{theorem}\label{W}
    Suppose that $\mathbf{Assumptions}$ \ref{conditions-1}--\ref{conditions-buchong} hold. Let $w_0\sim\pi_{1,\eta}$ and $h\in\mathcal{C}^2(\R^d,\R)$ with bounded first-order and second-order derivatives satisfying (\ref{variance nondegeneracy}). Assume that $\eta^{-1}\ll m\ll \eta^{-2}$ as $m\to\infty$. Then, uniformly for $\sqrt{\frac{\ln{(m\eta)}}{m\eta}}+m^{1/2}\eta\leq x=o\left(\left(m^{-1/2}\eta^{-1}\right)\wedge m^{1/24} \wedge \left(m\eta\right)^{\frac{1}{4}}\right)$,
    \begin{align*}
        \left\lvert\ln\frac{\P\left(W_{\eta}>x\right)}{1-\Phi(x)}\right\rvert\leq c\left(x^3m^{-1/8}+x^2\left(m\eta\right)^{-\frac{1}{2}}+(1+x)m^{-1/8}\left\lvert\ln{\left(m^{-1/8}\right)}\right\rvert+x\left(\sqrt{\frac{\ln{(m\eta)}}{m\eta}}+m^{1/2}\eta\right)\right).
    \end{align*}
    In particular, it implies that
    \begin{align*}
        \sup_{0\leq x=o\left(\left(m^{-1/2}\eta^{-1}\right)\wedge m^{1/24}\wedge\left(m\eta\right)^{\frac{1}{4}}\right)}\left\lvert\frac{\P\left(W_{\eta}>x\right)}{1-\Phi(x)}-1\right\rvert\to 0,\quad \text{as}\quad m\to\infty.
    \end{align*}
    Moreover, the same results also hold when $W_{\eta}$ is replaced by $-W_{\eta}$.
\end{theorem}

\begin{theorem}\label{S}
    Suppose that $\mathbf{Assumptions}$ \ref{conditions-1}--\ref{conditions-buchong} hold. Let $w_0\sim\pi_{1,\eta}$ and $h\in\mathcal{C}^2(\R^d,\R)$ with bounded first-order and second-order derivatives satisfying (\ref{variance nondegeneracy}). Assume that $\eta^{-1}\ll m\ll \eta^{-2}$ as $m\to\infty$. Then, uniformly for $\sqrt{\frac{\ln{(m\eta)}}{m\eta}}+m^{1/2}\eta\leq x=o\left(\left(m^{-1/2}\eta^{-1}\right)\wedge m^{1/24} \wedge \left(m\eta\right)^{\frac{1}{4}}\right)$,
    \begin{align*}
        \left\lvert\ln\frac{\P\left(S_{\eta}>x\right)}{1-\Phi(x)}\right\rvert\leq c\left(x^3m^{-1/8}+x^2\left(m\eta\right)^{-\frac{1}{2}}+(1+x)m^{-1/8}\left\lvert\ln{\left(m^{-1/8}\right)}\right\rvert+x\left(\sqrt{\frac{\ln{(m\eta)}}{m\eta}}+m^{1/2}\eta\right)\right).
    \end{align*}
    In particular, it implies that
    \begin{align*}
        \sup_{0\leq x=o\left(\left(m^{-1/2}\eta^{-1}\right)\wedge m^{1/24}\wedge\left(m\eta\right)^{\frac{1}{4}}\right)}\left\lvert\frac{\P\left(S_{\eta}>x\right)}{1-\Phi(x)}-1\right\rvert\to 0,\quad \text{as}\quad m\to\infty.
    \end{align*}
    Moreover, the same results also hold when $S_{\eta}$ is replaced by $-S_{\eta}$.
\end{theorem}

Theorems \ref{W} and \ref{S} address the general setting in which no uniform upper bound is imposed on $\Sigma(w)$. Under the additional moment condition stated in Assumption \ref{conditions-4}, the restriction $x=o(m^{1/24})$ can be removed, as demonstrated in the following two theorems. The origins of the respective deviation ranges are discussed in Remark \ref{deviation range} below.

\begin{theorem}\label{W-bound}
    Suppose that $\mathbf{Assumptions}$ \ref{conditions-1}--\ref{conditions-4} hold. Let $w_0\sim\pi_{1,\eta}$ and $h\in\mathcal{C}^2(\R^d,\R)$ with bounded first-order and second-order derivatives satisfying (\ref{variance nondegeneracy}). Assume that $\eta^{-1}\ll m\ll\eta^{-2}$ as $m\to\infty$. Then, uniformly for $\sqrt{\frac{\ln{(m\eta)}}{m\eta}}+m^{1/2}\eta\leq x=o\left(\left(m^{-1/2}\eta^{-1}\right)\wedge \left(m\eta\right)^{\frac{1}{4}}\right)$,
    \begin{align*}
        \left\lvert\ln\frac{\P\left(W_{\eta}>x\right)}{1-\Phi(x)}\right\rvert\leq c\left(x^3m^{-1/2}+x^2\left(m\eta\right)^{-\frac{1}{2}}+(1+x)m^{-1/2}\left\lvert\ln{\left(m^{-1/2}\right)}\right\rvert+x\left(\sqrt{\frac{\ln{(m\eta)}}{m\eta}}+m^{1/2}\eta\right)\right).
    \end{align*}
    In particular, it implies that
    \begin{align*}
        \sup_{0\leq x=o\left(\left(m^{-1/2}\eta^{-1}\right)\wedge \left(m\eta\right)^{\frac{1}{4}}\right)}\left\lvert\frac{\P\left(W_{\eta}>x\right)}{1-\Phi(x)}-1\right\rvert\to 0,\quad \text{as}\quad m\to\infty.
    \end{align*}
    Moreover, the same results also hold when $W_{\eta}$ is replaced by $-W_{\eta}$.
\end{theorem}

\begin{theorem}\label{S-bound}
    Suppose that $\mathbf{Assumptions}$ \ref{conditions-1}--\ref{conditions-4} hold. Let $w_0\sim\pi_{1,\eta}$ and $h\in\mathcal{C}^2(\R^d,\R)$ with bounded first-order and second-order derivatives satisfying (\ref{variance nondegeneracy}). Assume that $\eta^{-1}\ll m\ll \eta^{-2}$ as $m\to\infty$. Then, uniformly for $\sqrt{\frac{\ln{(m\eta)}}{m\eta}}+m^{1/2}\eta\leq x=o\left(\left(m^{-1/2}\eta^{-1}\right)\wedge \left(m\eta\right)^{\frac{1}{4}}\right)$,
    \begin{align*}
        \left\lvert\ln\frac{\P\left(S_{\eta}>x\right)}{1-\Phi(x)}\right\rvert\leq c\left(x^3m^{-1/2}+x^2\left(m\eta\right)^{-\frac{1}{2}}+(1+x)m^{-1/2}\left\lvert\ln{\left(m^{-1/2}\right)}\right\rvert+x\left(\sqrt{\frac{\ln{(m\eta)}}{m\eta}}+m^{1/2}\eta\right)\right).
    \end{align*}
    In particular, it implies that
    \begin{align*}
        \sup_{0\leq x=o\left(\left(m^{-1/2}\eta^{-1}\right)\wedge \left(m\eta\right)^{\frac{1}{4}}\right)}\left\lvert\frac{\P\left(S_{\eta}>x\right)}{1-\Phi(x)}-1\right\rvert\to 0,\quad \text{as}\quad m\to\infty.
    \end{align*}
    Moreover, the same results also hold when $S_{\eta}$ is replaced by $-S_{\eta}$.
\end{theorem}

\begin{rmk}\label{deviation range}
    The moderate deviation ranges obtained in this paper reflect both the scaling structure of the SGD recursion (\ref{SGD}) and the limitations of the present martingale approximation and remainder estimates. Under Assumption \ref{conditions-4}, which ensures that the covariance matrix $\Sigma$ is uniformly bounded, an error term in the martingale estimate is of order $x^3m^{-1/2}$. This term alone allows the classical range $x=o(m^{1/6})$. The more restrictive range in Theorems \ref{W-bound} and \ref{S-bound} arises from the scaling of the remainder terms, particularly from the first remainder term in the decomposition.

    Indeed, the SGD recursion (\ref{SGD}) can be written as
    \begin{align*}
        w_{k+1}=w_k-\eta\nabla P(w_k)+\eta\left(\nabla P(w_k)-\nabla\psi(w_k,\zeta_{k+1})\right).
    \end{align*}
    Thus, over a time interval of length $\eta$, its centered stochastic increment at a fixed state is of order $O_{\P}(\eta)$. In comparison, for the EM scheme with a fixed diffusion coefficient $\sigma$ in \cite{LU} and the SGLD scheme with a fixed temperature $\delta>0$ in \cite{DAI}, the leading stochastic increments are, respectively, $\sqrt{\eta}\sigma \xi_{k+1}$ and $\sqrt{\eta\delta}\xi_{k+1}$, both of order $O_{\P}(\sqrt{\eta})$, where $\xi_{k+1}$ is a standard Gaussian vector.

    These noise scales correspond to different fluctuation normalizations. In the present SGD setting, the normalization factor is $\sqrt{m}$, and the first remainder term is
    \begin{align*}
        \mathcal{R}_{\eta,1}=\frac{f_h(w_m)-f_h(w_0)}{\sqrt{m}\eta}.
    \end{align*}
    For the EM scheme and the SGLD algorithm described above, the normalization factors are $\sqrt{m\eta}$ and $\sqrt{m\eta/\delta}$, respectively, and the corresponding remainders take the form
    \begin{align*}
        \mathcal{R}_{\eta,1}^{\rm EM}=-\frac{f_h^{\rm EM}(w_m)-f_h^{\rm EM}(w_0)}{\sqrt{m\eta}},\quad\mathcal{R}_{\eta,1}^{\rm SGLD}=-\frac{f_h^{\rm SGLD}(w_m)-f_h^{\rm SGLD}(w_0)}{\sqrt{m\eta\delta}},
    \end{align*}
    where $f_h^{\rm EM}$ and $f_h^{\rm SGLD}$ denote the Stein solutions for the associated diffusions.

    The additional factor $\eta^{-1/2}$ in the coefficient of the SGD remainder must be considered together with the concentration of the invariant distribution. Combining the stationary exponential moment estimate in Lemma \ref{wtzsj} below with the uniform gradient bound for the Stein solution (\ref{bound}) yields
    \begin{align*}
        \P\left(\left\lvert\mathcal{R}_{\eta,1}\right\rvert\geq y\right)\leq C\exp\left\{-cm\eta y^2\right\},\quad y>0,
    \end{align*}
    where $C,c>0$ are independent of $m$ and ${\eta}$. Consequently, using the variance nondegeneracy condition (\ref{variance nondegeneracy}) and the standard Gaussian tail bound, we obtain
    \begin{align*}
        \frac{\P\left(\left|\mathcal{R}_{\eta,1}\right|\geq y\sqrt{\mathcal{Y}_{\eta}},\mathcal{Y}_{\eta}\geq\frac{1}{2}\E\mathcal{Y}_{\eta}\right)}{1-\Phi(x)}\leq C\left(1+x\right)\exp\left\{\frac{x^2}{2}-cm\eta y^2\right\},\quad x\geq 0.
    \end{align*}
    This bound motivates a truncation threshold of at least order $x/\sqrt{m\eta}$. Meanwhile, replacing the martingale threshold $x$ by $x\pm y$ changes the logarithm of the normal tail by $O(xy)$ when $x\to\infty$ and $y=o(x)$. This introduces an error of order $\frac{x^2}{\sqrt{m\eta}}$, which requires $x=o\big((m\eta)^{1/4}\big)$. Moreover, the separate estimates for the remaining remainder terms require $y\geq C\sqrt{m}\eta$, introducing the additional error $x\sqrt{m}\eta$. Hence, under Assumption \ref{conditions-4}, the resulting sufficient upper range is
    \begin{align*}
        x=o\left(m^{1/6}\wedge(m\eta)^{1/4}\wedge(\sqrt{m}\eta)^{-1}\right).
    \end{align*}
    Since $\eta^{-1}\ll m\ll \eta^{-2}$,
    \begin{align*}
        \frac{(m\eta)^{1/4}}{m^{1/6}}=(m\eta^3)^{1/12}\to 0,\quad \text{as}\quad\eta\to 0.
    \end{align*}
    The range therefore reduces to $x=o\left((m\eta)^{1/4}\wedge(\sqrt{m}\eta)^{-1}\right)$ as stated in Theorems \ref{W-bound} and \ref{S-bound}.

    When the covariance matrix is allowed to be unbounded, the stopping argument and the corresponding martingale estimate introduce the further error $x^3m^{-1/8}$. This imposes the additional restriction $x=o(m^{1/24})$, leading to $x=o\big(m^{1/24}\wedge(m\eta)^{1/4}\wedge(\sqrt{m}\eta)^{-1}\big)$.
    \end{rmk}

The non-asymptotic normal approximation bounds established in Theorems \ref{W}--\ref{S-bound} allow us to construct $(1-\alpha)$ confidence intervals for $\pi_{1,\eta}(h)$, for a fixed significance level $\alpha\in(0,1)$ and a test function $h$ satisfying the assumptions of the corresponding theorem. These results provide quantitative bounds on the coverage error in terms of the sample size $m$ and the step size $\eta$.

\begin{cor}
Let $\alpha\in(0,1)$ be the significance level and $z_{1-\alpha/2}=\Phi^{-1}(1-\alpha/2)$. Under the assumptions of the applicable theorem among Theorems \ref{W}--\ref{S-bound}, suppose that the corresponding normalization factor is strictly positive almost surely and can be computed from the observations and known quantities. Define
\begin{eqnarray*}
 \mathcal E_{\eta,Y}(\alpha)&=&
 \left[\Pi_\eta(h)-z_{1-\alpha/2} \sqrt{\mathcal Y_\eta/m},\quad \Pi_\eta(h)+z_{1-\alpha/2} \sqrt{\mathcal Y_\eta/m}\right],\\
 \mathcal E_{\eta,V}(\alpha)&=&
 \left[ \Pi_\eta(h)-z_{1-\alpha/2}\sqrt{\mathcal V_\eta/m},\quad \Pi_\eta(h)+z_{1-\alpha/2} \sqrt{\mathcal V_\eta/m}\right].
\end{eqnarray*}
The interval $\mathcal E_{\eta,Y}(\alpha)$ corresponds to Theorem \ref{W} or Theorem \ref{W-bound}, whereas $\mathcal E_{\eta,V}(\alpha)$ corresponds to Theorem \ref{S} or Theorem \ref{S-bound}.

Let $\Delta_{m,\eta}(x)$ denote the right-hand side of the logarithmic tail bound in the applicable theorem, including its multiplicative constant. For large enough $m$, we have
\begin{eqnarray*}
 1-\alpha e^{\Delta_{m,\eta}(z_{1-\alpha/2})}
 \le\mathbb P\big(\pi_{1,\eta}(h)\in\mathcal E_\eta(\alpha)\big)
 \le 1-\alpha e^{-\Delta_{m,\eta}(z_{1-\alpha/2})}.
\end{eqnarray*}
In particular, for fixed $\alpha\in(0,1)$,
\[
\mathbb P\big(\pi_{1,\eta}(h)\in\mathcal E_\eta(\alpha)\big)\to1-\alpha,\quad \text{as}\quad m\to\infty.
\]
\end{cor}

\section{Applications}\label{examples}
The following two examples illustrate the scope of the assumptions. The first has an unbounded gradient-noise covariance and satisfies Assumptions \ref{conditions-1}--\ref{conditions-buchong}. The second satisfies Assumptions \ref{conditions-1}--\ref{conditions-4}. In both examples, we take $h(x)=a^{\rm T}x$ with fixed $a\in\R^d\setminus\{0\}$ and use stationary initialization.

\begin{example}{(Ridge regression with random design).}
Estimating an unknown linear response from sequential noisy observations is a basic task in adaptive system identification and pilot-assisted communications. In an online implementation, each new training observation is used to update the current coefficient estimate. Least-mean-square (LMS) algorithms and their variants are standard tools in adaptive filtering and system identification; see \cite{HAYKIN}. We consider a simplified real-valued model with independent binary training inputs, for which regularized SGD takes the form of the leaky LMS algorithm.

Let $d\geq 2$, and consider the linear regression model
\begin{align*}
    Y=\alpha^{\rm T}\theta+\sigma Z,
\end{align*}
where $\theta\in\R^d$ is the unknown coefficient vector, $\sigma>0$, the coordinates of $\alpha$ are independent Rademacher random variables, and $Z\sim N(0,1)$ is independent of $\alpha$. In the channel-estimation interpretation, $\alpha$ is a known binary pilot vector, $Y$ is the received observation, and $\sigma Z$ represents additive Gaussian noise. Independent copies of $(\alpha,Y)$, independent of the initial state, are used at successive iterations.

For a fixed regularization parameter $\rho>0$, define
\begin{align*}
    \psi(w,(\alpha,Y))=\frac{1}{2}\left(\alpha^{\rm T}w-Y\right)^2+\frac{\rho}{2}\|w\|_2^2.
\end{align*}
The corresponding SGD recursion is
\begin{align*}
    w_{k+1}=\left(1-\eta\rho\right)w_k+\eta \alpha_{k+1}\left(Y_{k+1}-\alpha_{k+1}^{\rm T}w_k\right).
\end{align*}
This is the leaky LMS update, in which the quadratic penalty introduces a shrinkage factor $1-\eta\rho$. Each iteration requires $O(d)$ arithmetic operations and $O(d)$ storage. Classical analyses of its mean-square behavior include \cite{MAYYAS}. For applications to channel estimation, see \cite{OMAR} for regularized least squares in LTE OFDMA systems, and \cite{JO2001} for leaky LMS in DS-CDMA systems.  

We now verify the assumptions of the present paper. Since $\|\alpha\|_2^2=d$, we have
\begin{align*}
    \rho\mathbb{I}_{d\times d}\preceq \nabla^2\psi(w,(\alpha,Y))=\alpha\alpha^{\rm T}+\rho\mathbb{I}_{d\times d}\preceq\left(\rho+d\right) \mathbb{I}_{d\times d}.
\end{align*}
Thus Assumption \ref{conditions-1} holds with $K_1=\rho$ and $L=\rho+d$. At the origin,
\begin{align*}
    \|\nabla\psi(0,(\alpha,Y))\|_2=\|\alpha Y\|_2\leq d\|\theta\|_2+\sigma\sqrt{d}|Z|.
\end{align*}
Since $Z\sim N(0,1)$, this bound  verifies Assumption \ref{conditions-2}. Moreover, using $\E\left(\alpha\alpha^{\rm T}\right)=\mathbb{I}_{d\times d}$, we obtain
\begin{align}\label{eq:example1}
    P(w)=\frac{1}{2}\|w-\theta\|_2^2+\frac{\rho}{2}\|w\|_2^2+\frac{\sigma^2}{2}.
\end{align}
Consequently, $w^*=\frac{\theta}{1+\rho}$ and $\nabla^2 P(w)=\left(1+\rho\right)\mathbb{I}_{d\times d}$. Assumption \ref{conditions-buchong} holds with $\lambda_1=\lambda_2=1+\rho$. To compute the gradient-noise covariance, put $u=w-\theta$. Then
\begin{align}\label{eq Exa}
    \nabla\psi(w,(\alpha,Y))-\nabla P(w)=\left(\alpha\alpha^{\rm T}-\mathbb{I}_{d\times d}\right)u-\sigma Z\alpha.
\end{align}
For $i<j$, let $b_{ij}(u)=u_je_i+u_ie_j$, where $e_i$ is the $i$th coordinate vector. The identity $\left(\alpha\alpha^{\rm T}-\mathbb{I}_{d\times d}\right)u=\sum_{i<j}b_{ij}(u)\alpha_i\alpha_j$ and the orthonormality of the products $\alpha_i\alpha_j$ in $L^2$ yield
\begin{align}\label{eq:Sigma}
    \Sigma(w)=\sigma^2\mathbb{I}_{d\times d}+\sum_{i<j}b_{ij}(u)b_{ij}(u)^{\rm T}=A(w)A(w)^{\rm T}\succeq \sigma^2\mathbb{I}_{d\times d},
\end{align}
where $A(w)$ is the affine matrix with columns $\sigma e_1,\cdots,\sigma e_d$ and $b_{ij}(u)$, $i<j$. We next verify the derivative bounds for the square root $S(w)=\Sigma(w)^{1/2}$. Put $Q=S^{-1}A$, so $QQ^{\rm T}=\mathbb{I}_{d\times d}$. For a unit direction $v$, differentiation of $S^2=AA^{\rm T}$ gives 
\begin{align*}
    S(\nabla_vS)+(\nabla_vS)S=SH_v+H_v^{\rm T}S, \quad H_v=Q(\nabla_vA)^{\rm T}.
\end{align*}
In an orthonormal eigenbasis of $S$, with eigenvalues $s_i\geq \sigma$, the $(i,j)$ entry of $\nabla_vS$ is $\big(s_i(H_v)_{ij}+s_j(H_v)_{ji}\big)/(s_i+s_j)$. Thus $\|\nabla_vS\|_{\rm HS}\leq 2\|H_v\|_{\rm HS}\leq 2\|\nabla_vA\|_{\rm HS}$, uniformly in $w$ and unit $v$. For unit directions $v,z$, a second differentiation gives
\begin{align*}
    S(\nabla_z\nabla_vS)+(\nabla_z\nabla_vS)S=\nabla_z\nabla_v\Sigma-(\nabla_vS)(\nabla_zS)-(\nabla_zS)(\nabla_vS).
\end{align*}
The right-hand side is uniformly bounded because $\Sigma$ is quadratic and $\nabla_vS$ is uniformly bounded. Dividing its entries by $s_i+s_j\geq 2\sigma$ bounds $\nabla_z\nabla_vS$ uniformly. This proves Assumption \ref{conditions-3} with $\lambda=\sigma^2$. Taking traces in (\ref{eq:Sigma}) gives 
\begin{align*}
   {\rm tr}\Sigma(w)=d\sigma^2+u^{\rm T}\E\left(\left(\alpha\alpha^{\rm T}-\mathbb{I}_{d\times d}\right)^2\right)u=d\sigma^2+\left(d-1\right)\|w-\theta\|_2^2.
\end{align*}
Hence the model satisfies Assumptions \ref{conditions-1}--\ref{conditions-buchong}, and its covariance is unbounded for $d\geq 2$. And Assumption \ref{conditions-4} therefore fails.

Since $w^*=\frac{\theta}{1+\rho}$, (\ref{eq:example1}) implies $\nabla P(x)=(1+\rho)(x-w^*)$, and the associated diffusion is
\begin{equation}\label{eq:diffusion1}
 {\rm d}X_t=-(1+\rho)(X_t-w^*)\,{\rm d}t+\sqrt\eta\,\Sigma(X_t)^{1/2}\,{\rm d}B_t.
\end{equation}
For sufficiently small $\eta$, the SGD chain and the diffusion have invariant laws with finite second moments, by Lemma \ref{invariant measures}. Taking expectations in the SDE under stationarity and in the SGD recursion under its invariant law gives $\pi_{1,\eta}(x)=\pi_{2,\eta}(x)=w^*$. Indeed, the drift is $-(1+\rho)(x-w^*)$, and
\[
 \mathbb E_k\big(w_{k+1}\big)=\bigl(1-\eta(1+\rho)\bigr)w_k+\eta\theta.
\]
It follows that
\[
\pi_{1,\eta}(h)=\pi_{2,\eta}(h)=a^{\rm T}w^*=\frac{a^{\rm T}\theta}{1+\rho},\quad
h(x)-\pi_{2,\eta}(h)=a^{\rm T}(x-w^*).
\]
Its generator is
\begin{equation*}\label{eq:generator1}
 \mathcal L f(x)=-(1+\rho)\langle x-w^*,\nabla f(x)\rangle+\frac\eta2\operatorname{tr}\!\left(\Sigma(x)\nabla^2f(x)\right).
\end{equation*}
For $h(x)=a^{\rm T}x$, take $f_h(x)=-\frac1{1+\rho}a^{\rm T}(x-w^*)$ and $\nabla f_h=-\frac{a}{1+\rho}$, $\nabla^2f_h=0$. Then
\begin{equation}\label{eq:solution1}
 \mathcal Lf_h(x)=-(1+\rho)\big\langle x-w^*,-\frac a{1+\rho}\big\rangle
 =a^{\rm T}(x-w^*)=h(x)-\pi_{2,\eta}(h).
\end{equation}

To make the normalization factors explicit, project (\ref{eq:Sigma}) onto $a$ to obtain
\begin{equation}\label{eq:projection1}
 a^{\rm T}\Sigma(x)a=\sigma^2\|a\|_2^2+\sum_{1\le i<j\le d}\left(a_i(x_j-\theta_j)+a_j(x_i-\theta_i)\right)^2.
\end{equation}
For an integer $m\ge1$, we obtain from (\ref{eq:solution1}) and (\ref{eq:projection1}) that
\begin{align*}
 \mathcal Y_\eta
 &=\frac1m\sum_{k=0}^{m-1}\nabla f_h(w_k)^{\rm T}\Sigma(w_k)\nabla f_h(w_k)=\frac1{m(1+\rho)^2}\sum_{k=0}^{m-1}a^{\rm T}\Sigma(w_k)a\nonumber\\
 &=\frac{\sigma^2\|a\|_2^2}{(1+\rho)^2}+\frac1{m(1+\rho)^2}\sum_{k=0}^{m-1}\sum_{1\le i<j\le d}\big(a_i(w_{k,j}-\theta_j)+a_j(w_{k,i}-\theta_i)\big)^2.
\end{align*}
In particular, $\mathcal{Y}_{\eta}\geq\sigma^2\|a\|_2^2/(1+\rho)^2>0$ pathwise. Under stationarity, its expectation has the same lower bound, uniformly in $\eta$, which verifies the variance condition (\ref{variance nondegeneracy}). Since
\[
 w_{k+1}-w_k+\eta\nabla P(w_k)=\eta\left(w_k+\alpha_{k+1}\bigl(Y_{k+1}-\alpha_{k+1}^{\rm T}w_k\bigr)-\theta\right),
\]
the realized normalization factor is
\begin{align*}
 \mathcal V_\eta
 &=\frac1{m\eta^2}\sum_{k=0}^{m-1}\left(\nabla f_h(w_k)^{\rm T}\bigl(w_{k+1}-w_k+\eta\nabla P(w_k)\bigr)\right)^2\nonumber\\
 &=\frac1{m(1+\rho)^2}\sum_{k=0}^{m-1}\left(a^{\rm T}w_k+(a^{\rm T}\alpha_{k+1})\bigl(Y_{k+1}-\alpha_{k+1}^{\rm T}w_k\bigr)-a^{\rm T}\theta\right)^2.
\end{align*}
This allows us to construct asymptotic confidence intervals and perform hypothesis tests for $a^{\rm T}\theta$ using standard normal critical values.
\end{example}

\begin{example}{(Fixed-design Gaussian least squares).}
Linear least-squares models are widely used to calibrate measurement devices from observations at prescribed reference inputs. In accelerometer calibration, the unknown coefficients describe sensitivities, cross-axis responses and offsets; see \cite{DEMILIA, GEIST}. We consider an ideal measurement model with known reference inputs and independent Gaussian errors.

Let $D\in\R^{q\times d}$, $q\geq d$, be a deterministic matrix of full column rank, and suppose that
\begin{align*}
    Y_k=D\theta+\varepsilon_k, \quad k\geq 1,
\end{align*}
where $\theta\in\R^d$ is unknown and $(\varepsilon_k)_{k\geq 1}$ are i.i.d. $ N(0,\sigma^2\mathbb{I}_{q\times q})$, with $\sigma>0$, and independent of the initial state. Each iteration uses a fresh observation block collected at the same reference inputs. Define
\begin{align*}
    \psi(w, Y_k)=\frac{1}{2q}\|Dw-Y_k\|_2^2,\quad H=\frac{1}{q}D^{\rm T}D.
\end{align*}
Then
\begin{align*}
    \nabla\psi(w, Y_k)=H\left(w-\theta\right)-\frac{1}{q}D^{\rm T}\varepsilon_k,\quad\nabla^2\psi(w,Y_k)=H,
\end{align*}
and
\begin{align*}
    P(w)=\frac{1}{2}\left(w-\theta\right)^{\rm T}H\left(w-\theta\right)+\frac{1}{2}\sigma^2.
\end{align*}
Since $H$ is positive definite, $w^*=\theta$, and Assumptions \ref{conditions-1} and \ref{conditions-buchong} hold with $K_1=\lambda_1=\lambda_{\min}(H)$ and $L=\lambda_2=\lambda_{\max}(H)$. Moreover, $\nabla\psi(0,Y_k)$ is Gaussian, so Assumption \ref{conditions-2} holds. Set $\xi_k=\frac{1}{q}D^{\rm T}\varepsilon_k$. Then
\begin{align*}
    \nabla P(w)-\nabla\psi(w,Y_k)=\xi_k,\quad \Sigma(w)=\frac{\sigma^2}{q^2}D^{\rm T}D=\frac{\sigma^2}{q}H,\quad w\in\R^d.
\end{align*}
The map $\Sigma^{1/2}$ is constant, so its first-order and second-order derivatives vanish. Thus Assumption \ref{conditions-3} holds with $\lambda=\frac{\sigma^2}{q}\lambda_{\min}(H)>0$. The vectors $\xi_k$ are i.i.d. Gaussian, and $\xi_{k}$ is independent of $\mathcal{F}_{k-1}$. Since $\|\nabla P(w)-\nabla\psi(w,Y_k)\|_2^l=\|\xi_k\|_2^l$, Assumption \ref{conditions-4} holds with $C_3=1$.

The corresponding SGD recursion is
\begin{align*}
    w_{k+1}-\theta=\left(\mathbb{I}_{d\times d}-\eta H\right)\left(w_k-\theta\right)+\eta\xi_{k+1},\quad k\geq0.
\end{align*}
This is a classical linear stochastic approximation scheme; see \cite{BENVENISTE}. For $0<\eta<2/\lambda_{\max}(H)$, the matrix $\mathbb{I}_{d\times d}-\eta H$ has spectral radius less than one. Its invariant law is
\begin{align*}
    \pi_{1,\eta}=N\left(\theta,\,\frac{\eta\sigma^2}{q}\big(2\mathbb{I}_{d\times d}-\eta H\big)^{-1}\right).
\end{align*}
The associated diffusion is the Ornstein--Uhlenbeck process
\begin{equation*}\label{eq:diffusion2}
    {\rm d}X_t=-H(X_t-\theta)\,{\rm d}t+\sigma\sqrt{\frac\eta q}\,H^{1/2}\,{\rm d}B_t,
\end{equation*}
whose invariant distribution is $\pi_{2,\eta}=N\!\left(\theta,\frac{\eta\sigma^2}{2q}\mathbb I_{d\times d}\right).$ Both invariant laws therefore satisfy $\pi_{1,\eta}(h)=\pi_{2,\eta}(h)=a^{\rm T}\theta$. The diffusion generator is
\begin{equation}\label{eq:generator2}
   \mathcal Lf(x)=-\langle H(x-\theta),\nabla f(x)\rangle+\frac{\eta\sigma^2}{2q}\operatorname{tr}\!\left(H\nabla^2f(x)\right).
\end{equation}
Choose
\begin{equation}\label{eq:linear-solution}
   f_h(x)=-a^{\rm T}H^{-1}(x-\theta),\quad\nabla f_h(x)=-H^{-1}a,\quad\nabla^2 f_h(x)=0,
\end{equation}
substitution into (\ref{eq:generator2}) gives
\[
 \mathcal Lf_h(x)=\langle H(x-\theta),H^{-1}a\rangle=a^{\rm T}(x-\theta)=h(x)-\pi_{2,\eta}(h).
\]
Thus (\ref{eq:linear-solution}) solves the Stein equation $\mathcal Lf_h=h-\pi_{2,\eta}(h)$.

Since $\Sigma(w)=\sigma^2H/q$, we can obtain
\begin{eqnarray*}
 \mathcal Y_\eta
 =\frac{\sigma^2}{q}\,a^{\rm T}H^{-1}a,\quad
 \mathcal V_\eta
 =\frac1m\sum_{k=0}^{m-1}\left(\frac1q a^{\rm T}H^{-1}D^{\rm T}Y_{k+1}-a^{\rm T}\theta\right)^2,
\end{eqnarray*}
where $\mathcal{Y}_{\eta}$ is a positive constant independent of $\eta$, so the variance condition (\ref{variance nondegeneracy}) holds.
\end{example}

\section{Preliminary propositions}\label{propositions}

To establish a rigorous analytical framework for subsequent theoretical analysis, this section first adopts the Stein equation to derive a critical decomposition formula, followed by the construction of auxiliary propositions that underpin the theoretical derivations in the subsequent sections.

\subsection{The key decomposition}
To derive the main targeted results, we develop a decomposition strategy to decompose $\sqrt{m}\left(\Pi_{\eta}(h)-\pi_{1,\eta}(h)\right)$ into the sum of a martingale difference sequence and four asymptotically negligible remainder terms, as presented formally in (\ref{decomposition}). Similar decomposition can be found in \cite{LU,TEH}.

Starting from the Stein equation (\ref{Stein}), we have
\begin{align*}
    \Pi_{\eta}(h)-\pi_{2,\eta}(h)
    &=\frac{1}{m}\sum_{k=0}^{m-1}\big(h(w_k)-\pi_{2,\eta}(h)\big)=\frac{1}{m\eta}\sum_{k=0}^{m-1}\mathcal{L}f_h(w_k)\eta\\
    &=\frac{1}{m\eta}\sum_{k=0}^{m-1}\left(\mathcal{L}f_h(w_k)\eta-\big(f_h(w_{k+1})-f_h(w_k)\big)\right)+\frac{1}{m\eta}\sum_{k=0}^{m-1}\big(f_h(w_{k+1})-f_h(w_k)\big)\\
    &=\frac{1}{m\eta}\big(f_h(w_m)-f_h(w_0)\big)+\frac{1}{m\eta}\sum_{k=0}^{m-1}\left(\mathcal{L}f_h(w_k)\eta-\big(f_h(w_{k+1})-f_h(w_k)\big)\right).
\end{align*}
Denote $\triangle w_k=w_{k+1}-w_k,\;k=0,\cdots,m-1$. Notice that $\triangle w_k=-\eta\nabla\psi(w_k,\zeta_{k+1})$, and using (\ref{Lf(x)}) together with the Taylor expansion, we obtain
\begin{align*}
    &\mathcal{L}f_h(w_k)\eta-\big(f_h(w_{k+1})-f_h(w_k)\big)\\
    =&-\eta\big<\nabla P(w_k),\nabla f_h(w_k)\big>+\frac{1}{2}\eta^2\big<\Sigma(w_k),\nabla^2f_h(w_k)\big>_{\rm{HS}}-\big<\nabla f_h(w_k),\triangle w_k\big>\\
    &-\int_0^1\int_0^1s\big<\nabla^2f_h(w_k+ss^{\prime}\triangle w_k),\triangle w_k\triangle w_k^{\rm T}\big>_{\rm{HS}}\rm{d}s^{\prime}\rm{d}s\\
    =&-\eta\big<\nabla f_h(w_k),\nabla P(w_k)-\nabla\psi(w_k,\zeta_{k+1})\big>+\frac{1}{2}\eta^2\big<\Sigma(w_k),\nabla^2f_h(w_k)\big>_{\rm{HS}}\\&-\int_0^1\int_0^1s\big<\nabla^2f_h(w_k+ss^{\prime}\triangle w_k),\triangle w_k\triangle w_k^{\rm T}\big>_{\rm{HS}}\rm{d}s^{\prime}\rm{d}s.
\end{align*}
Consequently,
\begin{align*}
    \Pi_{\eta}(h)-\pi_{2,\eta}(h)
    =&-\frac{1}{m}\sum_{k=0}^{m-1}\big<\nabla f_h(w_k),\nabla P(w_k)-\nabla\psi(w_k,\zeta_{k+1})\big>\\
    &+\frac{1}{m\eta}\left(f_h(w_m)-f_h(w_0)\right)+\frac{\eta}{2m}\sum_{k=0}^{m-1}\big<\Sigma(w_k),\nabla^2f_h(w_k)\big>_{\rm{HS}}\\&-\frac{1}{m\eta}\sum_{k=0}^{m-1}\int_0^1\int_0^1s\big<\nabla^2f_h(w_k+ss^{\prime}\triangle w_k),\triangle w_k\triangle w_k^{\rm T}\big>_{\rm{HS}}\rm{d}s^{\prime}\rm{d}s.
\end{align*}
Recall $\mathcal{F}_{k}=\sigma(w_0,\zeta_i,1\leq i\leq k)$, then $\left(-\frac{1}{\sqrt{m}}\big<\nabla f_h(w_k),\nabla P(w_k)-\nabla\psi(w_k,\zeta_{k+1})\big>,\mathcal{F}_{k+1}\right)_{k\geq 0}$ forms a sequence of martingale differences. From the above expansion, we extract the leading martingale term as follows:
\begin{align*}
    \mathcal{H}_m=-\frac{1}{\sqrt{m}}\sum_{k=0}^{m-1}\big<\nabla f_h(w_k),\nabla P(w_k)-\nabla\psi(w_k,\zeta_{k+1})\big>.
\end{align*}
Accordingly, we define the total remainder term $\mathcal{R}_{\eta}$ as the difference between the normalized error and the leading martingale term, which yields the core decomposition formulas
\begin{align}\label{decomposition}
    \sqrt{m}\left(\Pi_{\eta}(h)-\pi_{1,\eta}(h)\right)=\sqrt{m}\left(\Pi_{\eta}(h)-\pi_{2,\eta}(h)+\pi_{2,\eta}(h)-\pi_{1,\eta}(h)\right)=\mathcal{H}_m+\mathcal{R}_{\eta},
\end{align}
where $\mathcal{R}_{\eta}=\sum_{i=1}^{4}\mathcal{R}_{\eta,i}$, with
\begin{align*}
    &\mathcal{R}_{\eta,1}=\frac{1}{\sqrt{m}\eta}\left(f_h(w_m)-f_h(w_0)\right);\quad
    \mathcal{R}_{\eta,2}=\frac{\eta}{2\sqrt{m}}\sum_{k=0}^{m-1}\big<\nabla^2f_h(w_k),\Sigma(w_k)\big>_{\rm{HS}};\\
    &\mathcal{R}_{\eta,3}=-\frac{1}{\sqrt{m}\eta}\sum_{k=0}^{m-1}\int_0^1\int_0^1s\big<\nabla^2f_h(w_k+ss^{\prime}\triangle w_k),\triangle w_k\triangle w_k^{\rm T}\big>_{\rm{HS}}\rm{d}s^{\prime}\rm{d}s;\\
    &\mathcal{R}_{\eta,4}=\sqrt{m}\left(\pi_{2,\eta}(h)-\pi_{1,\eta}(h)\right).
\end{align*}
As outlined above, the remainder term $\mathcal{R}_{\eta,1}$ is controlled by the stationary exponential moment estimate of the Markov chain $(w_k)_{k\geq 0}$ in Lemma \ref{wtzsj}, whereas $\mathcal{R}_{\eta,2}$ and $\mathcal{R}_{\eta,3}$ are handled via Assumption \ref{conditions-2}, Lemma \ref{ewk2}, and standard asymptotic analysis techniques. Furthermore, $\mathcal{R}_{\eta,4}$ is governed by the approximation error between the invariant measures $\pi_{1,\eta}$ and $\pi_{2,\eta}$ in Lemma \ref{pi2-pi1}. A comprehensive analysis of these bounds is provided in Proposition \ref{remainder}.

\subsection{Preliminary propositions}
This subsection collects several auxiliary propositions that are essential for the proofs of our main results. We first establish the ergodicity of the continuous-time process $(X_t)_{t\geq 0}$ and the discrete-time sequence $(w_k)_{k\geq 0}$.

\begin{lem}\label{invariant measures}
Under {\bf Assumptions \ref{conditions-1}--\ref{conditions-3}}, for all sufficiently small $\eta>0$, the SGD chain $(w_k)_{k\geq0}$ and the diffusion (\ref{SDE}) are both exponentially ergodic, with invariant measures $\pi_{1,\eta}$ and $\pi_{2,\eta}$, respectively.
\end{lem}

\begin{proof}
    We first establish the exponential ergodicity of the continuous-time process $(X_t)_{t\geq 0}$. Under Assumptions \ref{conditions-1} and \ref{conditions-3}, it is easy to verify the irreducibility of $(X_t)_{t\geq 0}$. Consider the Lyapunov function $V(x)=\Arrowvert x\Arrowvert_2^2+1,\;x\in\R^d$. Applying the infinitesimal generator (\ref{Lf(x)}) of SDE (\ref{SDE}) to $V(x)$, and using (\ref{nabla-psi-2}), (\ref{Px2}) and Assumption \ref{conditions-2}, we obtain
    \begin{align*}
        \mathcal{L}V(x)
        &=2\langle-\nabla P(x), x\rangle+\eta\langle \Sigma(x), \mathbb{I}_{d\times d}\rangle_{\rm HS}\leq 2\langle-\nabla P(x), x\rangle+\eta\E_{\zeta\sim \nu}\Arrowvert\nabla\psi(x, \zeta)\Arrowvert_2^2\\
        &\leq 2\left(-\frac{K_1}{2}\Arrowvert x\Arrowvert_2^2+\frac{1}{2K_1}\Arrowvert\nabla P(0)\Arrowvert_2^2\right)+\eta\left(2L^2\Arrowvert x\Arrowvert_2^2+2\E\Arrowvert\nabla\psi(0,\zeta)\Arrowvert_2^2\right)\\
        &\leq -\left(K_1-2L^2\eta\right)\Arrowvert x\Arrowvert_2^2+C,
    \end{align*}
    where $C=\frac{1}{K_1}\Arrowvert\nabla P(0)\Arrowvert_2^2+2C_2^2\eta>0$. By choosing $\eta$ sufficiently small such that $K_1-2L^2\eta\geq\frac{K_1}{2}>0$,
    \begin{align*}
        \mathcal{L}V(x)\leq -\frac{K_1}{2}V(x)+\left(C+\frac{K_1}{2}\right)\leq -\frac{K_1}{4}V(x)+\left(C+\frac{K_1}{2}\right)\mathbb{I}_{\left\{\Arrowvert x\Arrowvert_2\leq\sqrt{4C/K_1+1}\right\}}.
    \end{align*}
    According to Theorem 6.1 in \cite{MEYN}, $(X_t)_{t\geq 0}$ is exponentially ergodic with a unique invariant measure $\pi_{2,\eta}$, meaning there exist positive constants $C'$ and $c'$ such that
    \begin{align}\label{SDEergo}
        \sup_{|h|\leq V}\left\lvert\E h(X_t^x)-\pi_{2,\eta}(h)\right\rvert\leq C'V(x)e^{-c't}.
    \end{align}

    Next, we turn to the exponential ergodicity of the discrete-time sequence $(w_k)_{k\geq 0}$. Taking the conditional expectation of $V(w_{k+1})$, we have
    \begin{align}\label{ee}
        \E_k\left(V(w_{k+1})\right)
        &=\E_k\left(\Arrowvert w_k-\eta\nabla\psi(w_k, \zeta_{k+1})\Arrowvert_2^2\right)+1\nonumber\\
        &=\Arrowvert w_k\Arrowvert_2^2+2\eta\left\langle w_k,-\E_k\left(\nabla\psi(w_k, \zeta_{k+1})\right)\right\rangle+\eta^2\E_k\Arrowvert\nabla\psi(w_k, \zeta_{k+1})\Arrowvert_2^2+1\nonumber\\
        &=\Arrowvert w_k\Arrowvert_2^2+2\eta\langle w_k,-\nabla P(w_k)\rangle+\eta^2\E_k\Arrowvert\nabla\psi(w_k, \zeta_{k+1})\Arrowvert_2^2+1\nonumber\\
        &\leq\Arrowvert w_k\Arrowvert_2^2+2\eta\left(-\frac{K_1}{2}\Arrowvert w_k\Arrowvert_2^2+\frac{1}{2K_1}\Arrowvert\nabla P(0)\Arrowvert_2^2\right)+\eta^2\left(2L^2\Arrowvert w_k\Arrowvert_2^2+2\E_k\Arrowvert\nabla\psi(0,\zeta_{k+1})\Arrowvert_2^2\right)+1\nonumber\\
        &=\left(1-K_1\eta+2L^2\eta^2\right)\Arrowvert w_k\Arrowvert_2^2+\frac{1}{K_1}\eta\Arrowvert\nabla P(0)\Arrowvert_2^2+2C_2^2\eta^2+1\nonumber\\
        &=\left(1-K_1\eta+2L^2\eta^2\right)V(w_k)+K_1\eta-2L^2\eta^2+\frac{1}{K_1}\eta\Arrowvert\nabla P(0)\Arrowvert_2^2+2C_2^2\eta^2\nonumber\\
        &\leq \left(1-\frac{K_1}{2}\eta\right)V(w_k)+b\eta\leq \left(1-\frac{K_1}{4}\eta\right)V(w_k)+b\eta\mathbb{I}_{D}(w_k),
    \end{align}
    where we choose $\eta_0>0$ such that for any $\eta\leq\eta_0$, $1-K_1\eta+2L^2\eta^2\leq 1-\frac{K_1}{2}\eta<1$. Here, $b=K_1+\frac{1}{K_1}\Arrowvert\nabla P(0)\Arrowvert_2^2+2C_2^2\eta$, and $D=\left\{x\in\R^d,\,\Arrowvert x\Arrowvert_2^2\leq\frac{4b}{K_1}-1\right\}$ is compact. By (29) in \cite{ROBERTS}, we deduce that for sufficiently small $\eta>0$, $(w_k)_{k\geq 0}$ is exponentially ergodic with a unique invariant measure $\pi_{1,\eta}$. Furthermore, similar to the argument in (A.3) of \cite{XING}, one can derive from (\ref{ee}) that, there exist positive constants $C''$ and $c''$ such that, for every deterministic initial state $w_0$,
    \begin{equation*}
        \sup_{|h|\leq V}\left|\mathbb{E}h(w_{k})-\pi_{1,\eta}(h)\right|\leq C''\eta^{-1}V(w_0)e^{-c''k\eta}.
        \qedhere
    \end{equation*}
\end{proof}

We now present three lemmas that will be used to establish the deviation bound for the total remainder $\mathcal{R}_{\eta}$. In the setting where diffusion matrix $\Sigma(w)$ is unbounded, the introduction of stopping times becomes necessary, and Lemma \ref{ewk2} also plays an essential role in verifying condition (\ref{A2}) of Proposition \ref{CMD}.

\begin{lem}\label{ewk2}
    Suppose that {\bf Assumptions \ref{conditions-1}} and {\bf \ref{conditions-2}} hold. Let $\gamma>0$ and $\eta_0>0$ be sufficiently small, and assume that $\sup_{0<\eta\leq\eta_0}\E\exp\left\{\gamma\|w_0\|_2^2\right\}<\infty$. Then there exists a positive constant $C_5$, independent of $k$ and $\eta$, such that
    \begin{align*}
        \sup_{0<\eta\leq\eta_0}\sup_{k\geq 0}\E\left(\exp\left\{\gamma\Arrowvert w_k\Arrowvert_2^2\right\}\right)\leq C_5.
    \end{align*}
\end{lem}

\begin{proof}
    For sufficiently small $\gamma>0$ and $\eta>0$, the SGD recursion (\ref{SGD}), together with (\ref{nabla-psi-2}) and (\ref{x-2}), yields
    \begin{align*}
        &\E\left(\exp\left\{\gamma\Arrowvert w_{k+1}\Arrowvert_2^2\right\}\right)\\
        =&\E\left(\exp\left\{\gamma\left(\Arrowvert w_k\Arrowvert_2^2+2\eta\left<w_k,-\nabla\psi(w_k,\zeta_{k+1})\right>+\eta^2\Arrowvert\nabla\psi(w_k,\zeta_{k+1})\Arrowvert_2^2\right)\right\}\right)\\
        \leq&\E\left(\exp\left\{\left(1-K_1\eta+2L^2\eta^2\right)\gamma\Arrowvert w_k\Arrowvert_2^2+\left(\frac{\eta}{K_1}+2\eta^2\right)\gamma\Arrowvert\nabla\psi(0,\zeta_{k+1})\Arrowvert_2^2\right\}\right)\\
        \leq&\E\left(\exp\left\{\left(1-\frac{1}{2}K_1\eta\right)\gamma\Arrowvert w_k\Arrowvert_2^2\right\}\right)\times\E\left(\exp\left\{\left(\frac{\eta}{K_1}+2\eta^2\right)\gamma\Arrowvert\nabla\psi(0,\zeta_{k+1})\Arrowvert_2^2\right\}\right),
    \end{align*}
    where the last inequality follows by taking $\eta$ sufficiently small so that
    $$
    1-K_1\eta+2L^2\eta^2\leq 1-\frac{1}{2}K_1\eta\in(0,1).
    $$
    We estimate the two factors separately. H\"older's inequality gives
    \begin{align*}
        \E\left(\exp\left\{\left(1-\frac{1}{2}K_1\eta\right)\gamma\|w_k\|_2^2\right\}\right)
        \leq&\left(\E\left(\exp\left\{\frac{1}{1-\frac{1}{2}K_1\eta}\cdot\left(1-\frac{1}{2}K_1\eta\right)\gamma\|w_k\|_2^2\right\}\right)\right)^{1-\frac{1}{2}K_1\eta}\cdot1\\
        =&\left(\E\left(\exp\left\{\gamma\|w_k\|_2^2\right\}\right)\right)^{1-\frac{1}{2}K_1\eta}.
    \end{align*}
    Next, set $t=\left(\frac{\eta}{K_1}+2\eta^2\right)\gamma$. For sufficiently small $\eta$, we have $t<K_2$, and Assumption \ref{conditions-2} gives
    \begin{align*}
        &\E\left(\exp\left\{\left(\frac{\eta}{K_1}+2\eta^2\right)\gamma\|\nabla\psi(0,\zeta_{k+1})\|_2^2\right\}\right)=\E\Big(\exp\left\{t\|\nabla\psi(0,\zeta_{k+1})\|_2^2\right\}\Big)\\
        \leq &\left(\E\left(\exp\left\{\frac{K_2}{t}\cdot t\|\nabla\psi(0,\zeta_{k+1})\|_2^2\right\}\right)\right)^{\frac{t}{K_2}}=\left(\E\Big(\exp\left\{K_2\|\nabla\psi(0,\zeta_{k+1})\|_2^2\right\}\Big)\right)^{\frac{t}{K_2}}\leq C_1^{\frac{1}{K_2}\left(\frac{\eta}{K_1}+2\eta^2\right)\gamma}.
    \end{align*}
    Thus there exists a constant $C>0$, independent of $k$ and $\eta$, such that
    \begin{equation*}
    \begin{aligned}[b]
        \E\left(\exp\left\{\gamma\|w_{k+1}\|_2^2\right\}\right)
        \leq& C_1^{\frac{1}{K_2}\left(\frac{\eta}{K_1}+2\eta^2\right)\gamma}\left(\E\left(\exp\left\{\gamma\|w_k\|_2^2\right\}\right)\right)^{1-\frac{1}{2}K_1\eta}\\
        \leq& C^{\eta}\left(\E\left(\exp\left\{\gamma\|w_k\|_2^2\right\}\right)\right)^{1-\frac{1}{2}K_1\eta}
        \leq C^{\eta\cdot\frac{2}{K_1\eta}}\left(\E\left(\exp\left\{\gamma\|w_0\|_2^2\right\}\right)\right)^{\left(1-\frac{1}{2}K_1\eta\right)^{k+1}}\leq C_5.
    \end{aligned}
    \qedhere
    \end{equation*}
\end{proof}
    
\begin{lem}\label{pi2-pi1}
    Suppose that {\bf Assumptions \ref{conditions-1}--\ref{conditions-buchong}} hold. For $w_0\sim\pi_{1,\eta}$, $h\in\mathcal{C}^2(\R^d,\R)$ with bounded first-order and second-order derivatives, and all sufficiently small $\eta>0$, there exists a positive constant $C$, independent of $\eta$, such that
    \begin{align}
        \left\lvert\pi_{2,\eta}(h)-\pi_{1,\eta}(h)\right\rvert\leq C\eta.
    \end{align}
\end{lem}

\begin{proof}
Let $(\omega_k)_{k\geq 0}$ be the Markov chain with initial value
$\omega_0 \sim \pi_{1,\eta}$. The Taylor expansion implies that
\begin{align}\label{ori}
0=& \mathbb{E}\bigl(f_{h}(\omega_1)-f_{h}(\omega_0)\bigr) \notag\\
=& \mathbb{E}\left(\left\langle \nabla f_{h}(\omega_0),\Delta\omega_0\right\rangle+\int_0^1\int_0^1s\left\langle\nabla^2 f_{h}(\omega_0+ss'\Delta\omega_0),\Delta\omega_0\Delta\omega_0^{{\rm T}}
    \right\rangle_{\mathrm{HS}}\,{\rm d}s\,{\rm d}s'\right) \notag\\
=& \mathbb{E}\big(\left\langle \nabla f_{h}(\omega_0),\Delta\omega_0\right\rangle\big)+
    \frac{1}{2}\eta^{2}\mathbb{E}\big(\left\langle\nabla^2 f_{h}(\omega_0),\Sigma(\omega_{0})\right\rangle_{\mathrm{HS}}\big) \notag\\
&+\mathbb{E}\left(\int_0^1\int_0^1s\left\langle\nabla^2 f_{h}(\omega_0+ss'\Delta\omega_0),\Delta\omega_0\Delta\omega_0^{{\rm T}}\right\rangle_{\mathrm{HS}}\,{\rm d}s\,{\rm d}s'\right)
-\frac{1}{2}\eta^{2}\mathbb{E}\big(\left\langle\nabla^2 f_{h}(\omega_0),\Sigma(\omega_{0})\right\rangle_{\mathrm{HS}}\big),
\end{align}
where $\Delta\omega_0=\omega_1-\omega_0.$ Following (\ref{dif}), one obtains
\begin{align*}
\mathbb{E}\big(\left\langle\nabla f_{h}(\omega_0),\Delta\omega_0\right\rangle\big)
=\mathbb{E}\big(\left\langle\nabla f_{h}(\omega_0),\mathbb{E}_0(\Delta\omega_0)\right\rangle\big)
=\eta\mathbb{E}\big(\left\langle\nabla f_{h}(\omega_0),-\nabla P(\omega_0)\right\rangle\big).
\end{align*}

Recall the generator of $(X_t)_{t\geq 0}$,
\[
\mathcal{L}f_{h}(\omega_0)
=\left\langle-\nabla P(\omega_0),\nabla f_{h}(\omega_0)\right\rangle+\frac{1}{2}\eta\left\langle\Sigma(\omega_0),\nabla^2 f_{h}(\omega_0)\right\rangle_{\mathrm{HS}}.
\]
Combining the equalities above with (\ref{ori}), for $h\in\mathcal{C}^2(\R^d,\R)$ with bounded first-order and second-order derivatives, we obtain
\begin{align*}
\mathbb{E}\big(h(\omega_0)-\pi_{2,\eta}(h)\big)
=\mathbb{E}(\mathcal{L}f_{h}(\omega_0)) \notag=&-\frac{1}{\eta}\mathbb{E}\left(\int_0^1\int_0^1s\left\langle\nabla^2 f_{h}(\omega_0+ss'\Delta\omega_0),\Delta\omega_0\Delta\omega_0^{{\rm T}}\right\rangle_{\mathrm{HS}}\,{\rm d}s\,{\rm d}s'\right)\\
&+\frac{1}{2}\eta\mathbb{E}\big(\left\langle\nabla^2 f_{h}(\omega_0),\Sigma(\omega_{0})\right\rangle_{\mathrm{HS}}\big).
\end{align*}
Then one can write by Lemma \ref{regu}, (\ref{dif}), (\ref{nabla-psi-2}) and Lemma \ref{ewk2}
\begin{align*}
&\left\|\mathbb{E}\left(\int_0^1\int_0^1s\left\langle\nabla^2 f_{h}(\omega_0+ss'\Delta\omega_0),\Delta\omega_0\Delta\omega_0^{\rm T}\right\rangle_{\mathrm{HS}}\,{\rm d}s\,{\rm d}s'\right)\right\|_{2}\\
\leq&C\mathbb{E}\left(\|\Delta\omega_0\|_{2}^{2}\right)=C\eta^{2}\mathbb{E}\left(\|\nabla\psi(w_{0},\zeta_1)\|_{2}^{2}\right)
\leq C\eta^{2}\mathbb{E}\left(\|w_{0}\|_{2}^{2}+\|\nabla\psi(0,\zeta_1)\|_{2}^{2}\right)\leq C\eta^{2},
\end{align*}
whereas
\begin{align*}
\left\|\frac{1}{2}\eta\mathbb{E}\left(\left\langle\nabla^2 f_{h}(\omega_0),\Sigma(\omega_{0})\right\rangle_{\mathrm{HS}}\right)\right\|_{2}
\leq C\eta\mathbb{E}\big(\|w_{0}\|_{2}^{2}+\|\nabla\psi(0,\zeta_1)\|_{2}^{2}\big)\leq C\eta.
\end{align*}
Thus we have $\left\lvert\pi_{1,\eta}(h)-\pi_{2,\eta}(h)\right\rvert\leq C\eta$. And the proof is complete.
\end{proof}

\begin{lem}\label{wtzsj}
    Suppose that {\bf Assumptions} {\bf \ref{conditions-1}}, {\bf \ref{conditions-2}} and {\bf \ref{conditions-buchong}} hold. There exist constants $\eta_0>0$, $\kappa>0$ and $C_V>0$, independent of $\eta$, such that, for every $0<\eta\leq \eta_0$ ,
    \begin{align*}
        \int_{\R^d} \exp\left\{\frac{\kappa}{\eta}\|w-w^*\|_2^2\right\}\pi_{1,\eta}({\rm d}w)\leq C_V.
    \end{align*}
    Consequently, for every $r>0$,
    \begin{align*}
        \pi_{1,\eta}\big(\|w-w^*\|_2\geq r\big)\leq C_{V}e^{-\kappa r^2/\eta}.
    \end{align*}
\end{lem}

\begin{proof}
Note $\mathcal{F}_{k}=\sigma(w_0,\zeta_i,1\leq i\leq k)$ and $\E_k(\cdot)=\E(\cdot\mid\mathcal{F}_k)$. For $k\ge 0$, write
\begin{align*}
 e_k=w_k-w^*,\quad
 D_{k+1}=\nabla\psi(w^*+e_k,\zeta_{k+1})-\nabla\psi(w^*,\zeta_{k+1}),\quad
 b_{k+1}=\nabla\psi(w^*,\zeta_{k+1}).
\end{align*}
Then $e_k$ is $\mathcal{F}_k$-measurable and
\begin{align}\label{R11}
    e_{k+1}=e_k-\eta\left(D_{k+1}+b_{k+1}\right).
\end{align}
Since $w^*$ is the unique minimizer of $P(w)$, and $\zeta_{k+1}$ is independent of $\mathcal{F}_k$, $\E_kb_{k+1}=\nabla P(w^*)=0$.

We first establish exponential moment bounds for $b_{k+1}$. Applying (\ref{Lip}),
$$\|b_{k+1}\|_2^2\leq 2L^2\|w^*\|_2^2+2\|\nabla\psi(0,\zeta_{k+1})\|_2^2.$$
Set $\delta_b=K_2/2$ and $K_b=C_1\exp\left\{K_2L^2\|w^*\|_2^2\right\}$. Assumption \ref{conditions-2} then gives
\begin{align}\label{R12}
    \E_k\exp\left\{\delta_b\|b_{k+1}\|_2^2\right\}\leq \E_k\exp\left\{2L^2\delta_b\|w^*\|_2^2+2\delta_b\|\nabla\psi(0,\zeta_{k+1})\|_2^2\right\}\leq K_b.
\end{align}
We next derive a conditional sub-Gaussian bound for linear functionals of $b_{k+1}$. Let $u_k$ be any $\mathcal{F}_k$-measurable vector, and set $Z_{k+1}=\big<u_k,b_{k+1}\big>$. Since $e^z\leq 1+z+\frac{1}{2}z^2e^{|z|},\,z\in\R$, and $\E_kZ_{k+1}=0$,
\begin{align}\label{R13}
    \E_ke^{Z_{k+1}}\leq 1+\frac{1}{2}\E_k\left(Z_{k+1}^2e^{|Z_{k+1}|}\right).
\end{align}
Moreover, $Z_{k+1}^2\leq\|u_k\|_2^2\|b_{k+1}\|_2^2$ and $|Z_{k+1}|\leq \frac{\|u_k\|_2^2}{2\delta_b}+\frac{\delta_b}{2}\|b_{k+1}\|_2^2$. It follows that
\begin{align*}
    \E_k\left(Z_{k+1}^2e^{|Z_{k+1}|}\right)&\leq\E_k\left(\|u_k\|_2^2\|b_{k+1}\|_2^2\exp\left\{\frac{\|u_k\|_2^2}{2\delta_b}+\frac{\delta_b}{2}\|b_{k+1}\|_2^2\right\}\right)\\
    &=\|u_k\|_2^2\exp\left\{\frac{\|u_k\|_2^2}{2\delta_b}\right\}\E_k\left(\|b_{k+1}\|_2^2\exp\left\{\frac{\delta_b}{2}\|b_{k+1}\|_2^2\right\}\right)\\
    &\leq\frac{2}{e\delta_b}\|u_k\|_2^2\exp\left\{\frac{\|u_k\|_2^2}{2\delta_b}\right\}\E_k\exp\left\{\delta_b\|b_{k+1}\|_2^2\right\},
\end{align*}
where the last inequality comes from $r^2e^{\delta_br^2/2}\leq \frac{2}{e\delta_b}e^{\delta_br^2},\,r\geq0$. Combining this bound with (\ref{R12}) and (\ref{R13}), gives
\begin{align*}
    \E_ke^{Z_{k+1}}\leq 1+\frac{K_b}{e\delta_b}\|u_k\|_2^2\exp\left\{\frac{\|u_k\|_2^2}{2\delta_b}\right\}.
\end{align*}
Using $1+Ate^{Bt}\leq e^{(A+B)t}$ for any constants $A,\,B,\,t\geq0$, we conclude that
\begin{align}\label{R14}
    \E_k\exp\left\{\big<u_k,b_{k+1}\big>\right\}\leq \exp\left\{C_b\|u_k\|_2^2\right\},\quad C_b=\frac{K_b}{e\delta_b}+\frac{1}{2\delta_b}.
\end{align}

Next, Assumption \ref{conditions-1} further implies $\big<e_k,\,D_{k+1}\big>\geq K_1\|e_k\|_2^2$ and $\|D_{k+1}\|_2\leq L\|e_k\|_2$, and then
\begin{align}\label{R15}
    \|e_{k+1}\|_2^2&=\|e_k-\eta\left(D_{k+1}+b_{k+1}\right)\|_2^2=\|e_k\|_2^2-2\eta\big<e_k,D_{k+1}+b_{k+1}\big>+\eta^2\|D_{k+1}+b_{k+1}\|_2^2\nonumber\\
    &\leq \|e_k\|_2^2-2\eta K_1\|e_k\|_2^2-2\eta\big<e_k,b_{k+1}\big>+2\eta^2L^2\|e_k\|_2^2+2\eta^2\|b_{k+1}\|_2^2\nonumber\\
    &=\left(1-2K_1\eta+2L^2\eta^2\right)\|e_k\|_2^2-2\eta\big<e_k,b_{k+1}\big>+2\eta^2\|b_{k+1}\|_2^2.
\end{align}
Fix $\kappa>0$ below and define $V_{\eta}(e)=\exp\left\{\frac{\kappa}{\eta}\|e\|_2^2\right\}$. By (\ref{R15}) and the conditional Cauchy-Schwarz inequality,
\begin{align}\label{R16}
    &\E_kV_{\eta}(e_{k+1})\nonumber\\
    \leq&\exp\left\{\frac{\kappa}{\eta}\left(1-2K_1\eta+2L^2\eta^2\right)\|e_k\|_2^2\right\}\times\E_k\exp\left\{-2\kappa\big<e_k,b_{k+1}\big>+2\kappa\eta\|b_{k+1}\|_2^2\right\}\nonumber\\
    \leq&\exp\left\{\frac{\kappa}{\eta}\left(1-2K_1\eta+2L^2\eta^2\right)\|e_k\|_2^2\right\}\times\left(\E_k\exp\left\{-4\kappa\big<e_k,b_{k+1}\big>\right\}\right)^{1/2}\left(\E_k\exp\left\{4\kappa\eta\|b_{k+1}\|_2^2\right\}\right)^{1/2}.
\end{align}
Take $u_k=-4\kappa e_k$, and (\ref{R14}) yields $\left(\E_k\exp\left\{-4\kappa\big<e_k,b_{k+1}\big>\right\}\right)^{1/2}\leq\exp\left\{8C_b\kappa^2\|e_k\|_2^2\right\}$. Let $4\kappa\eta\leq\delta_b$, conditional Jensen's inequality and (\ref{R12}) give
\begin{align*}
    \left(\E_k\exp\left\{4\kappa\eta\|b_{k+1}\|_2^2\right\}\right)^{1/2}&=\left(\E_k\left(\exp\left\{\delta_b\|b_{k+1}\|_2^2\right\}\right)^{4\kappa\eta/\delta_b}\right)^{1/2}\leq\left(\E_k\exp\left\{\delta_b\|b_{k+1}\|_2^2\right\}\right)^{2\kappa\eta/\delta_b}\\
    &\leq K_b^{2\kappa\eta/\delta_b}=\exp\left\{\frac{2\kappa\ln{K_b}}{\delta_b}\eta\right\}.
\end{align*}
Set $C_0=2\kappa\ln{K_b}/\delta_b$. Then (\ref{R16}) yields
\begin{align}\label{R17}
    \E_kV_{\eta}(e_{k+1})\leq\exp\left\{C_0\eta\right\}\exp\left\{\left(\frac{\kappa}{\eta}-2K_1\kappa+2L^2\kappa\eta+8C_b\kappa^2\right)\|e_k\|_2^2\right\}.
\end{align}
Choose $0<\kappa\leq\frac{K_1}{16C_b}$ and
\begin{align}\label{R18}
    0<\eta\leq\eta_0:=\min\left\{\frac{K_1}{4L^2},\,\frac{\delta_b}{4\kappa},\,\frac{1}{2K_1}\right\}.
\end{align}
Then $8C_b\kappa^2\leq K_1\kappa/2$, $2L^2\kappa\eta\leq K_1\kappa/2$ and
\begin{align*}
    \frac{\kappa}{\eta}-2K_1\kappa+2L^2\kappa\eta+8C_b\kappa^2\leq \frac{\kappa}{\eta}-K_1\kappa=\frac{\kappa}{\eta}\left(1-K_1\eta\right),
\end{align*}
and hence
\begin{align*}
    \E_k\left(V_{\eta}(e_{k+1})\right)\leq e^{C_0\eta}V_{\eta}(e_k)^{1-K_1\eta}.
\end{align*}
For a deterministic initial error $e_0\in\R^d$, let $\E_{e_0}$ denote expectation for the SGD chain initialized at $w_0=w^*+e_0$. Since $1-K_1\eta\in(0,\,1)$, conditional Jensen's inequality gives
\begin{align}\label{R19}
    \E_{e_0}\left(V_{\eta}(e_{k+1})\right)\leq e^{C_0\eta}\E_{e_0}\left(V_{\eta}(e_k)^{1-K_1\eta}\right)\leq e^{C_0\eta}\left(\E_{e_0} V_{\eta}(e_k)\right)^{1-K_1\eta}.
\end{align}
Set $p_{\eta}=1-K_1\eta$. Iterating (\ref{R19}) gives
\begin{align}\label{R120}
    \ln\left(\E_{e_0}\left(V_{\eta}(e_{k+1})\right)\right)&\leq C_0\eta+p_{\eta}\ln\left(\E_{e_0} V_{\eta}(e_k)\right)\leq p_{\eta}^{k+1}\ln\left(V_{\eta}(e_0)\right)+C_0\eta\sum_{j=0}^{k}p_{\eta}^j\nonumber\\
    &\leq p_{\eta}^{k+1}\ln\left(V_{\eta}(e_0)\right)+\frac{C_0}{K_1}\left(1-p_{\eta}^{k+1}\right).
\end{align}
Let $P_{\eta}^k$, $k\geq 1$ denote the $k$-step transition kernel of the SGD chain. To pass the finite-time bound (\ref{R120}) to the invariant measure $\pi_{1,\eta}$, note that the weak convergence $P_{\eta}^{k+1}(w^*+e_0,\cdot)\to\pi_{1,\eta}$ as $k\to\infty$ (see Theorem 1 of \cite{DIACONIS} and Theorem 2 of \cite{WUSHAO}) alone does not directly permit taking the limit inside the integral of the unbounded function $V_{\eta}(\cdot-w^*)$. To circumvent this, for each $M\geq 1$, define the truncation $V_{\eta}^M(w):=\min\left\{V_{\eta}(w-w^*),M\right\}$. Since $V_{\eta}^M$ is bounded and continuous, the definition of weak convergence and $P_{\eta}^{k+1}(w^*+e_0,\cdot)\to\pi_{1,\eta}$ yield $\int_{\R^d} V_{\eta}^M(w)\pi_{1,\eta}({\rm d}w)=\lim_{k\to\infty}\int_{\R^d} V_{\eta}^M(w)P_{\eta}^{k+1}(w^*+e_0,{\rm d}w)$. Because $V_{\eta}^M(w)\leq V_{\eta}(w-w^*)$, and $e_{k+1}=w_{k+1}-w^*$, (\ref{R120}) gives
\begin{align}
    \int_{\R^d} V_{\eta}^M(w)\pi_{1,\eta}({\rm d}w)\leq \limsup_{k\to\infty}\E_{e_0}\left(V_{\eta}(e_{k+1})\right)\leq e^{C_0/K_1}=:C_V.
\end{align}
Since $M\geq1$ is arbitrary and $V_{\eta}^M(w)\to V_{\eta}(w-w^*)$ as $M\to\infty$, the monotone convergence theorem implies
\begin{align}
    \int_{\R^d} \exp\left\{\frac{\kappa}{\eta}\|w-w^*\|_2^2\right\}\pi_{1,\eta}({\rm d}w)=\int_{\R^d} V_{\eta}(w-w^*)\pi_{1,\eta}({\rm d}w)=\lim_{M\to\infty}\int_{\R^d} V_{\eta}^M(w)\pi_{1,\eta}({\rm d}w)\leq C_V.
\end{align}
Both $C_V$ and $\kappa$ are independent of $\eta$. Thus, by Markov's inequality, for every $r>0$,
\begin{align}
    \pi_{1,\eta}\left(\|w-w^*\|_2\geq r\right)\leq C_Ve^{-\kappa r^2/\eta},\quad r>0.
\end{align}
This completes the proof.
\end{proof}

\begin{pro}\label{remainder}
Suppose that {\bf Assumptions \ref{conditions-1}--\ref{conditions-buchong}} hold. Let $w_0\sim\pi_{1,\eta}$. For $y>cm^{\frac{1}{2}}\eta$ with $\eta^{-1}\ll m\ll \eta^{-2}$, there exist positive constants $C$, $c_1$ and $c_2$, independent of $\eta$, such that
\begin{align*}
    \P\left(|\mathcal{R}_{\eta}|\geq y\right)\leq C\exp\left\{-c_1m\eta y^2\right\}+C\exp\left\{-c_2y^{\frac{2}{3}}\eta^{-\frac{2}{3}}\right\}.
\end{align*}
\end{pro}

\begin{proof}
By the decomposition of the total remainder term, we have
\begin{align*}
    \P\left(|\mathcal{R}_{\eta}|\geq y\right)\leq\sum_{i=1}^4\P\left(|\mathcal{R}_{\eta,i}|\geq \frac{y}{4}\right):=\sum_{i=1}^4 I_i.
\end{align*}
We now estimate $I_i$ for $i=1,2,3,4.$ For $k\geq 0$, write $e_k=w_k-w^*$.

\textbf{(1) Estimation of $I_1$.}
By the boundedness of $\|\nabla f_h\|_2$ in (\ref{bound}), we have
\begin{align*}
    \left|f_h(w_m)-f_h(w_0)\right|\leq C_4\|w_m-w_0\|_2\leq C_4\left(\|e_0\|_2+\|e_m\|_2\right).
\end{align*}
Therefore, for $y>0$, Lemma \ref{wtzsj} gives
\begin{align}
    \P\left(|\mathcal{R}_{\eta,1}|\geq\frac{y}{4}\right)&=\P\left(\left|\frac{1}{\sqrt{m}\eta}\big(f_h(w_m)-f_h(w_0)\big)\right|\geq\frac{y}{4}\right)\nonumber\\
    &\leq \P\left(\|e_0\|_2\geq\frac{y\sqrt{m}\eta}{8C_4}\right)+\P\left(\|e_m\|_2\geq\frac{y\sqrt{m}\eta}{8C_4}\right)\leq Ce^{-cy^2m\eta}.
\end{align}

\textbf{(2) Estimation of $I_2$.}
Let $y_1>0$ be a parameter to be chosen later. Define the truncated variables $\hat{w}_k=w_kI_{\{\|w_k\|_2\leq y_1\}}$ and the event $A=\{\|w_k\|_2\leq y_1,\,k=0,1,\cdots,m-1\}$. From the definition of $\Sigma(w_k)$, together with (\ref{nabla-psi-2}), (\ref{P2}) and Assumption \ref{conditions-2}, we obtain
\begin{align*}
    \Arrowvert \Sigma(w_k)\Arrowvert_{\rm HS}\leq\E_k\Arrowvert\nabla\psi(w_k,\zeta_{k+1})\Arrowvert_2^2+\Arrowvert\nabla P(w_k)\Arrowvert_2^2\leq 4L^2\Arrowvert w_k\Arrowvert_2^2+2\Arrowvert\nabla P(0)\Arrowvert_2^2+2C_2^2.
\end{align*}
For any $y>cm^{1/2}\eta$ with $m=o(\eta^{-2})$, applying Markov's inequality, (\ref{bound}) and Lemma \ref{ewk2} yields
\begin{align*}
    &\P\left(|\mathcal{R}_{\eta,2}|\geq\frac{y}{4}\right)
    =\P\left(\Big|\frac{\eta}{2\sqrt{m}}\sum_{k=0}^{m-1}\big<\nabla^2f_h(w_k),\,\Sigma(w_k)\big>_{\rm{HS}}\Big|\geq\frac{y}{4}\right)\\
    \leq&\P\left(\sum_{k=0}^{m-1}\Arrowvert\Sigma(w_k)\Arrowvert\geq c\sqrt{m}\eta^{-1}y,\,A\right)+\P(A^c)\\
    \leq&\P\left(\sum_{k=0}^{m-1}\|\hat{w}_k\|_2^2\geq c_1\sqrt{m}\eta^{-1}y-c_2m\right)+\sum_{k=0}^{m-1}\P(\|w_k\|_2>y_1)\\
    \leq&\P\left(\sum_{k=0}^{m-1}\|\hat{w}_k\|_2^2-\sum_{k=0}^{m-1}\E\|\hat{w}_k\|_2^2\geq c_1\sqrt{m}\eta^{-1}y-c_2m-\sum_{k=0}^{m-1}\E\|\hat{w}_k\|_2^2\right)+e^{-\gamma y_1^2}\sum_{k=0}^{m-1}\E\exp\{\gamma\|w_k\|_2^2\}\\
    \leq&\P\left(\sum_{k=0}^{m-1}\|\hat{w}_k\|_2^2-\sum_{k=0}^{m-1}\E\|\hat{w}_k\|_2^2\geq c_1\sqrt{m}\eta^{-1}y-c_3m\right)+C_5me^{-\gamma y_1^2}\\
    \leq &C\exp\left\{-\frac{c\left(\sqrt{m}\eta^{-1}y-m\right)^2}{my_1^4}\right\}+C_5me^{-\gamma y_1^2},
\end{align*}
where the last inequality is obtained from \cite[Theorem 2]{DEDECKER}. Choosing $y_1=y^{1/3}\eta^{-1/3}$ and using $y>cm^{1/2}\eta$ and $m=o(\eta^{-2})$, we conclude
\begin{align*}
    \P\left(|\mathcal{R}_{\eta,2}|\geq\frac{y}{4}\right)\leq Ce^{-cy^{2/3}\eta^{-2/3}}.
\end{align*}

\textbf{(3) Estimation of $I_3$.}
Recall that $\triangle w_k=w_{k+1}-w_k$. For a parameter $y_2>0$ to be chosen below, define $B=\{\|\triangle w_k\|_2\leq y_2,\;k=0,1,\cdots,m-1\}$. Since $\Arrowvert\nabla^2f_h\Arrowvert$ is uniformly bounded,
\begin{align*}
    &\P(|\mathcal{R}_{\eta,3}|\geq \frac{y}{4})\\
    =&\P\left(\left|\frac{1}{\sqrt{m}\eta}\sum_{k=0}^{m-1}\int_0^1\int_0^1s\big<\nabla^2f_h(w_k+ss^{\prime}\triangle w_k),\,\triangle w_k\triangle w_k^{\rm T}\big>_{\rm{HS}}\rm{d}s^{\prime}\rm{d}s\right|\geq\frac{y}{4}\right)\\
    =&\P\left(\left|\sum_{k=0}^{m-1}\int_0^1\int_0^1s\big<\nabla^2f_h(w_k+ss^{\prime}\triangle w_k),\,\triangle w_k\triangle w_k^{\rm T}\big>_{\rm{HS}}\rm{d}s^{\prime}\rm{d}s\right|\geq\frac{\sqrt{m}\eta y}{4}\right)\\
    \leq&\P\left(\sum_{k=0}^{m-1}\|\triangle w_k\|_2^2\geq\frac{\sqrt{m}\eta y}{4},\,B \right)+\P(B^c).
\end{align*}
For the first term, $\triangle w_k=-\eta\nabla\psi(w_k,\zeta_{k+1})$ and (\ref{nabla-psi-2}) imply
\begin{align*}
    \E\left(\sum_{k=0}^{m-1}\|\triangle w_k\|_2^2\right)&=\sum_{k=0}^{m-1}\eta^2\E\left(\|\nabla\psi(w_k,\zeta_{k+1})\|_2^2\right)
    \leq2\sum_{k=0}^{m-1}\eta^2\E\left(L^2\|w_k\|_2^2+\|\nabla\psi(0,\zeta_{k+1})\|_2^2\right)\\&\leq2L^2\sum_{k=0}^{m-1}\eta^2\E\|w_k\|_2^2+2C_2^2m\eta^2
    \leq Cm\eta^2.
\end{align*}
Thus, applying \cite[Theorem 2]{DEDECKER}, for $y>cm^{1/2}\eta$ and $m=o(\eta^{-2})$ we obtain
\begin{align*}
    \P\left(\sum_{k=0}^{m-1}\|\triangle w_k\|_2^2\geq\frac{\sqrt{m}\eta y}{4},\,B \right)&=\P\left(\sum_{k=0}^{m-1}\|\triangle w_k\|_2^2-\E\left(\sum_{k=0}^{m-1}\|\triangle w_k\|_2^2\right)\geq\frac{\sqrt{m}\eta y}{4}-\E\left(\sum_{k=0}^{m-1}\|\triangle w_k\|_2^2\right),\,B \right)\\
    &\leq2\exp\left\{-\frac{C\left(\sqrt{m}\eta y-m\eta^2\right)^2}{my_2^4}\right\}.
\end{align*}
For the second term, Markov's inequality and (\ref{Lip}) give
\begin{align*}
    \P(B^c)&\leq\sum_{k=0}^{m-1}\P\left(\|\triangle w_k\|_2>y_2\right)=\sum_{k=0}^{m-1}\P\left(\|\nabla\psi(w_k,\zeta_{k+1})\|_2>\frac{y_2}{\eta}\right)\leq\sum_{k=0}^{m-1}\P\left(L\|w_k\|_2+\|\nabla\psi(0,\zeta_{k+1})\|_2>\frac{y_2}{\eta}\right)\\
    &\leq\sum_{k=0}^{m-1}\P\left(\|w_k\|_2>\frac{y_2}{2L\eta}\right)+\sum_{k=0}^{m-1}\P\left(\|\nabla\psi(0,\zeta_{k+1})\|_2>\frac{y_2}{2\eta}\right)\leq 2Cme^{-c_1y_2^2/\eta^2},
\end{align*}
where the last inequality follows from Lemma \ref{ewk2} and Assumption \ref{conditions-2}. Taking $y_2=y^{1/3}\eta^{2/3}$, for $y>cm^{1/2}\eta$ and $m=o(\eta^{-2})$ we obtain
\begin{align*}
    \P\left(|\mathcal{R}_{\eta,3}|\geq \frac{y}{4}\right)\leq Ce^{-cy^{2/3}\eta^{-2/3}}.
\end{align*}

\textbf{(4) Estimation of $I_4$.} Lemma \ref{pi2-pi1} gives
\begin{align*}
    \left\lvert\mathcal{R}_{\eta,4}\right\rvert=\sqrt{m}\left\lvert\pi_{2,\eta}(h)-\pi_{1,\eta}(h)\right\rvert\leq C\sqrt{m}\eta.
\end{align*}
For $y\geq c\sqrt{m}\eta$ with $c$ sufficiently large, we can obtain
\begin{align*}
    \P\left(|\mathcal{R}_{\eta,4}|\geq \frac{y}{4}\right)=\P\left(\sqrt{m}\left\lvert\pi_{2,\eta}(h)-\pi_{1,\eta}(h)\right\rvert\geq \frac{y}{4}\right)=0.
\end{align*}

Under the regime $y>cm^{1/2}\eta$ with $c$ sufficiently large and $m\ll \eta^{-2}$, all four remainder terms satisfy an exponential tail bound of the form
\begin{align*}
    \P\left(|\mathcal{R}_{\eta,i}|\geq \frac{y}{4}\right)\leq Ce^{-c_1m\eta y^2}+Ce^{-cy^{2/3}\eta^{-2/3}},\quad i=1,\,2,\,3,\,4,
\end{align*}
which proves the proposition.
\end{proof}

When $\Sigma(w)$ is allowed to be unbounded, the analysis of the leading martingale term $\mathcal{H}_{m}$ requires the additional concentration estimate for an unbounded additive functional of the stationary SGD chain. We first introduce the weighted function space used below. Let $(X,\mathcal{X})$ be a measurable space, and let $W:\, X\to[1,\,\infty)$ be measurable. Define $L_W=\left\{g:\,X\to\R:\,g\;\text{is measurable and}\;\|g\|_W:=\sup_{x\in X}\frac{|g(x)|}{W(x)}<\infty\right\}$.

\begin{pro}\label{sta}
    Suppose that {\bf Assumptions \ref{conditions-1}--\ref{conditions-buchong}} hold and that $w_0\sim\pi_{1,\eta}$. Then, for every $y>0$,
    \begin{align*}
        \P\left(\left\lvert\sum_{k=0}^{m-1}\left(\nabla f_h^{\rm T}(w_k)\Sigma(w_k)\nabla f_h(w_k)\right)-m\pi_{1,\eta}\left(\nabla f_h^{\rm T}\Sigma\nabla f_h\right)\right\rvert>y\right)\leq 2e^{-c\frac{y^2}{m+y^{7/4}}},\quad m\in\mathbb{N}.
    \end{align*}
\end{pro}

\begin{proof}
    Choose $\kappa>0$ sufficiently small and define
    $$V(w)=\exp\{\kappa\Arrowvert w\Arrowvert_2^2+1\},\quad W(w)=\ln V(w)=\kappa\|w\|_2^2+1.$$
    Based on the exponential integrability established in Lemma \ref{ewk2} and the proof of Lemma \ref{invariant measures}, we obtain $\pi_{1,\eta}(V)<\infty$, and satisfying conditions A1 and A2 in \cite{DURMUS}. By equation (11) in \cite{DURMUS}, the geometric mixing rate satisfies $\rho\in(0,1)$.

    Let $g(w)=\nabla f_h^{\rm T}(w)\Sigma(w)\nabla f_h(w)$ be the test function of the additive functional, and denote the centered sum as $S_m=\sum_{k=0}^{m-1}g(w_k)-m\pi_{1,\eta}(g):=\sum_{k=0}^{m-1}\bar{g}(w_k)$. The regularity of the solution to the Stein equation (\ref{Stein}), together with (\ref{nabla-psi-2}), (\ref{P2}), and Assumptions \ref{conditions-2} and \ref{conditions-3}, shows that $g$ has at most quadratic growth:
    \begin{align*}
        \lambda\Arrowvert\nabla f_h(w)\Arrowvert_2^2\leq g(w)&\leq \Arrowvert\nabla f_h(w)\Arrowvert_2^2\cdot\left(\E_{\zeta\sim \nu}\Arrowvert \nabla\psi(w,\zeta)\Arrowvert_2^2+\Arrowvert\nabla P(w)\Arrowvert_2^2\right)\\
        &\leq \Arrowvert\nabla f_h(w)\Arrowvert_2^2\cdot\left(4L^2\Arrowvert w\Arrowvert_2^2+2C_2^2+2\Arrowvert\nabla P(0)\Arrowvert_2^2\right)\\
        &\leq C_4^2\left(4L^2+2C_2^2+2\Arrowvert\nabla P(0)\Arrowvert_2^2\right)\left(1+\Arrowvert w\Arrowvert_2^2\right).
    \end{align*}
    We set the critical parameter $\gamma=1$. Evaluating the ratio of $\lvert g(w)\rvert$ to $W(w)^{\gamma}$, we have
    \begin{align*}
        \sup_w\frac{\lvert g(w)\rvert}{W(w)^{\gamma}}&\leq\sup_w\frac{C_4^2\left(4L^2+2C_2^2+2\Arrowvert\nabla P(0)\Arrowvert_2^2\right)\left(1+\Arrowvert w\Arrowvert_2^2\right)}{\kappa \Arrowvert w\Arrowvert_2^2+1}\\&\leq\frac{C_4^2\left(4L^2+2C_2^2+2\Arrowvert\nabla P(0)\Arrowvert_2^2\right)}{\min{\left\{\kappa,\,1\right\}}}<\infty.
    \end{align*}
    This confirms that $g\in L_{W^{\gamma}}$ where $\gamma=1$, and the $W$-norm $\Arrowvert\bar{g}\Arrowvert_W$ is well-defined and finite. Invoking Theorem 5 from \cite{DURMUS} with $\gamma=1$, we obtain the following concentration inequality for $S_m$
    \begin{align*}
        \P_{\pi_{1,\eta}}\left(\lvert S_m\rvert>y\right)\leq 2\exp{\left\{-\frac{y^2/2}{\operatorname{Var}_{\pi_{1,\eta}}(S_m)+J^{1/4}_{m,W}y^{7/4}}\right\}},
    \end{align*}
    where $\P_{\pi_{1,\eta}}$ and $\operatorname{Var}_{\pi_{1,\eta}}$ denote probability and variance under the stationary initialization $w_0\sim\pi_{1,\eta}$, respectively, and the correction coefficient $J_{m, W}$ is given by
    \begin{align*}
        J_{m,W}=\left(\frac{m\rho^{-1/2}\left(\ln(1/\rho)\right)^{-1}C_0^2\Arrowvert \bar{g}\Arrowvert_W^2}{\operatorname{Var}_{\pi_{1,\eta}}(S_m)}\vee 1\right)\cdot\frac{2^4C_0\Arrowvert \bar{g}\Arrowvert_W}{\ln(1/\rho)},
    \end{align*}
    with $C_0=2c\pi_{1,\eta}(V)<\infty$ being a uniform boundedness constant independent of $m$. Since the Markov chain $(w_k)_{k\geq 0}$ is geometrically ergodic, we have $\operatorname{Var}_{\pi_{1,\eta}}(S_m)=O(m)$. This implies that the ratio $m/\operatorname{Var}_{\pi_{1,\eta}}(S_m)$ is bounded. Consequently, $J_{m,W}>0$ is uniformly bounded above by a constant for all $m\in\mathbb{N}$. Incorporating this bound into the denominator, we arrive at the desired result $\P_{\pi_{1,\eta}}\left(\left\lvert S_m\right\rvert>y\right)\leq 2\exp\left\{{-c\frac{y^2}{m+y^{7/4}}}\right\}$.
\end{proof}

In addition, the proof of Theorem \ref{S} relies on the following concentration inequality for sums of martingale differences.
\begin{lem}\label{martingale difference}
    Suppose that {\bf Assumptions \ref{conditions-1}--\ref{conditions-buchong}} hold. For $k=0,\cdots,m-1$, considering the martingale difference $(\Psi(w_k,\zeta_{k+1}),\mathcal{F}_{k+1})_{k\geq 0}$ with
    \begin{align*}
        \E_k\|\Psi(w_k,\zeta_{k+1})\|^i\leq C^i(1+\|w_k\|_2^{2i}+i!),
    \end{align*}
    for every positive integer $i$ and some constant $C>0$. Then, for $\sqrt{m}\ll x\ll m^2$,  we have
    \begin{align*}
        \P\left(\sum_{k=0}^{m-1}\left<\nabla^2 f_h(w_k),\Psi(w_k,\zeta_{k+1})\right>_{\rm{HS}}>x\right)\leq Ce^{-c(x^2/m)^{\frac{1}{3}}},
    \end{align*}
    where $f_h$ is the solution of Stein equation (\ref{Stein}).
\end{lem}

\begin{proof}
    Denote $\hat w_k=w_k \mathbb{I}_{\{\|w_k\|_2\leq y_3\}}$ for large enough $y_3$ to be chosen later, $A=\{\|w_k\|_2\leq y_3,k=0,1,\cdots,m-1\}$ and $A^c$ as its complement, then we have
    \begin{align*}
        &\P\left(\sum_{k=0}^{m-1}\left<\nabla^2 f_h(w_k),\Psi(w_k,\zeta_{k+1})\right>_{\rm{HS}}>x\right)\\
        \leq&\P\left(\sum_{k=0}^{m-1}\left<\nabla^2 f_h(w_k),\Psi(w_k,\zeta_{k+1})\right>_{\rm{HS}}>x,A\right)+\P(A^c)\\
        \leq&\P\left(\sum_{k=0}^{m-1}\left<\nabla^2 f_h(w_k),\Psi({w}_k,\zeta_{k+1})\right>_{\rm{HS}}\mathbb{I}_{\{\|w_k\|_2\leq y_3\}}>x\right)+\sum_{k=0}^{m-1}\P(\|w_k\|_2>y_3)\\
        \leq&e^{-\theta x}\E\exp\left\{\sum_{k=0}^{m-1}\theta\left<\nabla^2 f_h(w_k),\Psi({w}_k,\zeta_{k+1})\right>_{\rm{HS}}\mathbb{I}_{\{\|w_k\|_2\leq y_3\}}\right\}+e^{-\gamma y_3^2}\sum_{k=0}^{m-1}\E\exp\{\gamma\|w_k\|_2^2\},
    \end{align*}
    where the last inequality follows from Markov's inequality, $\theta$ is a positive constant to be chosen later and $\gamma$ is a sufficiently small positive constant. Thus by Lemma \ref{ewk2} we have
    \begin{align*}
        e^{-\gamma y_3^2}\sum_{k=0}^{m-1}\E\exp\{\gamma\|w_k\|_2^2\}\leq C_5me^{-\gamma y_3^2}.
    \end{align*}
    For the first term, it is easy to see that
    \begin{align*}
        &\E\exp\left\{\sum_{k=0}^{m-1}\theta\left<\nabla^2 f_h(w_k),\Psi(w_k,\zeta_{k+1})\right>_{\rm{HS}}\mathbb{I}_{\{\|w_k\|_2\leq y_3\}}\right\}\\
        =&\E\Bigg(\exp\left\{\sum_{k=0}^{m-2}\theta\left<\nabla^2 f_h(w_k),\Psi(w_k,\zeta_{k+1})\right>_{\rm{HS}}\mathbb{I}_{\{\|w_k\|_2\leq y_3\}}\right\}\\
        &\quad\;\E_{m-1}\exp\left\{\theta\left<\nabla^2 f_h(w_{m-1}),\Psi(w_{m-1},\zeta_m)\right>_{\rm{HS}}\mathbb{I}_{\{\|w_{m-1}\|_2\leq y_3\}}\right\}\Bigg).
    \end{align*}
    By the Taylor expansion to the conditional expectation above, 
    $$\E_{m-1}\left(\left<\nabla^2 f_h(w_{m-1}),\Psi(w_{m-1},\zeta_m)\right>_{\rm{HS}}\mathbb{I}_{\{\|w_{m-1}\|_2\leq y_3\}}\right)=0$$
    and (\ref{bound}) imply
    \begin{align*}
        &\E_{m-1}\left(\exp\left\{\theta\left<\nabla^2 f_h({w}_{m-1}),\Psi({w}_{m-1},\zeta_m)\right>_{\rm{HS}}\right\}\mathbb{I}_{\{\|w_{m-1}\|_2\leq y_3\}}\right)\\
        \le&1+\sum_{i=2}^{\infty}\frac{\theta^i}{i!}\E_{m-1}\big|\left<\nabla^2 f_h(\hat{w}_{m-1}),\Psi(\hat{w}_{m-1},\zeta_m)\right>_{\rm{HS}}\big|^i\\
        \leq&1+\sum_{i=2}^{\infty}\frac{(C\theta)^i}{i!}\left(1+\|\hat{w}_{m-1}\|_2^{2i}+i!\right)
        \leq1+\sum_{i=2}^{\infty}\frac{(C\theta)^i}{i!}\left(1+y_3^{2i}+i!\right)\\
        \leq& 1+\sum_{i=2}^{\infty}\left(C\theta y_3^2\right)^i= 1+\frac{\left(C\theta y_3^2\right)^2}{1-C\theta y_3^2},
    \end{align*}
    if $C\theta y_3^2<1$. By induction, we can get
    \begin{align*}
        \E\exp\left\{\sum_{k=0}^{m-1}\theta\left<\nabla^2 f_h(\hat{w}_k),\Psi(\hat{w}_k,\zeta_{k+1})\right>_{\rm{HS}}\right\}\leq\left(1+\frac{\left(C\theta y_3^2\right)^2}{1-C\theta y_3^2}\right)^m.
    \end{align*}
    Thus we have
    \begin{align*}
        &\P\left(\sum_{k=0}^{m-1}\left<\nabla^2 f_h(w_k),\Psi(w_k,\zeta_{k+1})\right>_{\rm{HS}}>x\right)\\
        \leq&e^{-\theta x}\E\exp\left\{\sum_{k=0}^{m-1}\theta\left<\nabla^2 f_h(\hat{w}_k),\Psi(\hat{w}_k,\zeta_{k+1})\right>_{\rm{HS}}\right\}+e^{-\gamma y_3^2}\sum_{k=0}^{m-1}\E\exp\{\gamma|w_k|^2\}\\
        \leq&\left(1+\frac{\left(C\theta y_3^2\right)^2}{1-C\theta y_3^2}\right)^me^{-\theta x}+C_5me^{-\gamma y_3^2}.
    \end{align*}
    Let $\theta=\frac{x}{2mC^2y_3^4}$ and $y_3=\left(\frac{x^2}{2mC^2}\right)^{\frac{1}{6}}$, for large enough $m$ and $\sqrt{m}=o(x)$, one can get
    \begin{equation*}
        \P\left(\sum_{k=0}^{m-1}\left<\nabla^2 f_h(w_k),\Psi(w_k,\zeta_{k+1})\right>_{\rm{HS}}>x\right)\leq Ce^{-c(x^2/m)^{\frac{1}{3}}}.
        \qedhere
    \end{equation*}
\end{proof}

Proposition \ref{sta} and Lemma \ref{martingale difference} are required to handle the unbounded $\Sigma(w)$ regime. In contrast, under the stronger assumption of bounded $\Sigma(w)$, Theorems \ref{W-bound} and \ref{S-bound} become available. Since this additional restriction on $\Sigma(w)$ allows for sharper control, we establish the following results to enlarge the validity range of the moderate deviation principles, thereby completing the proofs of Theorems \ref{W-bound} and \ref{S-bound}.

\begin{pro}\label{sta_bound}
    Suppose that {\bf Assumptions \ref{conditions-1}--\ref{conditions-4}} hold and that $w_0\sim\pi_{1,\eta}$. Then, for every $y>0$,
    \begin{align*}
        \P\left(\left\lvert\sum_{k=0}^{m-1}\left(\nabla f_h^{\rm T}(w_k)\Sigma(w_k)\nabla f_h(w_k)\right)-m\pi_{1,\eta}\left(\nabla f_h^{\rm T}\Sigma\nabla f_h\right)\right\rvert>y\right)\leq 2e^{-cy^2m^{-1}},\quad m\in\mathbb{N}.
    \end{align*}
\end{pro}

\begin{proof}
    Since $w_0\sim\pi_{1,\eta}$, the process $(w_k)_{k\geq 0}$ is stationary. Under $\mathbf{Assumption}$ \ref{conditions-4}, the matrices $\Sigma(w_k)$ are uniformly bounded. Indeed,
    \begin{align*}
        \|\Sigma(w_k)\|&\leq\E_{k}\left(\left\|\nabla P(w_k)-\nabla\psi(w_k,\zeta_{k+1})\right\|_2^2\right)\leq C_3^2\E_{k}\left(1+\Arrowvert\xi_{k+1}\Arrowvert_2^2\right)<+\infty.
    \end{align*}
    Combining this with (\ref{bound}) and Theorem 2 of \cite{DEDECKER} yields the desired inequality.
\end{proof}

In order to establish Theorem \ref{S-bound}, we also need Lemma 3.4 in \cite{Fan}.
\begin{lem}\label{martingale differences_bound}
Let $(\zeta_i,\mathcal{F}_i)_{i\geq1}$ be a sequence of martingale differences. Assume there exist positive constants $c$ and $\alpha\in(0,1]$ such that
$$
1\leq u_n:=\sum_{i=1}^{n}\big\Arrowvert\E\big(\zeta_i^2\exp\{c\lvert\zeta_i\rvert^{\alpha}\}|\mathcal{F}_{i-1}\big)\big\Arrowvert_{\infty}<\infty.
$$
Then there exists a positive constant $c_{\alpha}$ such that for all $x>0$,
$$
\P\left(\sum_{i=1}^{n}\zeta_i\geq x\right)\leq c_{\alpha}\exp\left\{-\frac{x^2}{c_{\alpha}\big(u_n+x^{2-\alpha}\big)}\right\}.
$$
\end{lem}

\section{Proof of Theorem \ref{W}}\label{Proof1}

\subsection{Cram\'{e}r-type moderate deviations for martingales}
In the proof of Theorem \ref{W}, we use the following normalized Cram\'{e}r-type moderate deviations for martingales from \cite{GRAMA,FAN2023}. Explicitly, let $(\xi_i,\mathcal{F}_i)_{i=0,\cdots,n}$ be a finite sequence of martingale differences, where $\xi_0=0$. Set $X_0=0$ and $X_k=\sum_{i=1}^k\xi_i,k=1,\cdots,n$. Denote by $\big<X\big>$ the predictable quadratic variation of the martingale $X=(X_k,\mathcal{F}_k)_{k=0,\cdots,n}$, that is
$$
\big<X\big>_0=0,\quad\big<X\big>_k=\sum_{i=1}^k\E(\xi_i^2|\mathcal{F}_{i-1}),\quad k=1,\cdots,n.
$$
In the sequel, we shall use the following conditions:
\begin{itemize}
\item[(A1)] There exists a number $\epsilon_n\in\left(0,\frac{1}{2}\right]$ such that
\begin{align}\label{A1}
    \left\lvert\E\left(\xi_i^k\big|\mathcal{F}_{i-1}\right)\right\rvert\leq\frac{1}{2}k!\epsilon_n^{k-2}\E\left(\xi_i^2\big|\mathcal{F}_{i-1}\right),
\text{\quad for all $k\geq2$ and $1\leq i\leq n$};
\end{align}
\item[(A2)] There exist a number $\delta_n\in\left(0,\frac{1}{2}\right]$ and a positive constant $C$ such that for all $x>0$,
\begin{align}\label{A2}
    \P\left(\left\lvert\big<X\big>_n-1\right\rvert\geq x\right)\leq C\exp\big\{-x^2\delta_n^{-2}\big\}.
\end{align}
\end{itemize}

\begin{pro}\label{CMD}
(Theorem 2.2 in \cite{GRAMA}, Theorem 2.1 in \cite{FAN2023}) Assume that conditions (A1) and (A2) are satisfied. Then the following inequality holds for all $0\leq x=o\big(\min\big\{\epsilon_n^{-1},\delta_n^{-1}\big\}\big)$,
\begin{align*}
\left\lvert\ln{\frac{\P\big(X_n/\sqrt{\big<X\big>_n}>x\big)}{1-\Phi(x)}}\right\rvert\leq C\Big(x^3\big(\epsilon_n+\delta_n\big)+(1+x)\big(\delta_n|\ln{\delta_n}|+\epsilon_n|\ln{\epsilon_n}|\big)\Big).
\end{align*}
\end{pro}

\subsection{Proof of Theorem \ref{W}}
    Given the boundedness of $\Arrowvert\nabla f_h(w_k)\Arrowvert_2$ in (\ref{bound}), we have
    \begin{align*}
        \E\mathcal{Y}_{\eta}&=\frac{1}{m}\sum_{k=0}^{m-1}\E\left(\nabla f_h^{\rm T}(w_k)\Sigma(w_k)\nabla f_h(w_k)\right)\leq C_4^2\frac{1}{m}\sum_{k=0}^{m-1}\E\left(\E_k\Arrowvert\nabla\psi(w_k,\zeta_{k+1})\Arrowvert_2^2+\Arrowvert\nabla P(w_k)\Arrowvert_2^2\right)\\
        &\leq C_4^2\frac{1}{m}\sum_{k=0}^{m-1}\E\left(4L^2\Arrowvert w_k\Arrowvert_2^2+2\E\Arrowvert\nabla\psi(0,\zeta_{k+1})\Arrowvert_2^2+2\Arrowvert\nabla P(0)\Arrowvert_2^2\right)<\infty,
    \end{align*}
    where the last inequality follows from (\ref{ee}) with $w_0\sim\pi_{1,\eta}$ (i.e., $\E_{\pi_{1,\eta}}(\Arrowvert w_k\Arrowvert_2^2)\leq\frac{4b-K_1}{K_1}$), and Assumption \ref{conditions-2}. By (\ref{variance nondegeneracy}), $\E\mathcal{Y}_{\eta}$ is uniformly bounded away from zero for all sufficiently small $\eta$. Hence, without loss of generality, we assume from now on that $\E\mathcal{Y}_{\eta}=1$.

    Define $Z_{k+1}=-\frac{1}{\sqrt{m}}\langle\nabla f_h(w_k), \nabla P(w_k)-\nabla\psi(w_k,\zeta_{k+1})\rangle$ for $k=0,\cdots,m-1$, and recall the filtration $\mathcal{F}_{k+1}=\sigma(w_0,\zeta_i,1\leq i\leq k+1)$. Then $\big(Z_{k+1},\mathcal{F}_{k+1}\big)_{k\geq 0}$ is a martingale difference sequence. Set $\mathcal{H}_k=\sum_{i=1}^{k}Z_i$ for $k=1,\cdots,m$. The predictable quadratic variation of the martingale $\mathcal{H}=(\mathcal{H}_k,\mathcal{F}_k)_{k=1,\cdots,m}$ is defined by $$\left\langle \mathcal{H}\right\rangle_k=\sum_{i=1}^{k}\E\left(Z_i^2\lvert \mathcal{F}_{i-1}\right),\quad k=1,\cdots,m.$$

    Let $C_T\geq 1$ be a fixed constant. Note that both $w_k$ and $\langle\mathcal{H}\rangle_{k+1}$ are $\mathcal{F}_k$-measurable. We introduce the following stopping times:
    \begin{gather*}
        \tau_1=\inf\left\{k\in\mathbb{N}:\;\Arrowvert w_{k}\Arrowvert_2>m^{1/8}\right\},\quad
        \tau_2=\inf\left\{k\in\mathbb{N}:\;\langle\mathcal{H}\rangle_{k+1}-1>C_T\right\},
    \end{gather*}
    and set $\tau=\tau_1\wedge\tau_2$. For each $0\leq k\leq m-1$, define the truncated sequence $\hat{Z}_{k+1}=Z_{k+1}\mathbb{I}_{\left\{k+1\leq\tau\right\}}$ and $\hat{\mathcal{H}}_{m}=\sum_{k=0}^{m-1}\hat{Z}_{k+1}$. Since the event $\left\{k+1\leq\tau\right\}$ is $\mathcal{F}_{k}$-measurable, the indicator $\mathbb{I}_{\left\{k+1\leq\tau\right\}}$ is $\mathcal{F}_{k}$-measurable, making $\big(\hat{Z}_{k+1},\mathcal{F}_{k+1}\big)_{k\geq 0}$ a valid martingale difference sequence.

    From the decomposition (\ref{decomposition}), for any $0<y\leq x=o(m^{1/8})$, we have
    \begin{align}
        \P\left(W_{\eta}\geq x\right)&=\P\left(\frac{\mathcal{H}_m+\mathcal{R}_{\eta}}{\sqrt{\mathcal{Y}_{\eta}}}\geq x\right)\leq \P\left(\mathcal{H}_m/\sqrt{\mathcal{Y}_{\eta}}\geq x-y\right)+\P\left(\mathcal{R}_{\eta}/\sqrt{\mathcal{Y}_{\eta}}\geq y\right)\nonumber\\
        &=\P\left(\mathcal{H}_m/\sqrt{\mathcal{Y}_{\eta}}\geq x-y,\;\tau>m-1\right)+\P\left(\mathcal{H}_m/\sqrt{\mathcal{Y}_{\eta}}\geq x-y,\;\tau\leq m-1\right)+\P\left(\mathcal{R}_{\eta}/\sqrt{\mathcal{Y}_{\eta}}\geq y\right).
    \end{align}

    First, we bound the upper tail $\P\left(\mathcal{H}_m/\sqrt{\mathcal{Y}_{\eta}}\geq x-y,\;\tau>m-1\right)/\left(1-\Phi(x)\right)$. On the event $\left\{\tau>m-1\right\}$, we have $\hat{Z}_{k+1}=Z_{k+1}$ and $\hat{\mathcal{H}}_m=\mathcal{H}_m$ for all $0\leq k\leq m-1$. Furthermore,
    \begin{align*}
     \big<\mathcal{H}\big>_{m}=\sum_{k=0}^{m-1}\E\left(\left(-\frac{1}{\sqrt{m}}\big<\nabla f_h(w_k),\nabla P(w_k)-\nabla\psi(w_k,\zeta_{k+1})\big>\right)^2\Big|\mathcal{F}_k\right)=\mathcal{Y}_\eta.
     \end{align*}
    Consequently, we can write
    \begin{align}\label{zyx}
        \frac{\P\big(\mathcal{H}_m/\sqrt{\mathcal{Y}_\eta}\geq x-y,\;\tau>m-1\big)}{1-\Phi(x)}
        \leq\frac{\P\big(\hat{\mathcal{H}}_m/\sqrt{\langle\hat{\mathcal{H}}\rangle_{m}}\geq x-y\big)}{1-\Phi(x)}.
    \end{align}
    To evaluate (\ref{zyx}), we verify conditions (\ref{A1}) and (\ref{A2}) below to apply Proposition \ref{CMD}. Using the boundedness of $\Arrowvert\nabla f_h\Arrowvert_2$, the fact that $\mathbb{I}_{\left\{i\leq\tau\right\}}$ is $\mathcal{F}_{i-1}$-measurable, and properties (\ref{Lip}) and (\ref{PLip}), we have for all $k\geq 2$ and $1\leq i\leq m$,
    \begin{align*}
        &\left\lvert\E\left(\left(-\frac{1}{\sqrt{m}}\big<\nabla f_h(w_{i-1}),\nabla P(w_{i-1})-\nabla\psi(w_{i-1},\zeta_i)\big>\mathbb{I}_{\left\{i\leq\tau\right\}}\right)^k\Big|\mathcal{F}_{i-1}\right)\right\rvert\\
        \leq&\left(\frac{1}{\sqrt{m}}\|\nabla f_h(w_{i-1})\|_2\right)^k\E\left(\|\nabla P(w_{i-1})-\nabla\psi(w_{i-1},\zeta_i)\|_2^k\mathbb{I}_{\left\{i\leq\tau\right\}}\Big|\mathcal{F}_{i-1}\right)\\
        \leq&\left(\frac{1}{\sqrt{m}}\|\nabla f_h(w_{i-1})\|_2\right)^k\E\left(\left(2L\Arrowvert w_{i-1}\Arrowvert_2+\Arrowvert\nabla P(0)\Arrowvert_2+\Arrowvert\nabla\psi(0,\zeta_i)\Arrowvert_2\right)^k\mathbb{I}_{\left\{i\leq\tau\right\}}\Big|\mathcal{F}_{i-1}\right)\\
        \leq& \left(\frac{3}{\sqrt{m}}\|\nabla f_h(w_{i-1})\|_2\right)^k\left((2L)^km^{\frac{1}{8}k}+\Arrowvert\nabla P(0)\Arrowvert_2^k+\E\Arrowvert\nabla\psi(0,\zeta_i)\Arrowvert_2^k\right)\mathbb{I}_{\left\{i\leq\tau\right\}}\\
        \leq&\frac{1}{2}k!\left(c\frac{m^{1/8}}{\sqrt{m}}\|\nabla f_h(w_{i-1})\|_2\right)^k\mathbb{I}_{\left\{i\leq\tau\right\}},
    \end{align*}
    where the last inequality follows from Assumption \ref{conditions-2} and $k^{k/2}\leq k!$ for all $k\geq 1$. Moreover
    \begin{align*}
        &\left\lvert\E\left(\left(-\frac{1}{\sqrt{m}}\big<\nabla f_h(w_{i-1}),\nabla P(w_{i-1})-\nabla\psi(w_{i-1},\zeta_i)\big>\mathbb{I}_{\left\{i\leq\tau\right\}}\right)^2\Big|\mathcal{F}_{i-1}\right)\right\rvert\\
        =&\frac{1}{m}\nabla f_h(w_{i-1})^{\rm T}\E\left(\left(\nabla P(w_{i-1})-\nabla\psi(w_{i-1},\zeta_i)\right
        )\left(\nabla P(w_{i-1})-\nabla\psi(w_{i-1},\zeta_i)\right
        )^{\rm T}\Big|\mathcal{F}_{i-1}\right)\nabla f_h(w_{i-1})\mathbb{I}_{\left\{i\leq\tau\right\}}\\
        =&\frac{1}{m}\nabla f_h(w_{i-1})^{\rm T}\Sigma(w_{i-1})\nabla f_h(w_{i-1})\mathbb{I}_{\left\{i\leq\tau\right\}}\geq \frac{1}{m}\lambda\|\nabla f_h(w_{i-1})\|_2^2\mathbb{I}_{\left\{i\leq\tau\right\}},
    \end{align*}
    where the lower bound follows from Assumption \ref{conditions-3}. Thus, the Bernstein condition (see (4) in \cite{GRAMA}) is satisfied. Given the boundedness of $\Arrowvert\nabla f_h(w_{i-1})\Arrowvert_2$, we can take $\epsilon_n=cm^{-1/8}$. Since $\big<\mathcal{H}\big>_{m}=\mathcal{Y}_\eta$ and $\E\mathcal{Y}_{\eta}=1$, Proposition \ref{sta} yields that for all $x>0$,
     \begin{align}\label{LA2}
         \P\left(\left\lvert\langle\hat{\mathcal{H}}\rangle_{m}-1\right\rvert\geq x\right)&=\P\left(\left\lvert\langle\hat{\mathcal{H}}\rangle_{m}-1\right\rvert\geq x,\tau>m-1\right)+\P\left(\left\lvert\langle\hat{\mathcal{H}}\rangle_{m}-1\right\rvert\geq x,\tau\leq m-1\right)\nonumber\\
         &\leq\P\left(\left\lvert\langle\mathcal{H}\rangle_{m}-1\right\rvert\geq x,\tau>m-1\right)+\P\left(\tau\leq m-1\right)\nonumber\\
         &\leq\P\left(\left\lvert\mathcal{Y}_{\eta}-\E\mathcal{Y}_{\eta}\right\rvert\geq x\right)+\P\left(\tau\leq m-1\right)\nonumber\\&=\P\left(\left\lvert\frac{1}{m}\sum_{k=0}^{m-1}\left(\nabla f_h^{\rm T}(w_k)\Sigma(w_k)\nabla f_h(w_k)\right)-\pi_{1,\eta}\left(\nabla f_h^{\rm T}\Sigma\nabla f_h\right)\right\rvert\geq x\right)+\P\left(\tau\leq m-1\right)\nonumber\\
         &=\P\left(\left\lvert\sum_{k=0}^{m-1}\left(\nabla f_h^{\rm T}(w_k)\Sigma(w_k)\nabla f_h(w_k)\right)-m\pi_{1,\eta}\left(\nabla f_h^{\rm T}\Sigma\nabla f_h\right)\right\rvert\geq mx\right)+\P\left(\tau\leq m-1\right)\nonumber\\
         &\leq 2e^{-c\frac{mx^2}{1+m^{3/4}x^{7/4}}}+C_5me^{-\gamma m^{1/4}}+2e^{-cm^{1/4}}.
     \end{align}
      Here, the bound on $\P\left(\tau\leq m-1\right)$ is derived via the union bound
     \begin{align*}
         \P\left(\tau\leq m-1\right)\leq&\P\left(\tau_1\leq m-1\right)+\P\left(\tau_2\leq m-1\right)\\
         \leq &\sum_{k=0}^{m-1}\P\left(\Arrowvert w_{k}\Arrowvert_2>m^{1/8}\right)+\P\left(\langle\mathcal{H}\rangle_{m}-1>C_T\right)
         \leq C_5me^{-\gamma m^{1/4}}+2e^{-cm^{1/4}}.
     \end{align*}
     For $x>C_T$, the definition of $\tau$ implies $\langle\hat{\mathcal{H}}\rangle_{m}-1\leq C_T$. Since $C_T\geq 1$ and $\langle\hat{\mathcal{H}}\rangle_{m}\geq 0$, we strictly have
     \begin{align*}
         \P\left(\left\lvert\langle\hat{\mathcal{H}}\rangle_{m}-1\right\rvert\geq x\right)&\leq\P\left(\left\lvert\langle\hat{\mathcal{H}}\rangle_{m}-1\right\rvert>C_T\right)\\&\leq \P\left(\langle\hat{\mathcal{H}}\rangle_{m}-1>C_T\right)+\P\left(\langle\hat{\mathcal{H}}\rangle_{m}-1<-C_T\right)=0<C\exp{\left\{-m^{1/4}x^2\right\}}.
     \end{align*}
     For $0<x\leq C_T$, using (\ref{LA2}) with $C_T$ fixed and $\left(x/C_T\right)\leq 1$, we deduce
     \begin{align*}
     \P\left(\left\lvert\langle\hat{\mathcal{H}}\rangle_{m}-1\right\rvert\geq x\right)\leq& 2e^{-c\frac{mx^2}{1+m^{3/4}x^{7/4}}}+C_5me^{-\gamma m^{1/4}}+2e^{-cm^{1/4}}\\
     \leq&2e^{-c\frac{mx^2}{1+m^{3/4}C_T^{7/4}}}+Cme^{-c\frac{x^2}{C_T^2}m^{1/4}}\leq Ce^{-cx^2m^{1/4}}.
     \end{align*}
     We can thus choose $\delta_n=cm^{-1/8}$. Leveraging the standard Gaussian tail bound
     \begin{align}\label{normal}
     \frac{1}{\sqrt{2\pi}(1+x)}e^{-x^2/2}\leq1-\Phi(x)\leq\frac{1}{\sqrt{\pi}(1+x)}e^{-x^2/2},\quad x\geq0,
     \end{align}
     we observe that
     $$\frac{1-\Phi(x-y)}{1-\Phi(x)}=O\left(\exp\left\{xy-\frac{1}{2}y^2\right\}\right).$$
     Applying Proposition \ref{CMD} with $\epsilon_n=\delta_n=cm^{-1/8}$ yields for all $0<y\leq x=o(m^{1/8})$,
     \begin{align}\label{W11}
        &\frac{\P\big(\mathcal{H}_m/\sqrt{\mathcal{Y}_\eta}\geq x-y,\;\tau>m-1\big)}{1-\Phi(x)}\nonumber\\
        \leq&\frac{\P\big(\hat{\mathcal{H}}_m/\sqrt{\langle\hat{\mathcal{H}}\rangle_{m}}\geq x-y\big)}{1-\Phi(x)}
        =\frac{\P\big(\hat{\mathcal{H}}_m/\sqrt{\langle\hat{\mathcal{H}}\rangle_{m}}\geq x-y\big)}{1-\Phi(x-y)}\frac{1-\Phi(x-y)}{1-\Phi(x)}\nonumber\\
        \leq&\exp\left\{c_1\left(x^3m^{-1/8}+(1+x)m^{-1/8}\left\lvert\ln{\left(m^{-1/8}\right)}\right\rvert\right)\right\}\exp\left\{c_2xy\right\}\nonumber\\
        \leq&\exp\left\{c_3\left(x^3m^{-1/8}+(1+x)m^{-1/8}\left\lvert\ln{\left(m^{-1/8}\right)}\right\rvert+xy\right)\right\}.
     \end{align}

     Second, we focus on $\P\left(\mathcal{H}_m/\sqrt{\mathcal{Y}_{\eta}}\geq x-y,\;\tau\leq m-1\right)/\left(1-\Phi(x)\right)$. By Lemma \ref{ewk2} and Proposition \ref{sta},
     \begin{align*}
         \P\left(\mathcal{H}_m/\sqrt{\mathcal{Y}_{\eta}}\geq x-y,\;\tau\leq m-1\right)
         &\leq\P\left(\tau\leq m-1\right)\leq\P\left(\tau_1\leq m-1\right)+\P\left(\tau_2\leq m-1\right)\\
         &\leq \sum_{k=0}^{m-1}\P\left(\Arrowvert w_{k}\Arrowvert_2>m^{1/8}\right)+\P\left(\langle\mathcal{H}\rangle_{m}-1>C_T\right)\\
         &\leq C_5me^{-\gamma m^{1/4}}+2e^{-cm^{1/4}},
     \end{align*}
     which implies
     \begin{align}\label{W22}
         \P\left(\mathcal{H}_m/\sqrt{\mathcal{Y}_{\eta}}\geq x-y,\;\tau\leq m-1\right)/\left(1-\Phi(x)\right)\leq C(1+x)e^{c\left(x^2-m^{1/4}\right)}.
     \end{align}

     Next, we bound the remainder term $\P\left(\mathcal{R}_{\eta}/\sqrt{\mathcal{Y_{\eta}}}\geq y\right)/\left(1-\Phi(x)\right)$. Combining Proposition \ref{remainder} and Proposition \ref{sta}, for $y>cm^{\frac{1}{2}}\eta$, we have
     \begin{align*}
        \P\left(\frac{\mathcal{R}_\eta}{\sqrt{\mathcal{Y}_\eta}}\geq y\right)
        \leq&\P\left(\frac{\mathcal{R}_\eta}{\sqrt{\mathcal{Y}_\eta}}\geq y,\mathcal{Y}_\eta>\E\mathcal{Y}_\eta-\frac{1}{2}\E\mathcal{Y}_\eta\right)+\P\left(\mathcal{Y}_\eta\leq\E\mathcal{Y}_\eta-\frac{1}{2}\E\mathcal{Y}_\eta\right)\\
        \leq&\P\left(\frac{\mathcal{R}_\eta}{\sqrt{\E\mathcal{Y}_\eta/2}}\geq y\right)+\P\left(\left|\E\mathcal{Y}_\eta-\mathcal{Y}_\eta\right|\geq\frac{1}{2}\E\mathcal{Y}_\eta\right)\\
        \leq& C\exp\left\{-c_1 m\eta y^2\right\}+C\exp\left\{-c_2y^{\frac{2}{3}}\eta^{-\frac{2}{3}}\right\}+2\exp\left\{-c_3m^{1/4}\right\}.
     \end{align*}
     Since for all $y>cm^{\frac{1}{2}}\eta$, $y^{\frac{2}{3}}\eta^{-\frac{2}{3}}>m^{1/3}$, coupled with (\ref{normal}), we can obtain
     \begin{align}\label{tail probability}
        \frac{\P\left(\mathcal{R}_\eta/\sqrt{\mathcal{Y}_\eta}\geq y\right)}{1-\Phi(x)}
        &\leq C(1+x)e^{\frac{1}{2}x^2}\P\left(\mathcal{R}_\eta/\sqrt{\mathcal{Y}_\eta}\geq y\right)\nonumber\\
        &\leq C(1+x)\left(\exp\left\{c_1\left(x^2-m\eta y^2\right)\right\}+\exp\left\{c_3\left(x^2-m^{1/4}\right)\right\}\right).
    \end{align}

    Set $y=\frac{x+\sqrt{\ln{(m\eta)}}}{\sqrt{m\eta}}+m^{\frac{1}{2}}\eta$. Then for $\sqrt{\frac{\ln{(m\eta)}}{m\eta}}+m^{\frac{1}{2}}\eta\leq x=o(m^{1/8})$ and $\eta^{-1}\ll m\ll \eta^{-2}$, it follows that
    \begin{align}\label{W33}
        &\frac{\P\big(\mathcal{H}_m/\sqrt{\mathcal{Y}_\eta}\geq x-y,\;\tau\leq m-1\big)}{1-\Phi(x)}+\frac{\P\left(\mathcal{R}_\eta/\sqrt{\mathcal{Y}_\eta}\geq y\right)}{1-\Phi(x)}\nonumber\\
        \leq &C(1+x)\left(\exp\left\{c_1\left(x^2-\left(x+\sqrt{\ln{(m\eta)}}+m\eta^{\frac{3}{2}}\right)^{2}\right)\right\}+\exp\left\{c_3\left(x^2-m^{1/4}\right)\right\}\right)\to 0,\quad\text{as}\quad m\to+\infty,
    \end{align}
    uniformly in $x$. Finally, from (\ref{W11})--(\ref{W33}), we obtain for $\sqrt{\frac{\ln{(m\eta)}}{m\eta}}+m^{\frac{1}{2}}\eta\leq x=o(m^{1/8})$ and $\eta^{-1}\ll m\ll \eta^{-2}$,
    \begin{align}\label{W1}
        \frac{\P\left(W_\eta\geq x\right)}{1-\Phi(x)}
       \leq\exp\left\{c_3\left(x^3m^{-1/8}+x^2\left(m\eta\right)^{-\frac{1}{2}}+(1+x)m^{-1/8}\left\lvert\ln{\left(m^{-1/8}\right)}\right\rvert+x\left(\sqrt{\frac{\ln{(m\eta)}}{m\eta}}+m^{\frac{1}{2}}\eta\right)\right)\right\}.
    \end{align}

     Similarly, the lower bound can be derived as: for all
     $$\sqrt{\frac{\ln{(m\eta)}}{m\eta}}+m^{\frac{1}{2}}\eta\leq x=o\left(m^{1/24}\wedge\left(m\eta\right)^{\frac{1}{4}}\wedge\left(m^{-1/2}\eta^{-1}\right)\right),\quad \eta^{-1}\ll m\ll \eta^{-2},$$
     we have
     \begin{align}\label{W2}
         \frac{\P\left(W_\eta\geq x\right)}{1-\Phi(x)}
       \geq &\frac{\P\big(\mathcal{H}_m/\sqrt{\mathcal{Y}_\eta}\geq x+y\big)}{1-\Phi(x)}-\frac{\P\left(\mathcal{R}_{\eta}/\sqrt{\mathcal{Y_{\eta}}}\leq -y\right)}{1-\Phi(x)}\nonumber\\
       \geq &\frac{\P\big(\mathcal{H}_m/\sqrt{\mathcal{Y}_\eta}\geq x+y,\;\tau>m-1\big)}{1-\Phi(x)}-\frac{\P\left(\mathcal{R}_{\eta}/\sqrt{\mathcal{Y_{\eta}}}\leq -y\right)}{1-\Phi(x)}\nonumber\\
       = &\frac{\P\big(\hat{\mathcal{H}}_m/\sqrt{\langle\hat{\mathcal{H}}\rangle_m}\geq x+y,\;\tau>m-1\big)}{1-\Phi(x)}-\frac{\P\left(\mathcal{R}_{\eta}/\sqrt{\mathcal{Y_{\eta}}}\leq -y\right)}{1-\Phi(x)}\nonumber\\
       \geq &\frac{\P\big(\hat{\mathcal{H}}_m/\sqrt{\langle\hat{\mathcal{H}}\rangle_m}\geq x+y\big)}{1-\Phi(x)}-\frac{\P\left(\tau\leq m-1\right)}{1-\Phi(x)}-\frac{\P\left(\mathcal{R}_{\eta}/\sqrt{\mathcal{Y_{\eta}}}\leq -y\right)}{1-\Phi(x)}\nonumber\\
       \geq &\exp\left\{-c_3\left(x^3m^{-1/8}+x^2\left(m\eta\right)^{-\frac{1}{2}}+(1+x)m^{-1/8}\left\lvert\ln{\left(m^{-1/8}\right)}\right\rvert+x\left(\sqrt{\frac{\ln{(m\eta)}}{m\eta}}+m^{1/2}\eta\right)\right)\right\}\nonumber\\
       &-C(1+x)\left(\exp\left\{c_1\left(x^2-\left(x+\sqrt{\ln{(m\eta)}}+m\eta^{3/2}\right)^{2}\right)\right\}+\exp\left\{c_3\left(x^2-m^{1/4}\right)\right\}\right)\nonumber\\
       \geq &\exp\left\{-c_3\left(x^3m^{-1/8}+x^2\left(m\eta\right)^{-\frac{1}{2}}+(1+x)m^{-1/8}\left\lvert\ln{\left(m^{-1/8}\right)}\right\rvert+x\left(\sqrt{\frac{\ln{(m\eta)}}{m\eta}}+m^{1/2}\eta\right)\right)\right\}.
     \end{align}
    Combining (\ref{W1}) and (\ref{W2}) gives the logarithmic relative error bound in Theorem~\ref{W}. Applying the same argument to $-h$ gives the corresponding bound for $-W_{\eta}$. 
    
    Following the proof of Theorem~2.2 in \cite{WANG2026}, we prove the uniform convergence assertion in Theorem \ref{W} using the logarithmic relative error bounds established above. Set
    \begin{align*}
        a_{m,\eta}:=\sqrt{\frac{\ln(m\eta)}{m\eta}}+\sqrt{m}\eta,\quad b_{m,\eta}:=\big(\sqrt{m}\eta\big)^{-1}\wedge m^{1/24}\wedge\big(m\eta\big)^{1/4}.
    \end{align*}
    Under the joint asymptotic regime $\eta^{-1}\ll m\ll \eta^{-2}$, we have $a_{m,\eta}\to 0$ and $b_{m,\eta}\to\infty$ as $m\to\infty$. For $s\in\{-1,1\}$ and $a_{m,\eta}\leq x=o(b_{m,\eta})$, the logarithmic bound gives
    \begin{align*}
        \left\lvert\ln\frac{\P\left(sW_{\eta}>x\right)}{1-\Phi(x)}\right\rvert
        \leq c\left(x^3m^{-1/8}+x^2\left(m\eta\right)^{-\frac{1}{2}}+(1+x)m^{-1/8}\left\lvert\ln{\left(m^{-1/8}\right)}\right\rvert+xa_{m,\eta}\right)=: E_{m,\eta}(x).
    \end{align*}

    First consider $0\leq x\leq a_{m,\eta}$. Since $a_{m,\eta}=o(b_{m,\eta})$, we apply the logarithmic bound at $x=a_{m,\eta}$. Setting $\rho_{m,\eta}:=E_{m,\eta}(a_{m,\eta})$, we have $\rho_{m,\eta}\to 0$ as $m\to\infty$ and 
    \begin{align*}
        e^{-\rho_{m,\eta}}\bigl(1-\Phi(a_{m,\eta})\bigr)\leq \P\bigl(sW_{\eta}>a_{m,\eta}\bigr)\leq e^{\rho_{m,\eta}}\bigl(1-\Phi(a_{m,\eta})\bigr),\quad s\in\{-1,1\}. 
    \end{align*}
    For $0\leq x\leq a_{m,\eta}$, the event inclusions yield
    \begin{align*}
        \P(sW_{\eta}>a_{m,\eta})\leq \P(sW_{\eta}>x)\leq 1-\P(-sW_{\eta}>a_{m,\eta}).
    \end{align*}
    Consequently,
    \begin{align*}
        e^{-\rho_{m,\eta}}\bigl(1-\Phi(a_{m,\eta})\bigr)\leq\P(sW_{\eta}>x)\leq 1-e^{-\rho_{m,\eta}}\bigl(1-\Phi(a_{m,\eta})\bigr).
    \end{align*}
    Using $\Phi(0)=\frac{1}{2}$, the Lipschitz constant $\frac{1}{\sqrt{2\pi}}$ of $\Phi$, and $1-e^{-\rho_{m,\eta}}\leq\rho_{m,\eta}$, we obtain
    \begin{align*}
        \P(sW_{\eta}>x)-\bigl(1-\Phi(x)\bigr)&\leq\Phi(a_{m,\eta})+\Phi(x)-1+\bigl(1-e^{-\rho_{m,\eta}}\bigr)\bigl(1-\Phi(a_{m,\eta})\bigr)\leq\frac{a_{m,\eta}+x}{\sqrt{2\pi}}+\rho_{m,\eta},\\
        \bigl(1-\Phi(x)\bigr)-\P(sW_{\eta}>x)&\leq\Phi(a_{m,\eta})-\Phi(x)+\bigl(1-e^{-\rho_{m,\eta}}\bigr)\bigl(1-\Phi(a_{m,\eta})\bigr)\leq\frac{a_{m,\eta}-x}{\sqrt{2\pi}}+\rho_{m,\eta}.
    \end{align*}
    Consequently,
    \begin{align*}
        \sup_{0\leq x\leq a_{m,\eta}}\bigl\lvert\P(sW_{\eta}>x)-\bigl(1-\Phi(x)\bigr)\bigr\rvert\leq C(a_{m,\eta}+\rho_{m,\eta}). 
    \end{align*}
    Since $1-\Phi(x)\geq 1-\Phi(a_{m,\eta})\geq 1/4$ on $0\leq x\leq a_{m,\eta}$ for all sufficiently large $m$, it follows that
    \begin{align}\label{C1}
        \sup_{0\leq x\leq a_{m,\eta}}\biggl\lvert\frac{\P(sW_{\eta}>x)}{1-\Phi(x)}-1\biggr\rvert\leq C(a_{m,\eta}+\rho_{m,\eta})\to0,\quad\text{as}\quad m\to \infty. 
    \end{align}

    Next let $r_{m,\eta}$ be any deterministic sequence satisfying $a_{m,\eta}\leq r_{m,\eta}=o(b_{m,\eta})$. By monotonicity of $E_{m,\eta}$, the logarithmic error on $a_{m,\eta}\leq x\leq r_{m,\eta}$ is bounded by $\epsilon_{m,\eta}:=E_{m,\eta}(r_{m,\eta})$, and $\epsilon_{m,\eta}\to 0$ as $m\to\infty$. Applying $|e^u-1|\leq |u|e^{|u|}$ gives
    \begin{align}\label{C2}
        \sup_{a_{m,\eta}\leq x\leq r_{m,\eta}}\biggl\lvert\frac{\P(sW_{\eta}>x)}{1-\Phi(x)}-1\biggr\rvert\leq \epsilon_{m,\eta}e^{\epsilon_{m,\eta}}\to 0,\quad\text{as}\quad m\to\infty.
    \end{align}
    Combining the two estimates proves uniform convergence on $0\leq x=o(b_{m,\eta})$ for both signs.\qed

\section{Proof of Theorem \ref{S}}\label{Proof2}
Assume that $\varepsilon_x\in(0,1/2]$. It is easy to see that for all $x\geq0$,
\begin{align}\label{P_u}
&\P\big(S_\eta>x\big)\nonumber\\
=&\P\big(\sqrt{m}(\Pi_\eta(h)-\pi_{1,\eta}(h))>x\sqrt{\mathcal{V}_\eta}\big)\nonumber\\
=&\P\big(\sqrt{m}(\Pi_\eta(h)-\pi_{1,\eta}(h))>x\sqrt{\mathcal{V}_\eta},\mathcal{V}_\eta\geq(1-\varepsilon_x)\mathcal{Y}_\eta\big)+\P\big(\sqrt{m}(\Pi_\eta(h)-\pi_{1,\eta}(h))>x\sqrt{\mathcal{V}_\eta},\mathcal{V}_\eta<(1-\varepsilon_x)\mathcal{Y}_\eta\big)\nonumber\\
\leq&\P\big(W_\eta\geq x\sqrt{1-\varepsilon_x}\big)+\P\big(\mathcal{V}_\eta-\mathcal{Y}_\eta<-\varepsilon_x\mathcal{Y}_\eta,\mathcal{Y}_\eta\geq\frac{1}{2}\E\mathcal{Y}_\eta\big)+\P\big(\mathcal{V}_\eta-\mathcal{Y}_\eta<-\varepsilon_x\mathcal{Y}_\eta,\mathcal{Y}_\eta<\frac{1}{2}\E\mathcal{Y}_\eta\big)\nonumber\\
\leq&\P\big(W_\eta\geq x\sqrt{1-\varepsilon_x}\big)+\P\big(\mathcal{V}_\eta-\mathcal{Y}_\eta<-\frac{1}{2}\varepsilon_x\E\mathcal{Y}_\eta\big)+\P\big(\mathcal{Y}_\eta-\E\mathcal{Y}_\eta<-\frac{1}{2}\E\mathcal{Y}_\eta\big):=P_1+P_2+P_3.
\end{align}

First, by Theorem \ref{W} and the Gaussian tail bound (\ref{normal}), for all $$\sqrt{\frac{\ln{(m\eta)}}{m\eta}}+m^{\frac{1}{2}}\eta\leq x=o\left(m^{1/24}\wedge\left(m\eta\right)^{\frac{1}{4}}\wedge\left(m^{-1/2}\eta^{-1}\right)\right),\quad \eta^{-1}\ll m\ll \eta^{-2},$$
we have
\begin{align}\label{P_1}
P_1
\leq&\Big(1-\Phi\big(x\sqrt{1-\varepsilon_x}\big)\Big)\exp\Bigg\{c\Bigg(x^3m^{-1/8}+x^2\left(m\eta\right)^{-\frac{1}{2}}\nonumber\\&\qquad\qquad\qquad\qquad\qquad\qquad+(1+x)m^{-1/8}\left\lvert\ln{\left(m^{-1/8}\right)}\right\rvert+x\left(\sqrt{\frac{\ln{(m\eta)}}{m\eta}}+m^{1/2}\eta\right)\Bigg)\Bigg\}\nonumber\\
\leq&\Big(1-\Phi\big(x\big)\Big)\exp\Bigg\{c\Bigg(x^2\varepsilon_x+x^3m^{-1/8}+x^2\left(m\eta\right)^{-\frac{1}{2}}\nonumber\\&\qquad\qquad\qquad\qquad\qquad\qquad+(1+x)m^{-1/8}\left\lvert\ln{\left(m^{-1/8}\right)}\right\rvert+x\left(\sqrt{\frac{\ln{(m\eta)}}{m\eta}}+m^{1/2}\eta\right)\Bigg)\Bigg\}.
\end{align}

Second, since $\E\mathcal{Y}_{\eta}=1$, it follows from (\ref{dif}) that for all $x\geq0$,
\begin{align*}
&P_2
=\P\big(\mathcal{V}_\eta-\mathcal{Y}_\eta<-\frac{1}{2}\varepsilon_x\E\mathcal{Y}_\eta\big)
\leq\P\big(\lvert\mathcal{V}_\eta-\mathcal{Y}_\eta\rvert>\frac{1}{2}\varepsilon_x\E\mathcal{Y}_\eta\big)\nonumber\\
=&\P\Bigg(\Bigg\lvert\sum_{k=0}^{m-1}\big(\eta^{-2}\nabla f_h^{\rm T}(w_k)\left(w_{k+1}-w_k+\eta\nabla P(w_k)\right)\left(w_{k+1}-w_k+\eta\nabla P(w_k)\right)^{\rm T}\nabla f_h(w_k)\nonumber\\
&\quad\quad\quad\quad\quad\quad\quad\quad\quad\quad\quad\quad\quad\quad\quad\quad\quad\quad\quad-\nabla f_h^{\rm T}(w_k)\Sigma(w_k)\nabla f_h(w_k)\big)\Bigg\rvert>\frac{1}{2}\varepsilon_xm\Bigg)\nonumber\\
=&\P\Bigg(\Bigg\lvert\sum_{k=0}^{m-1}\big(\nabla f_h^{\rm T}(w_k)\left(\left(\nabla P(w_k)-\nabla\psi(w_k,\zeta_{k+1})\right)\left(\nabla P(w_k)-\nabla\psi(w_k,\zeta_{k+1})\right)^{\rm T}-\Sigma(w_k)\right)\nabla f_h(w_k)\big)\Bigg\rvert>\frac{1}{2}\varepsilon_xm\Bigg).
\end{align*}
Recall $\mathcal{F}_k=\sigma\big(w_0,\zeta_i,1\leq i\leq k\big)$, and set
$$
\Psi_{k+1}=\nabla f_h^{\rm T}(w_k)\left(\nabla P(w_k)-\nabla\psi(w_k,\zeta_{k+1})\right)\left(\nabla P(w_k)-\nabla\psi(w_k,\zeta_{k+1})\right)^{\rm T}\nabla f_h(w_k)-\nabla f_h^{\rm T}(w_k)\Sigma(w_k)\nabla f_h(w_k).
$$
Then $\big(\Psi_{k+1},\mathcal{F}_{k+1}\big)_{k\geq 0}$ is a martingale difference sequence. By (\ref{nabla-psi-2}), (\ref{P2}) and Assumption \ref{conditions-2}, we have
\begin{align*}
    \E_k\Arrowvert\Psi_{k+1}\Arrowvert^i
    &\leq\Arrowvert\nabla f_h(w_k)\Arrowvert_2^{2i}\cdot\E_k\left(3\Arrowvert\nabla P(w_k)\Arrowvert_2^2+2\Arrowvert\nabla\psi(w_k,\zeta_{k+1})\Arrowvert_2^2+\E_k\Arrowvert\nabla\psi(w_k,\zeta_{k+1})\Arrowvert_2^2\right)^i\\
    &\leq\Arrowvert\nabla f_h(w_k)\Arrowvert_2^{2i}\cdot\E_k\left(12L^2\Arrowvert w_k\Arrowvert_2^2+6\Arrowvert\nabla P(0)\Arrowvert_2^2+2C_2^2+4\Arrowvert\nabla\psi(0,\zeta_{k+1})\Arrowvert_2^2\right)^i\\
    &\leq C^i\left(1+\Arrowvert w_k\Arrowvert_2^{2i}+i!\right).
\end{align*}
An application of Lemma \ref{martingale difference} therefore gives
\begin{align}\label{P_2}
    P_2
    \leq\P\Bigg(\Bigg\lvert\sum_{k=0}^{m-1}\Psi_{k+1}\Bigg\rvert>\frac{1}{2}\varepsilon_xm\Bigg)\leq Ce^{-c\varepsilon_x^{2/3}m^{1/3}}.
\end{align}

Third, using Proposition \ref{sta} and $\E\mathcal{Y}_{\eta}=1$, we deduce that for all $x\geq0$,
\begin{align}\label{P_3}
P_3
&=\P\big(\mathcal{Y}_\eta-\E\mathcal{Y}_\eta<-\frac{1}{2}\E\mathcal{Y}_\eta\big)\leq\P\big(\lvert\mathcal{Y}_\eta-\E\mathcal{Y}_\eta\rvert>\frac{1}{2}\E\mathcal{Y}_\eta\big)\nonumber\\
&=\P\left(\left\lvert\sum_{k=0}^{m-1}\left(\nabla f_h^{\rm T}(w_k)\Sigma(w_k)\nabla f_h(w_k)\right)-m\pi_{1,\eta}\left(\nabla f_h^{\rm T}\Sigma\nabla f_h\right)\right\rvert>\frac{1}{2}m\right)\leq 2e^{-cm^{1/4}}.
\end{align}

Finally, choose $\varepsilon_x=c_0\left(m\eta\right)^{-\frac{1}{2}}$ with $c_0>0$. Combining (\ref{P_u})--(\ref{P_3}) and the Gaussian tail bound (\ref{normal}), we deduce that for all $\sqrt{\frac{\ln{(m\eta)}}{m\eta}}+m^{\frac{1}{2}}\eta\leq x=o\left(m^{1/24}\wedge\left(m\eta\right)^{\frac{1}{4}}\wedge\left(m^{-1/2}\eta^{-1}\right)\right)$ and $\eta^{-1}\ll m\ll \eta^{-2}$,
\begin{align*}
\P\big(S_\eta>x\big)\leq&\Big(1-\Phi\big(x\big)\Big)\exp\Bigg\{c\Bigg(x^2\varepsilon_x+x^3m^{-1/8}+x^2\left(m\eta\right)^{-\frac{1}{2}}\nonumber\\&\qquad\qquad\qquad\qquad\qquad\qquad+(1+x)m^{-1/8}\left\lvert\ln{\left(m^{-1/8}\right)}\right\rvert+x\left(\sqrt{\frac{\ln{(m\eta)}}{m\eta}}+m^{1/2}\eta\right)\Bigg)\Bigg\}\\
&+c_1\exp\left\{-c\varepsilon_x^{2/3}m^{1/3}\right\}+2e^{-c_2m^{1/4}}\\
\leq&\Big(1-\Phi\big(x\big)\Big)\exp\left\{c\left(x^3m^{-1/8}+x^2\left(m\eta\right)^{-\frac{1}{2}}+(1+x)m^{-1/8}\left\lvert\ln{\left(m^{-1/8}\right)}\right\rvert+x\left(\sqrt{\frac{\ln{(m\eta)}}{m\eta}}+m^{1/2}\eta\right)\right)\right\}.
\end{align*}

We now estimate the lower bound. Notice that for all $x\geq0$,
\begin{align}\label{P_l}
\P\big(S_\eta>x\big)
\geq&\P\big(\sqrt{m}(\Pi_\eta(h)-\pi_{1,\eta}(h))>x\sqrt{\mathcal{V}_\eta},\mathcal{V}_\eta<(1+\varepsilon_x)\mathcal{Y}_\eta\big)\nonumber\\
\geq&\P\big(W_\eta\geq x\sqrt{1+\varepsilon_x},\mathcal{V}_\eta<(1+\varepsilon_x)\mathcal{Y}_\eta\big)\geq\P\big(W_\eta\geq x\sqrt{1+\varepsilon_x}\big)-\P\big(\mathcal{V}_\eta\geq(1+\varepsilon_x)\mathcal{Y}_\eta\big)\nonumber\\
=&\P\big(W_\eta\geq x\sqrt{1+\varepsilon_x}\big)-\P\big(\mathcal{V}_\eta\geq(1+\varepsilon_x)\mathcal{Y}_\eta,\mathcal{Y}_\eta\leq\frac{1}{2}\E\mathcal{Y}_\eta\big)-\P\big(\mathcal{V}_\eta\geq(1+\varepsilon_x)\mathcal{Y}_\eta,\mathcal{Y}_\eta>\frac{1}{2}\E\mathcal{Y}_\eta\big)\nonumber\\
\geq&\P\big(W_\eta\geq x\sqrt{1+\varepsilon_x}\big)-\P\big(\mathcal{Y}_\eta-\E\mathcal{Y}_\eta\leq-\frac{1}{2}\E\mathcal{Y}_\eta\big)-\P\big(\mathcal{V}_\eta-\mathcal{Y}_\eta\geq\frac{1}{2}\varepsilon_x\E\mathcal{Y}_\eta\big)
:=P_4-P_5-P_6.
\end{align}

First, by Theorem \ref{W} and the Gaussian tail bound (\ref{normal}), for all $$\sqrt{\frac{\ln{(m\eta)}}{m\eta}}+m^{\frac{1}{2}}\eta\leq x=o\left(m^{1/24}\wedge\left(m\eta\right)^{\frac{1}{4}}\wedge\left(m^{-1/2}\eta^{-1}\right)\right),\quad \eta^{-1}\ll m\ll \eta^{-2},$$
we have
\begin{align}\label{P_4}
P_4
&\geq\Big(1-\Phi\big(x\sqrt{1+\varepsilon_x}\big)\Big)\exp\Bigg\{-c_3\Bigg(x^3m^{-1/8}+x^2\left(m\eta\right)^{-\frac{1}{2}}\nonumber\\&\qquad\qquad\qquad\qquad\qquad\qquad\qquad+(1+x)m^{-1/8}\left\lvert\ln{\left(m^{-1/8}\right)}\right\rvert+x\left(\sqrt{\frac{\ln{(m\eta)}}{m\eta}}+m^{1/2}\eta\right)\Bigg)\Bigg\}\nonumber\\
&\geq\left(1-\Phi(x)\right)\exp\Bigg\{-c\Bigg(x^2\varepsilon_x+x^3m^{-1/8}+x^2\left(m\eta\right)^{-\frac{1}{2}}\nonumber\\&\qquad\qquad\qquad\qquad\qquad\qquad\qquad+(1+x)m^{-1/8}\left\lvert\ln{\left(m^{-1/8}\right)}\right\rvert+x\left(\sqrt{\frac{\ln{(m\eta)}}{m\eta}}+m^{1/2}\eta\right)\Bigg)\Bigg\}.
\end{align}
Second, from Proposition \ref{sta} with $y=cm$, we get for all $x\geq0$,
\begin{align}\label{P_5}
P_5
=\P\big(\mathcal{Y}_\eta-\E\mathcal{Y}_\eta\leq-\frac{1}{2}\E\mathcal{Y}_\eta\big)
\leq2e^{-cm^{1/4}}.
\end{align}
Third, following the same argument as in (\ref{P_2}), we get for all $x\geq0$,
\begin{align}\label{P_6}
P_6
=\P\big(\mathcal{V}_\eta-\mathcal{Y}_\eta\geq\frac{1}{2}\varepsilon_x\E\mathcal{Y}_\eta\big)
\leq Ce^{-c\varepsilon_x^{2/3}m^{1/3}}.
\end{align}
Finally, take $\varepsilon_x=c_0\left(m\eta\right)^{-\frac{1}{2}}$ with $c_0>0$. Combining (\ref{P_l})--(\ref{P_6}) and the Gaussian tail bound (\ref{normal}), we deduce that for all $\sqrt{\frac{\ln{(m\eta)}}{m\eta}}+m^{\frac{1}{2}}\eta\leq x=o\left(m^{1/24}\wedge\left(m\eta\right)^{\frac{1}{4}}\wedge\left(m^{-1/2}\eta^{-1}\right)\right)$ and $\eta^{-1}\ll m\ll \eta^{-2}$,
\begin{align*}
\P\big(S_\eta>x\big)
\geq&\Big(1-\Phi(x)\Big)\exp\Bigg\{-c\Bigg(x^2\varepsilon_x+x^3m^{-1/8}+x^2\left(m\eta\right)^{-\frac{1}{2}}\nonumber\\&\qquad\qquad\qquad\qquad\qquad\qquad+(1+x)m^{-1/8}\left\lvert\ln{\left(m^{-1/8}\right)}\right\rvert+x\left(\sqrt{\frac{\ln{(m\eta)}}{m\eta}}+m^{1/2}\eta\right)\Bigg)\Bigg\}\\
&-C\exp\left\{-cc_0^{2/3}\eta^{-1/3}\right\}-2e^{-c_1m^{1/4}}\\
\geq&\Big(1-\Phi(x)\Big)\exp\Bigg\{-c\Bigg(x^3m^{-1/8}+x^2\left(m\eta\right)^{-\frac{1}{2}}\nonumber\\&\qquad\qquad\qquad\qquad\qquad\qquad+(1+x)m^{-1/8}\left\lvert\ln{\left(m^{-1/8}\right)}\right\rvert+x\left(\sqrt{\frac{\ln{(m\eta)}}{m\eta}}+m^{1/2}\eta\right)\Bigg)\Bigg\}.
\end{align*}
Thus we obtain upper and lower bounds for the tail probability $\P\big(S_\eta>x\big)$ over the stated deviation range. The corresponding bound for $-S_\eta$ follows upon replacing $h$ by $-h$. Applying the same argument in the proof Theorem \ref{W} to these logarithmic bounds yields uniform convergence for both signs.\qed

\section{Proofs of Theorem \ref{W-bound} and Theorem \ref{S-bound}}\label{Proof3}

Under Assumption \ref{conditions-4}, the diffusion matrix $\Sigma(w)$ remains uniformly bounded. Following the methodology developed for the unbounded $\Sigma(w)$ setting in Theorems \ref{W} and \ref{S}, the proofs of Theorems \ref{W-bound} and \ref{S-bound} are carried out below using Proposition \ref{sta_bound} and Lemma \ref{martingale differences_bound}, respectively.

\subsection{Proof of Theorem \ref{W-bound}}
According to the decomposition (\ref{decomposition}), we have for any $0<y\leq x=o(\sqrt{m})$,
    \begin{align}\label{dec_bound}
        \P\left(W_{\eta}>x\right)=\P\left(\frac{\mathcal{H}_m+\mathcal{R}_{\eta}}{\sqrt{\mathcal{Y}_{\eta}}}\geq x\right)\leq \P\left(\mathcal{H}_m/\sqrt{\mathcal{Y}_{\eta}}>x-y\right)+\P\left(\mathcal{R}_{\eta}/\sqrt{\mathcal{Y}_{\eta}}>y\right).
    \end{align}

    First, to estimate $\P\left(\mathcal{H}_m/\sqrt{\mathcal{Y}_{\eta}}\geq x-y\right)/\left(1-\Phi(x)\right)$. Recall $\mathcal{F}_{k+1}=\sigma(w_0,\zeta_i,1\leq i\leq k+1)$, consider the martingale difference sequence $\left(-\frac{1}{\sqrt{m}}\big<\nabla f_h(w_k),\nabla P(w_k)-\nabla\psi(w_k,\zeta_{k+1})\big>,\mathcal{F}_{k+1}\right)_{k\geq 0}$. Under Assumptions \ref{conditions-3} and \ref{conditions-4}, and the uniform boundedness of $\Arrowvert\nabla f_h\Arrowvert_2$, we have for all $k\geq 2$ and $1\leq i\leq m$,
    \begin{align*}
        &\left\lvert\E\left(\left(-\frac{1}{\sqrt{m}}\big<\nabla f_h(w_{i-1}),\nabla P(w_{i-1})-\nabla\psi(w_{i-1},\zeta_i)\big>\right)^k\Big|\mathcal{F}_{i-1}\right)\right\rvert\\
        \leq&\left(\frac{1}{\sqrt{m}}\|\nabla f_h(w_{i-1})\|_2\right)^k\E\left(\|\nabla P(w_{i-1})-\nabla\psi(w_{i-1},\zeta_i)\|_2^k\Big|\mathcal{F}_{i-1}\right)\\
        \leq&\left(\frac{1}{\sqrt{m}}\|\nabla f_h(w_{i-1})\|_2\right)^k\E\left(C_3^k\left(1+\|\xi_i\|_2^k\right)\right)\leq \frac{1}{2}k! \left(c\frac{1}{\sqrt{m}}\|\nabla f_h(w_{i-1})\|_2\right)^k,
    \end{align*}
    and
    \begin{align*}
        &\left\lvert\E\left(\left(-\frac{1}{\sqrt{m}}\big<\nabla f_h(w_{i-1}),\nabla P(w_{i-1})-\nabla\psi(w_{i-1},\zeta_i)\big>\right)^2\Big|\mathcal{F}_{i-1}\right)\right\rvert\\
        =&\frac{1}{m}\nabla f_h(w_{i-1})^{\rm T}\E\left(\left(\nabla P(w_{i-1})-\nabla\psi(w_{i-1},\zeta_i)\right
        )\left(\nabla P(w_{i-1})-\nabla\psi(w_{i-1},\zeta_i)\right
        )^{\rm T}\Big|\mathcal{F}_{i-1}\right)\nabla f_h(w_{i-1})\\
        =&\frac{1}{m}\nabla f_h(w_{i-1})^{\rm T}\Sigma(w_{i-1})\nabla f_h(w_{i-1})\geq \frac{1}{m}\lambda\|\nabla f_h(w_{i-1})\|_2^2.
    \end{align*}
    Hence the Bernstein condition (see (4) in \cite{GRAMA}) holds with $\epsilon_n=c\frac{1}{\sqrt{m}}$. Moreover, the quadratic variation of $\mathcal{H}_{m}$ satisfies
    \begin{align*}
     \big<\mathcal{H}\big>_m=\sum_{k=0}^{m-1}\E\left(\left(-\frac{1}{\sqrt{m}}\big<\nabla f_h(w_k),\nabla P(w_k)-\nabla\psi(w_k,\zeta_{k+1})\big>\right)^2\Big|\mathcal{F}_k\right)=\mathcal{Y}_\eta.
     \end{align*}
     Since $\E\mathcal{Y}_{\eta}=1$, Proposition \ref{sta_bound} implies the concentration inequality
     \begin{align*}
         \P\left(\left\lvert\langle\mathcal{H}\rangle_m-1\right\rvert\geq x\right)&=\P\left(\left\lvert\mathcal{Y}_{\eta}-\E\mathcal{Y}_{\eta}\right\rvert\geq x\right)\\&=\P\left(\left\lvert\frac{1}{m}\sum_{k=0}^{m-1}\left(\nabla f_h^{\rm T}(w_k)\Sigma(w_k)\nabla f_h(w_k)\right)-\pi_{1,\eta}\left(\nabla f_h^{\rm T}\Sigma\nabla f_h\right)\right\rvert\geq x\right)\\
         &=\P\left(\left\lvert\sum_{k=0}^{m-1}\left(\nabla f_h^{\rm T}(w_k)\Sigma(w_k)\nabla f_h(w_k)\right)-m\pi_{1,\eta}\left(\nabla f_h^{\rm T}\Sigma\nabla f_h\right)\right\rvert\geq mx\right)\leq 2e^{-cmx^2},
     \end{align*}
     so that $\delta_n=c\frac{1}{\sqrt{m}}$. Using the Gaussian tail bound (\ref{normal}), we have $\left(1-\Phi(x-y)\right)/\left(1-\Phi(x)\right)=O\left(\exp\{xy-\frac{1}{2}y^2\}\right)$. Applying Proposition \ref{CMD} with $\epsilon_n=\delta_n=c\frac{1}{\sqrt{m}}$, we get for all $0<y\leq x=o(\sqrt{m})$,
     \begin{align}\label{main_bound}
        \frac{\P\big(\mathcal{H}_m/\sqrt{\mathcal{Y}_\eta}\geq x-y\big)}{1-\Phi(x)}
        &=\frac{\P\big(\mathcal{H}_m/\sqrt{\mathcal{Y}_\eta}\geq x-y\big)}{1-\Phi(x-y)}\frac{1-\Phi(x-y)}{1-\Phi(x)}\nonumber\\
        &\leq \exp\left\{c_1\left(x^3m^{-1/2}+(1+x)m^{-1/2}\left\lvert\ln{\left(m^{-1/2}\right)}\right\rvert\right)\right\}\exp\left\{c_2xy\right\}\nonumber\\
        &\leq \exp\left\{c_3\left(x^3m^{-1/2}+(1+x)m^{-1/2}\left\lvert\ln{\left(m^{-1/2}\right)}\right\rvert+xy\right)\right\}.
     \end{align}

     Second, we focus on $\P\left(\mathcal{R}_{\eta}/\sqrt{\mathcal{Y_{\eta}}}\geq y\right)/\left(1-\Phi(x)\right)$. Using Proposition \ref{remainder} and Proposition \ref{sta_bound}, we have for $y>cm^{\frac{1}{2}}\eta$ that
     \begin{align*}
        \P\left(\frac{\mathcal{R}_\eta}{\sqrt{\mathcal{Y}_\eta}}\geq y\right)
        \leq&\P\left(\frac{\mathcal{R}_\eta}{\sqrt{\mathcal{Y}_\eta}}\geq y,\mathcal{Y}_\eta>\E\mathcal{Y}_\eta-\frac{1}{2}\E\mathcal{Y}_\eta\right)+\P\left(\mathcal{Y}_\eta\leq\E\mathcal{Y}_\eta-\frac{1}{2}\E\mathcal{Y}_\eta\right)\\
        \leq&\P\left(\frac{\mathcal{R}_\eta}{\sqrt{\E\mathcal{Y}_\eta/2}}\geq y\right)+\P\left(\left|\E\mathcal{Y}_\eta-\mathcal{Y}_\eta\right|\geq\frac{1}{2}\E\mathcal{Y}_\eta\right)\\
        \leq& C\exp\left\{-c_1m\eta y^2\right\}+C\exp\left\{-c_2y^{\frac{2}{3}}\eta^{-\frac{2}{3}}\right\}+2\exp\left\{-c_3m\right\}.
     \end{align*}
     Since for all $y>cm^{\frac{1}{2}}\eta$, $y^{\frac{2}{3}}\eta^{-\frac{2}{3}}>m^{1/3}$, combined with the Gaussian tail bound (\ref{normal}), this leads to
     \begin{align}\label{tail probability-bound}
        \frac{\P\left(\mathcal{R}_\eta/\sqrt{\mathcal{Y}_\eta}\geq y\right)}{1-\Phi(x)}
        &\leq C(1+x)e^{\frac{1}{2}x^2}\P\left(\mathcal{R}_\eta/\sqrt{\mathcal{Y}_\eta}\geq y\right)\nonumber\\
        &\leq C(1+x)\left(\exp\left\{c_1\left(x^2-m\eta y^2\right)\right\}+\exp\left\{c_2\left(x^2-m^{1/3}\right)\right\}\right).
    \end{align}

    Finally, substituting (\ref{main_bound}) and (\ref{tail probability-bound}) into (\ref{dec_bound}), for $cm^{\frac{1}{2}}\eta<y\leq x=o(m^{1/6})$ and $\eta^{-1}\ll m\ll \eta^{-2}$,
    \begin{align*}
       \frac{\P\left(W_\eta\geq x\right)}{1-\Phi(x)}
       \leq &\frac{\P\big(\mathcal{H}_m/\sqrt{\mathcal{Y}_\eta}\geq x-y\big)}{1-\Phi(x)}+\frac{\P\left(\mathcal{R}_{\eta}/\sqrt{\mathcal{Y_{\eta}}}\geq y\right)}{1-\Phi(x)}\nonumber\\
       \leq &\exp\left\{c_3\left(x^3m^{-1/2}+(1+x)m^{-1/2}\left\lvert\ln{\left(m^{-1/2}\right)}\right\rvert+xy\right)\right\}\\
       &+C(1+x)\left(\exp\left\{c_1\left(x^2-m\eta y^2\right)\right\}+\exp\left\{c_2\left(x^2-m^{1/3}\right)\right\}\right).
    \end{align*}
    Consequently, choose $y=\frac{x+\sqrt{\ln{(m\eta)}}}{\sqrt{m\eta}}+m^{\frac{1}{2}}\eta$. Then for $\sqrt{\frac{\ln{(m\eta)}}{m\eta}}+m^{\frac{1}{2}}\eta\leq x=o(m^{1/6})$ and $\eta^{-1}\ll m\ll \eta^{-2}$,
    \begin{align*}
        &\frac{\P\left(\mathcal{R}_\eta/\sqrt{\mathcal{Y}_\eta}\geq y\right)}{1-\Phi(x)}\\
        \leq &C(1+x)\left(\exp\left\{c_1\left(x^2-\left(x+\sqrt{\ln{(m\eta)}}+m\eta^{\frac{3}{2}}\right)^{2}\right)\right\}+\exp\left\{c_2\left(x^2-m^{1/3}\right)\right\}\right)\to 0,\quad\text{as}\quad m\to+\infty,
    \end{align*}
    uniformly in $x$. And then we have for all $\sqrt{\frac{\ln{(m\eta)}}{m\eta}}+m^{\frac{1}{2}}\eta\leq x=o\left(\left(m^{-1/2}\eta^{-1}\right)\wedge \left(m\eta\right)^{1/4}\right)$,
    \begin{align}\label{W1-bound}
        \frac{\P\left(W_\eta\geq x\right)}{1-\Phi(x)}
       \leq\exp\left\{c_3\left(x^3m^{-1/2}+x^2\left(m\eta\right)^{-1/2}+(1+x)m^{-1/2}\left\lvert\ln{\left(m^{-1/2}\right)}\right\rvert+x\left(\sqrt{\frac{\ln{(m\eta)}}{m\eta}}+m^{1/2}\eta\right)\right)\right\}.
    \end{align}

     The lower bound follows from a symmetric argument: for all 
     $$\sqrt{\frac{\ln{(m\eta)}}{m\eta}}+m^{\frac{1}{2}}\eta\leq x=o\left(\left(m^{-1/2}\eta^{-1}\right)\wedge \left(m\eta\right)^{1/4}\right),$$
     we have
     \begin{align}\label{W2-bound}
         \frac{\P\left(W_\eta\geq x\right)}{1-\Phi(x)}
       \geq &\frac{\P\big(\mathcal{H}_m/\sqrt{\mathcal{Y}_\eta}\geq x+y\big)}{1-\Phi(x)}-\frac{\P\left(\mathcal{R}_{\eta}/\sqrt{\mathcal{Y_{\eta}}}\leq -y\right)}{1-\Phi(x)}\nonumber\\
       \geq &\exp\left\{-c_3\left(x^3m^{-1/2}+x^2\left(m\eta\right)^{-1/2}+(1+x)m^{-1/2}\left\lvert\ln{\left(m^{-1/2}\right)}\right\rvert+x\left(\sqrt{\frac{\ln{(m\eta)}}{m\eta}}+m^{1/2}\eta\right)\right)\right\}\nonumber\\
       &-C(1+x)\left(\exp\left\{c_1\left(x^2-\left(x+\sqrt{\ln{(m\eta)}}+m\eta^{\frac{3}{2}}\right)^{2}\right)\right\}+\exp\left\{c_2\left(x^2-m^{1/3}\right)\right\}\right)\nonumber\\
       \geq &\exp\left\{-c_3\left(x^3m^{-1/2}+x^2\left(m\eta\right)^{-1/2}+(1+x)m^{-1/2}\left\lvert\ln{\left(m^{-1/2}\right)}\right\rvert+x\left(\sqrt{\frac{\ln{(m\eta)}}{m\eta}}+m^{1/2}\eta\right)\right)\right\}.
     \end{align}
     Combining (\ref{W1-bound}) and (\ref{W2-bound}) gives the logarithmic relative error bound for $W_{\eta}$ in Theorem \ref{W-bound}. The same argument as in the proof of Theorem \ref{W} then yields uniform convergence for both signs over the stated range.\qed

\subsection{Proof of Theorem \ref{S-bound}}
Assume that $\epsilon_x\in(0,1/2]$. Recalling (\ref{P_u}), we write for all $x\geq0$,
\begin{align}\label{P_u_bound}
\P\big(S_\eta>x\big)
\leq\P\big(W_\eta\geq x\sqrt{1-\epsilon_x}\big)+\P\big(\mathcal{V}_\eta-\mathcal{Y}_\eta<-\frac{1}{2}\epsilon_x\E\mathcal{Y}_\eta\big)+\P\big(\mathcal{Y}_\eta-\E\mathcal{Y}_\eta<-\frac{1}{2}\E\mathcal{Y}_\eta\big):=P_7+P_8+P_9.
\end{align}
First, according to Theorem \ref{W-bound} and (\ref{normal}), we have for all $\sqrt{\frac{\ln{(m\eta)}}{m\eta}}+m^{1/2}\eta\leq x=o\left(\left(m^{-1/2}\eta^{-1}\right)\wedge \left(m\eta\right)^{\frac{1}{4}}\right)$,
\begin{align}\label{P_1_bound}
P_7
&\leq\Big(1-\Phi\big(x\sqrt{1-\epsilon_x}\big)\Big)\exp\Bigg\{c\Bigg(x^3m^{-1/2}+x^2\left(m\eta\right)^{-1/2}\nonumber\\&\qquad\qquad\qquad\qquad\qquad\qquad\quad+(1+x)m^{-1/2}\left\lvert\ln{\left(m^{-1/2}\right)}\right\rvert+x\left(\sqrt{\frac{\ln{(m\eta)}}{m\eta}}+m^{1/2}\eta\right)\Bigg)\Bigg\}\nonumber\\
&\leq\Big(1-\Phi\big(x\big)\Big)\exp\Bigg\{c\Bigg(x^2\epsilon_x+x^3m^{-1/2}+x^2\left(m\eta\right)^{-1/2}\nonumber\\&\qquad\qquad\qquad\qquad\qquad\qquad\quad+(1+x)m^{-1/2}\left\lvert\ln{\left(m^{-1/2}\right)}\right\rvert+x\left(\sqrt{\frac{\ln{(m\eta)}}{m\eta}}+m^{1/2}\eta\right)\Bigg)\Bigg\}.
\end{align}
Second, recall the filtration $\mathcal{F}_{k+1}=\sigma\left(w_0,\zeta_i,1\leq i\leq k+1\right)$, and set
\begin{align*}
    \Psi_{k+1}=\nabla f_h^{\rm T}(w_k)\left(\nabla P(w_k)-\nabla\psi(w_k,\zeta_{k+1})\right)\left(\nabla P(w_k)-\nabla\psi(w_k,\zeta_{k+1})\right)^{\rm T}\nabla f_h(w_k)-\nabla f_h^{\rm T}(w_k)\Sigma(w_k)\nabla f_h(w_k),
\end{align*}
then $(\Psi_{k+1},\mathcal{F}_{k+1})_{k\geq 0}$ is the martingale difference sequence. Under Assumption \ref{conditions-4} and (\ref{bound}), we deduce
\begin{align*}
    \left\lvert\Psi_{k+1}\right\rvert&\leq \Arrowvert\nabla f_h(w_k)\Arrowvert_2^2\cdot\left(\Arrowvert\nabla P(w_k)-\nabla \psi(w_k,\zeta_{k+1})\Arrowvert_2^2+\|\Sigma(w_k)\|\right)\\
    &\leq C(1+\Arrowvert\xi_{k+1}\Arrowvert_2^2),
\end{align*}
where $C$ depends on $\Arrowvert\nabla f_h\Arrowvert_2$, $C_3$ and $\E\Arrowvert\xi_{k+1}\Arrowvert_2^2$. Then, there exists some positive constant $c$ such that
$$
\left\Arrowvert\E\big(\Psi_{k+1}^2\exp{\big\{c\lvert \Psi_{k+1}\rvert\big\}}\big\lvert\mathcal{F}_k\big)\right\Arrowvert_{\infty}\leq C.
$$
Therefore, applying Lemma \ref{martingale differences_bound} with $\alpha=1$, we obtain for all $y>0$,
\begin{align*}
&\P\Bigg(\Bigg\lvert\sum_{k=0}^{m-1}\Big(\nabla f_h^{\rm T}(w_k)\left(\nabla P(w_k)-\nabla\psi(w_k,\zeta_{k+1})\right)\left(\nabla P(w_k)-\nabla\psi(w_k,\zeta_{k+1})\right)^{\rm T}\nabla f_h(w_k)\nonumber\\
&\quad\quad\quad\quad\quad\quad\quad\quad\quad\quad\quad\quad\quad\quad\quad\quad\quad\quad\quad\qquad-\nabla f_h^{\rm T}(w_k)\Sigma(w_k)\nabla f_h(w_k)\Big)\Bigg\rvert>y\Bigg)\\
=&\P\left(\Bigg\lvert\sum_{k=0}^{m-1}\Psi_{k+1}\Bigg\rvert>y\right)
\leq c\exp\left\{-\frac{y^2}{c_1\big(m+cy\big)}\right\}.
\end{align*}
Thus, by (\ref{dif}) and using $\E\mathcal{Y}_{\eta}=1$, we get for all $x\geq0$,
\begin{align}\label{P_2_bound}
P_8
=&\P\big(\mathcal{V}_\eta-\mathcal{Y}_\eta<-\frac{1}{2}\epsilon_x\E\mathcal{Y}_\eta\big)
\leq\P\big(\lvert\mathcal{V}_\eta-\mathcal{Y}_\eta\rvert>\frac{1}{2}\epsilon_x\E\mathcal{Y}_\eta\big)\nonumber\\
=&\P\Bigg(\Bigg\lvert\sum_{k=0}^{m-1}\big(\eta^{-2}\nabla f_h^{\rm T}(w_k)\left(w_{k+1}-w_k+\eta\nabla P(w_k)\right)\left(w_{k+1}-w_k+\eta\nabla P(w_k)\right)^{\rm T}\nabla f_h(w_k)\nonumber\\
&\quad\quad\quad\quad\quad\quad\quad\quad\quad\quad\quad\quad\quad\quad\quad\quad\quad\quad\quad-\nabla f_h^{\rm T}(w_k)\Sigma(w_k)\nabla f_h(w_k)\big)\Bigg\rvert>\frac{1}{2}\epsilon_xm\Bigg)\nonumber\\
=&\P\left(\left\lvert\sum_{k=0}^{m-1}\left(\nabla f_h^{\rm T}(w_k)\left(\left(\nabla P(w_k)-\nabla\psi(w_k,\zeta_{k+1})\right)\left(\nabla P(w_k)-\nabla\psi(w_k,\zeta_{k+1})\right)^{\rm T}-\Sigma(w_k)\right)\nabla f_h(w_k)\right)\right\rvert>\frac{1}{2}\epsilon_xm\right)\nonumber\\
\leq& c_1\exp\left\{-\frac{\frac{1}{4}\epsilon_x^2m^2}{c_1\big(m+c\epsilon_xm\big)}\right\}
\leq c_1\exp\big\{-c\epsilon_x^2m\big\}.
\end{align}
Third, using Proposition \ref{sta_bound} and $\E\mathcal{Y}_{\eta}=1$, we deduce that for all $x\geq0$,
\begin{align}\label{P_3_bound}
P_9
&=\P\big(\mathcal{Y}_\eta-\E\mathcal{Y}_\eta<-\frac{1}{2}\E\mathcal{Y}_\eta\big)\leq\P\big(\lvert\mathcal{Y}_\eta-\E\mathcal{Y}_\eta\rvert>\frac{1}{2}\E\mathcal{Y}_\eta\big)\nonumber\\
&=\P\left(\left\lvert\sum_{k=0}^{m-1}\left(\nabla f_h^{\rm T}(w_k)\Sigma(w_k)\nabla f_h(w_k)\right)-m\pi_{1,\eta}\left(\nabla f_h^{\rm T}\Sigma\nabla f_h\right)\right\rvert>\frac{1}{2}m\right)\leq 2e^{-cm}.
\end{align}
Finally, take $\epsilon_x=c_0\left(m\eta\right)^{-1/2}$ with $c_0>0$. Combining (\ref{P_u_bound})--(\ref{P_3_bound}) and (\ref{normal}), we deduce that for all $\sqrt{\frac{\ln{(m\eta)}}{m\eta}}+m^{1/2}\eta\leq x=o\left(\left(m^{-1/2}\eta^{-1}\right)\wedge \left(m\eta\right)^{\frac{1}{4}}\right)$,
\begin{align*}
\P\big(S_\eta>x\big)\leq&\Big(1-\Phi\big(x\big)\Big)\exp\Bigg\{c\Bigg(x^2\epsilon_x+x^3m^{-1/2}+x^2\left(m\eta\right)^{-1/2}\nonumber\\&\qquad\qquad\qquad\qquad\qquad\qquad\qquad+(1+x)m^{-1/2}\left\lvert\ln{\left(m^{-1/2}\right)}\right\rvert+x\left(\sqrt{\frac{\ln{(m\eta)}}{m\eta}}+m^{1/2}\eta\right)\Bigg)\Bigg\}\\
&+c_1\exp\left\{-c\epsilon_x^2m\right\}+2e^{-c_2m}\\
\leq&\Big(1-\Phi\big(x\big)\Big)\exp\left\{c\left(x^3m^{-1/2}+x^2\left(m\eta\right)^{-1/2}+(1+x)m^{-1/2}\left\lvert\ln{\left(m^{-1/2}\right)}\right\rvert+x\left(\sqrt{\frac{\ln{(m\eta)}}{m\eta}}+m^{1/2}\eta\right)\right)\right\}.
\end{align*}

We now estimate the lower bound. Notice that for all $x\geq0$,
\begin{align}\label{P_l_bound}
\P\big(S_\eta>x\big)
\geq\P\big(W_\eta\geq x\sqrt{1+\epsilon_x}\big)-\P\big(\mathcal{Y}_\eta-\E\mathcal{Y}_\eta\leq-\frac{1}{2}\E\mathcal{Y}_\eta\big)-\P\big(\mathcal{V}_\eta-\mathcal{Y}_\eta\geq\frac{1}{2}\epsilon_x\E\mathcal{Y}_\eta\big)
:=P_{10}-P_{11}-P_{12}.
\end{align}
First, by Theorem \ref{W-bound} and (\ref{normal}), we have for all $\sqrt{\frac{\ln{(m\eta)}}{m\eta}}+m^{1/2}\eta\leq x=o\left(\left(m^{-1/2}\eta^{-1}\right)\wedge \left(m\eta\right)^{\frac{1}{4}}\right)$,
\begin{align}\label{P_4_bound}
P_{10}
&\geq\Big(1-\Phi\big(x\sqrt{1+\epsilon_x}\big)\Big)\exp\Bigg\{-c_3\Bigg(x^3m^{-1/2}+x^2\left(m\eta\right)^{-1/2}\nonumber\\&\qquad\qquad\qquad\qquad\qquad\qquad\qquad+(1+x)m^{-1/2}\left\lvert\ln{\left(m^{-1/2}\right)}\right\rvert+x\left(\sqrt{\frac{\ln{(m\eta)}}{m\eta}}+m^{1/2}\eta\right)\Bigg)\Bigg\}\nonumber\\
&\geq\left(1-\Phi(x)\right)\exp\Bigg\{-c\Bigg(x^2\epsilon_x+x^3m^{-1/2}+x^2\left(m\eta\right)^{-1/2}\nonumber\\&\qquad\qquad\qquad\qquad\qquad\qquad\qquad+(1+x)m^{-1/2}\left\lvert\ln{\left(m^{-1/2}\right)}\right\rvert+x\left(\sqrt{\frac{\ln{(m\eta)}}{m\eta}}+m^{1/2}\eta\right)\Bigg)\Bigg\}.
\end{align}
Second, using Proposition \ref{sta_bound} with $y=cm$, we get for all $x\geq0$,
\begin{align}\label{P_5_bound}
P_{11}
=\P\big(\mathcal{Y}_\eta-\E\mathcal{Y}_\eta\leq-\frac{1}{2}\E\mathcal{Y}_\eta\big)
\leq2e^{-cm}.
\end{align}
Third, using Lemma \ref{martingale differences_bound}, similar to the estimation of (\ref{P_2_bound}), we get for all $x\geq0$,
\begin{align}\label{P_6_bound}
P_{12}
=\P\big(\mathcal{V}_\eta-\mathcal{Y}_\eta\geq\frac{1}{2}\epsilon_x\E\mathcal{Y}_\eta\big)
\leq c_1\exp\Big\{-\frac{\frac{1}{4}\epsilon_x^2m^2}{c_1\big(m+c\epsilon_xm\big)}\Big\}
\leq c_1\exp\big\{-c\epsilon_x^2m\big\}.
\end{align}
Finally, take $\epsilon_x=c_0\left(m\eta\right)^{-1/2}$ with $c_0>0$. Combining (\ref{P_l_bound})--(\ref{P_6_bound}), and the Gaussian tail bound (\ref{normal}), we deduce that for all $\sqrt{\frac{\ln{(m\eta)}}{m\eta}}+m^{1/2}\eta\leq x=o\left(\left(m^{-1/2}\eta^{-1}\right)\wedge \left(m\eta\right)^{\frac{1}{4}}\right)$,
\begin{align*}
\P\big(S_\eta>x\big)
\geq&\Big(1-\Phi(x)\Big)\exp\Bigg\{-c\Bigg(x^3m^{-1/2}+x^2\left(m\eta\right)^{-1/2}\nonumber\\&\qquad\qquad\qquad\qquad\qquad\qquad\qquad+(1+x)m^{-1/2}\left\lvert\ln{\left(m^{-1/2}\right)}\right\rvert+x\left(\sqrt{\frac{\ln{(m\eta)}}{m\eta}}+m^{1/2}\eta\right)\Bigg)\Bigg\}\\
&-c_1\exp\left\{-cc_0^2\eta^{-1}\right\}-2e^{-c_2m}\\
\geq&\Big(1-\Phi(x)\Big)\exp\Bigg\{-c\Bigg(x^3m^{-1/2}+x^2\left(m\eta\right)^{-1/2}\nonumber\\&\qquad\qquad\qquad\qquad\qquad\qquad\qquad+(1+x)m^{-1/2}\left\lvert\ln{\left(m^{-1/2}\right)}\right\rvert+x\left(\sqrt{\frac{\ln{(m\eta)}}{m\eta}}+m^{1/2}\eta\right)\Bigg)\Bigg\}.
\end{align*}
Thus we obtain upper and lower bounds for $\P\big(S_\eta>x\big)$ over the stated deviation range. The corresponding bounds for $-S_\eta$ follow upon replacing $h$ by $-h$. The same argument as in the proof of Theorem \ref{W} then yields uniform convergence for both signs over the stated range.\qed

\begin{appendix}
\section{Proof of Lemma \ref{regu}}\label{APA}

For $f\in\mathcal{C}^2(\R^d,\R)$ and $v, v_1, v_2,x \in \mathbb{R}^{d}$, the directional derivatives defined in the Notation are given by
\begin{align*}
    \nabla_v f(x)
    &=\left\langle \nabla f(x), v\right\rangle=\lim_{\varepsilon \to 0} \frac{f(x+\varepsilon v)-f(x)}{\varepsilon},\\
    \nabla_{v_2} \nabla_{v_1} f(x)
    &=\left\langle \nabla^2 f(x), v_1 v^\top_2\right\rangle_{\mathrm{HS}}=\lim_{\varepsilon \to 0} \frac{\nabla_{v_1}f(x+\varepsilon v_2)-\nabla_{v_1}f(x)}{\varepsilon}.
\end{align*}
Then we have
\begin{align}\label{eq}
\|\nabla f_h(x)\|_{2}=\sup_{\|v\|_2=1}\lvert\nabla_v f_{h}(x)\rvert,\quad
\|\nabla^{2} f_h(x)\|=\sup_{\|v_{i}\|_{2}=1,i=1,2}\langle\nabla^{2} f_h(x),v_{1}v_{2}^{\rm T}\rangle_{{\rm HS}}.
\end{align}

In addition, in order to prove Lemma \ref{regu}, we also need the Jacobian flow. The Jacobian flow is the derivative of $X_{t}^{x}$ with respect to the initial value $x$; in direction $v\in\mathbb{R}^{d}$, it is defined by
\begin{align*}
    \nabla_{v}X_{t}^{x} := \lim_{\epsilon\to 0}\frac{X_{t}^{x+\epsilon v}-X_{t}^{x}}{\epsilon}, \quad t\geq 0.
\end{align*}
Recall (\ref{SDE}), the following lemma follows from \cite[Lemma B.1]{CHEN}.

\begin{lem}\label{Jac}
Suppose that {\bf Assumptions \ref{conditions-3}} and {\bf \ref{conditions-buchong}} hold. There exist $\eta_{0}>0$, $c_{1}$ and $c_{2}>0$ independent of $\eta$ such that, for any $\eta\in(0,\eta_{0})$, $x,v,v_{1},v_{2}\in\mathbb{R}^{d}$ and $t\geq0$, we have
\begin{align*}
\mathbb{E}\|\nabla_{v}X_{t}^{x}\|_{2}^{2}\leq c_{1}e^{-c_{2}t}\|v\|_{2}^2,\quad 
\mathbb{E}\|\nabla_{v_{2}}\nabla_{v_{1}}X_{t}^{x}\|_{2}\leq c_{1}e^{-c_{2}t}\|v_{1}\|_{2}\|v_{2}\|_{2}.
\end{align*}
\end{lem}

Now, we are in the position to prove Lemma \ref{regu}.

\begin{proof}[Proof of Lemma \ref{regu}]

We begin by proving (\ref{solu}), which follows by an argument similar to that in \cite{FANG}. First, we show that the integral
\[
f_{h}(x)=-\int_{0}^{\infty}\mathbb{E}\big(h(X_{t}^{x})-\pi_{2,\eta}(h)\big){\rm d}t
\]
is well defined. For \(h\in C^{2}(\mathbb{R}^{d},\R)\) with bounded first-order derivative, there exists a positive constant \(C\) such that $|h(x)| \leqslant C\big(1+\|x\|_2^{2}\big)$ for all \(x\in\mathbb{R}^{d}\). Combining this with (\ref{SDEergo}) yields
\[
\int_0^\infty \Big\lvert\mathbb{E}\big(h(X_{t}^{x})-\pi_{2,\eta}(h)\big)\Big\rvert\mathrm{d}t
\leqslant \int_0^\infty C'\big(1+V(x)\big)e^{-c't}\,\mathrm{d}t < \infty.
\]
The equality (\ref{solu}) then holds by an argument similar to that in \cite[Proposition 6.1]{FANG}.

Next, we prove the regularities of $f_{h}$. For any $x,v,v_{1},v_{2}\in\mathbb{R}^{d}$ and $t\geq0$, by Lemma \ref{Jac} and the dominated convergence theorem, we have
\begin{align*}
\big|\nabla_{v}\mathbb{E}\big(h(X_{t}^{x})\big)\big|=&\left|\mathbb{E}\big<\nabla h(X_{t}^{x}),\nabla_{v}X_{t}^{x}\big>\right|\\
\leq&\mathbb{E}\big(\|\nabla h(X_{t}^{x})\|_{2}\|\nabla_{v}X_{t}^{x}\|_{2}\big)\leq Ce^{-c_{2}t/2}\|v\|_2.
\end{align*}
Furthermore, it follows from the chain rule and the Cauchy-Schwarz inequality that
\begin{align*}
\big|\nabla_{v_{2}}\nabla_{v_{1}}\mathbb{E}\big(h(X_{t}^{x})\big)\big|
=&\left|\nabla_{v_{2}}\mathbb{E}\big<\nabla h(X_{t}^{x}),\nabla_{v_{1}}X_{t}^{x}\big>\right|\\
=&\left|\mathbb{E}\left(\big\langle\nabla^{2} h(X_{t}^{x}),\nabla_{v_{2}}X_{t}^{x}(\nabla_{v_{1}}X_{t}^{x})^{{\rm T}}\big\rangle_{{\rm HS}}+\big<\nabla h(X_{t}^{x}),\nabla_{v_{2}}\nabla_{v_{1}}X_{t}^{x}\big>\right)\right|\\
\leq&C\left(\mathbb{E}\left(\|\nabla_{v_{2}}X_{t}^{x}\|_{2}\|\nabla_{v_{1}}X_{t}^{x}\|_{2}\right)+\mathbb{E}\big(\|\nabla_{v_{2}}\nabla_{v_{1}}X_{t}^{x}\|_{2}\big)\right)\\
\leq&C e^{-C't}\|v_{1}\|_{2}\|v_{2}\|_{2},
\end{align*}
where $C$ and $C'$ are positive constants independent of $\eta$. Hence, one can derive from (\ref{solu}) that
\begin{align*}
|\nabla_{v}f_{h}(x)|
=\left|\int_{0}^{\infty}\nabla_{v}\mathbb{E}\left(h(X_{t}^{x})\right){\rm d}t\right|
\leq C\|v\|_{2}\int_{0}^{\infty}e^{-c_{2}t/2}{\rm d}t<\infty,
\end{align*}
and
\begin{align*}
|\nabla_{v_{2}}\nabla_{v_{1}}f_{h}(x)|\leq C\|v_{1}\|_{2}\|v_{2}\|_{2}\int_{0}^{\infty}e^{-C't}{\rm d}t<\infty.
\end{align*}
Thus (\ref{bound}) follows from (\ref{eq}) and the norm comparison $\|\nabla^2f_h(x)\|_{\rm HS}\leq\sqrt{d}\,\|\nabla^2f_h(x)\|$.
\end{proof}

\end{appendix}

\section*{Acknowledgements}
Peng Chen was supported by the National Natural Science Foundation of China (No. 12301176), the International (Regional) Cooperation and Exchange Program of NSFC under NSFC-RS Joint Program (No. W2521122), and the China Postdoctoral Science Foundation (No. 2023M741692). Hui Jiang was supported by the National Natural Science Foundation of China (No. 12471146) and the Natural Science Foundation of Jiangsu Province of China (No. BK20231435).

\end{document}